\documentclass[11pt,reqno]{amsart}
\usepackage[T1]{fontenc}
\usepackage{lmodern}
\usepackage[letterpaper,margin=1.1in]{geometry}
\usepackage{amsmath,amssymb}
\usepackage{microtype}
\usepackage{xcolor}
\usepackage{enumitem}
\usepackage{tikz-cd}
\usepackage[colorlinks=true,linkcolor=blue!45!black,
  citecolor=green!35!black,urlcolor=blue!45!black]{hyperref}

\numberwithin{equation}{section}
\newtheorem{theorem}{Theorem}[section]
\newtheorem{proposition}[theorem]{Proposition}
\newtheorem{lemma}[theorem]{Lemma}
\newtheorem{corollary}[theorem]{Corollary}
\newtheorem{conjecture}[theorem]{Conjecture}
\newtheorem{maintheorem}{Theorem}

\theoremstyle{definition}
\newtheorem{definition}[theorem]{Definition}
\newtheorem{example}[theorem]{Example}
\newtheorem{question}{Question}
\theoremstyle{remark}
\newtheorem{remark}[theorem]{Remark}

\newcommand{\Sp}{\mathrm{Sp}}
\newcommand{\Spp}{\mathrm{Sp}_{(p)}}
\newcommand{\Sph}{\mathbb S_{(p)}}
\newcommand{\Z}{\mathbb Z}
\newcommand{\Q}{\mathbb Q}
\newcommand{\F}{\mathbb F}
\newcommand{\Kcont}{K^{\mathrm{cont}}}
\newcommand{\TC}{\mathrm{TC}}
\newcommand{\Catdual}{\mathrm{Cat}^{\mathrm{dual}}}
\newcommand{\Catperf}{\mathrm{Cat}^{\mathrm{perf}}}
\newcommand{\Catex}{\mathrm{Cat}^{\mathrm{ex}}}
\newcommand{\Catcg}{\mathrm{Cat}^{\mathrm{cg}}}
\newcommand{\PrL}{\mathrm{Pr}^{L}_{\mathrm{st}}}
\newcommand{\limdual}{\varprojlim\nolimits^{\mathrm{dual}}}
\newcommand{\idem}{\mathrm{idem}}
\DeclareMathOperator{\Perf}{Perf}
\DeclareMathOperator{\Ind}{Ind}
\DeclareMathOperator{\Mod}{Mod}
\DeclareMathOperator{\Map}{Map}
\DeclareMathOperator{\Calk}{Calk}
\DeclareMathOperator{\Nuc}{Nuc}
\DeclareMathOperator{\fib}{fib}
\DeclareMathOperator{\cofib}{cofib}
\DeclareMathOperator{\id}{id}

\DeclareMathOperator*{\colim}{colim}
\DeclareMathOperator{\Hom}{Hom}
\DeclareMathOperator{\Shv}{Shv}
\newcommand{\Calkc}{\Calk^{\mathrm{cont}}}
\newcommand{\kerdual}{\ker\nolimits^{\mathrm{dual}}}
\newcommand{\yon}{y}
\newcommand{\yhat}{\hat{y}}

\DeclareMathOperator{\Fact}{Fact}
\DeclareMathOperator{\Fun}{Fun}

\title[K-theory of chromatic towers]{K-theory of chromatic towers and Waldhausen's chromatic convergence conjecture}
\author{Sangmin Ko}
\address{Department of Mathematics, Columbia University, New York, NY 10027}
\email{sk4682@columbia.edu}
\date{December 21, 2026}
\hypersetup{pdftitle={K-theory of chromatic towers and Waldhausen's chromatic convergence conjecture},
  pdfauthor={Sangmin Ko}}

\begin{document}

\begin{abstract}
We prove that the algebraic K-theory of the limit of a tower whose transition functors are Karoubi localizations is the limit of the K-theories along the tower. We use this to study Waldhausen's chromatic convergence conjecture through Efimov's continuous K-theory. We show that the limit of the K-theories along the chromatic and telescopic towers is the continuous K-theory of the dualizable limit. Motivated by the splitting result of Blumberg--Mandell--Yuan, we show that the comparison functors from $p$-local spectra to these dualizable limits admit no strongly continuous retractions. In an arithmetic analogue, we prove that the comparison map in K-theory splits with nonzero cofiber, although the comparison functor admits no strongly continuous retraction.

\end{abstract}

\maketitle
\tableofcontents

\section{Introduction}\label{sec:introduction}
Algebraic K-theory is a fundamental invariant that appears across number theory, algebraic geometry, and algebraic topology. The K-groups of rings of integers are related to special values of zeta functions and to \'etale cohomology \cite{BorelZeta,Lichtenbaum,Voevodsky}, and the K-theory of schemes satisfies localization and Nisnevich descent \cite{ThomasonTrobaugh}. The algebraic K-theory $K(\mathbb S)=K(\Sp^\omega)$ of the sphere spectrum plays a distinguished role among them. Algebraic K-theory is corepresented by the noncommutative motive of the sphere spectrum \cite{BGT}, so $K(\mathcal C)$ is a module over $K(\mathbb S)$ for every small stable category $\mathcal C$. Understanding $K(\mathbb S)$ as a ring spectrum is therefore a first step toward understanding the K-theory of any stable category. The spectrum $K(\mathbb S)$ also carries geometric information. It is Waldhausen's algebraic K-theory of a point, and its underlying infinite loop space splits as $\Omega^\infty\mathbb S\times\mathrm{Wh}^{\mathrm{Diff}}(*)$. Through the stable parametrized $h$-cobordism theorem, the smooth Whitehead spectrum $\mathrm{Wh}^{\mathrm{Diff}}(*)$ governs spaces of $h$-cobordisms and diffeomorphism groups of high-dimensional manifolds \cite{WaldhausenTopI,WaldhausenSpaces,WaldhausenJahrenRognes,WeissWilliams}.

The homotopy type of $K(\mathbb S)$ has been studied for several decades. Waldhausen determined its rational homotopy groups from Borel's computation for $K(\Z)$ \cite{WaldhausenTopI,Borel}. Further progress came from trace methods, which revolutionized the computation of algebraic K-theory: the cyclotomic trace $K\to\TC$ of B\"okstedt, Hsiang, and Madsen \cite{BHM} and the Dundas--Goodwillie--McCarthy (DGM) theorem \cite{GoodwillieRelative,Dundas,McCarthyRelative,DGM} reduce many K-theory computations to computations of topological cyclic homology \cite{HesselholtMadsen,NikolausScholze}. Using these methods, Rognes computed the $2$-primary homotopy groups of $K(\mathbb S)$ in a range of degrees \cite{RognesSphere} and its homotopy groups at odd regular primes in terms of those of $\mathbb CP^\infty_{-1}$ and $\mathbb S$ \cite{RognesOddRegular}. Blumberg and Mandell extended this computation to all odd primes \cite{BlumbergMandellSphere}.

A second, more structural approach comes from chromatic homotopy theory. Quillen showed that complex cobordism carries the universal formal group law \cite{QuillenFGL}. This connection is the starting point of chromatic homotopy theory, which organizes the $p$-local stable category by the height of formal groups \cite{Morava,RavenelLocalization,DHS,HopkinsSmith,RavenelNilpotence}. Waldhausen developed a program to compute $K(\mathbb S)$ using the chromatic tower \cite{WaldhausenChromatic}. Following Dwyer--Friedlander and Thomason \cite{DwyerFriedlander,ThomasonEtale}, he recast the Quillen--Lichtenbaum conjecture as a statement at chromatic height one. He also proposed to build $K(\Sph)$ from the K-theories of the localizations $L_n^f\mathbb S$, whose successive fibers are the K-theories of the monochromatic categories. This expectation is known as Waldhausen's chromatic convergence conjecture. Rognes refined this program by analogy with $K(\Z)$, which is understood through localization sequences and \'etale descent \cite{AusoniRognes,RognesGalois,RognesICM}. He proposed to study each monochromatic layer through Galois descent from the K-theory of Lubin--Tate theory, and he formulated the redshift conjecture, which predicts that algebraic K-theory raises chromatic height by one \cite{AusoniRognesRedshift,RognesRedshift}. Both directions have seen decisive progress in recent years \cite{BlumbergMandellLocalization,CMNNDescent,CMNNVanishing,HahnWilson,YuanRedshift,LMMT,BSY,BCSY,BHLS}.

Waldhausen's conjecture is a K-theoretic analogue of the Hopkins--Ravenel chromatic convergence theorem \cite[Theorem~7.5.7]{RavenelNilpotence}, which says that the natural map $X\to\varprojlim_nL_nX$ is an equivalence for every finite $p$-local spectrum $X$. We state the conjecture in the form given by Blumberg, Mandell, and Yuan \cite[Conjectures~1.8 and~1.11]{BMYK}.

\begin{conjecture}[Waldhausen \cite{WaldhausenChromatic}]
\label{conj:waldhausen}
The natural maps
\begin{equation}\label{eq:sphere-comparisons}
 \begin{aligned}
 K^{\mathrm{cn}}(\Sph)&\longrightarrow
 \varprojlim_nK^{\mathrm{cn}}(L_n^f\Sph),\\
 K^{\mathrm{cn}}(\Sph)&\longrightarrow
 \varprojlim_nK^{\mathrm{cn}}(L_n\Sph)
 \end{aligned}
\end{equation}
are equivalences of spectra.
\end{conjecture}

The conjecture remains open, but several partial results are known. Using the Hopkins--Ravenel theorem, McClure and Staffeldt proved the analogue of the conjecture for connective covers \cite{McClureStaffeldt}: the map
\[
 K^{\mathrm{cn}}(\Sph)\longrightarrow\varprojlim_nK^{\mathrm{cn}}(\tau_{\geq0}L_n\Sph)
\]
is an equivalence. Blumberg, Mandell, and Yuan proved the analogue of the conjecture for topological cyclic homology, which agrees with K-theory on connective covers for the $p$-complete sphere \cite[Theorem~1.1]{BMYTC}:
\[
 \TC(\mathbb S^\wedge_p)^\wedge_p\xrightarrow{\ \sim\ }
 \varprojlim_n\TC(L_n\mathbb S^\wedge_p)^\wedge_p.
\]
They also showed that the chromatic completion map $K(\mathbb S)_{(p)}\to\varprojlim_nL_nK(\mathbb S)$ is a connective cover. Combined with the purity theorem of Land, Mathew, Meier, and Tamme \cite{LMMT}, this gives a weak form of Conjecture~\ref{conj:waldhausen} \cite[Theorem~1.9]{BMYK}: the map
\[
 K^{\mathrm{cn}}(\Sph)_{(p)}\longrightarrow
 \varprojlim_n K^{\mathrm{cn}}(L_n^f\Sph)_{(p)}
\]
is the inclusion of a wedge summand.

In this paper we approach Conjecture~\ref{conj:waldhausen} categorically. Our main result is a criterion for algebraic K-theory to commute with the limit of a tower of Karoubi localizations (Theorem~\ref{thm:main-localization}). Applied to the chromatic and telescopic towers, it realizes $\varprojlim_nK(L_n^\lambda\Sph)$ as $\Kcont(\limdual_nL_n^\lambda\Sp)$ for $\lambda\in\{L,f\}$ (Theorem~\ref{thm:main-continuity}). This lets us ask whether the conjecture, or the splitting of Blumberg--Mandell--Yuan, is induced by a functor between categories. We show that it cannot be induced by a retraction (Theorem~\ref{thm:main-defect}). Finally, we test these questions on an arithmetic model, where everything can be explicitly computed (Theorems~\ref{thm:main-arithmetic} and~\ref{thm:main-arithmetic-splitting}).

\subsection{Efimov K-theory and limits of K-theory}
Algebraic K-theory is difficult to compute directly, so one often tries to understand it through the K-theory of simpler pieces. Descent problems of this kind have been central to the subject: given an object $X$ built from simpler pieces $X_i$, one asks whether the natural map
\[
 K(X)\longrightarrow\varprojlim_iK(X_i)
\]
is an equivalence. For schemes, Thomason and Trobaugh proved that K-theory satisfies Zariski and Nisnevich descent \cite{ThomasonTrobaugh}. \'Etale descent fails for K-theory itself, and much subsequent work asks how close K-theory comes to satisfying it. Dwyer and Friedlander studied \'etale K-theory, a variant of K-theory that satisfies \'etale descent \cite{DwyerFriedlander}, and Thomason proved that K-theory satisfies \'etale descent after $K(1)$-localization \cite{ThomasonEtale}. The Quillen--Lichtenbaum conjecture, now a theorem by the work of Voevodsky \cite{VoevodskyZ2,Voevodsky}, says that \'etale descent holds for K-theory with finite coefficients in high degrees. These are statements at height one, and their higher-height analogues are descent theorems for telescopically localized K-theory \cite{ClausenMathew,CMNNDescent,CMNNVanishing,LMMT,BCSY}.

Besides descent along covers, one also asks whether K-theory is compatible with limits along countable towers. The basic example compares $K(R)$ with $\varprojlim_nK(R/I^n)$ for a noetherian ring $R$ that is complete along an ideal $I$. This map is an equivalence modulo $p$ under a finiteness condition \cite[Theorem~5.5]{CMM}. For example, $K(\Z_p)$ agrees modulo $p$ with the continuous K-theory
\[
 \Kcont(\Z_p)=\varprojlim_mK(\Z/p^m).
\]
Integrally, however, $\Kcont(\Z_p)$ differs from $K(\Z_p)$, and from the point of view of formal and analytic geometry it is the better-behaved invariant. Until recently it was unclear whether $\Kcont(\Z_p)$ is the K-theory of a natural category. Clausen and Scholze proposed a candidate, the category of nuclear $\Z_p$-modules, and conjectured that its K-theory recovers $\Kcont(\Z_p)$.

Efimov's continuous K-theory of dualizable categories makes such realizations possible \cite{EfimovLarge,EfimovLimits}. It agrees with the K-theory of compact objects on compactly generated categories. Efimov proved that it commutes with limits of towers satisfying the strongly Mittag--Leffler condition \cite[Corollary~6.2]{EfimovLimits}. The adic tower $(\mathcal D(\Z/p^k))_k$, whose dualizable limit is the category of nuclear $\Z_p$-modules, satisfies this condition over $\Z$. Efimov thus confirmed the conjecture of Clausen and Scholze \cite[Theorem~0.1]{EfimovLimits}:
\begin{equation}\label{eq:adic-realization}
 \Kcont\!\left(\limdual_k \mathcal D(\Z/p^k)\right)
 \simeq\varprojlim_k\Kcont(\mathcal D(\Z/p^k))
 \simeq\varprojlim_kK(\Z/p^k)=\Kcont(\Z_p).
\end{equation}

We would like an analogous realization for the chromatic and telescopic towers. Neither tower is strongly Mittag--Leffler (Proposition~\ref{prop:chr-not-sml}), so Efimov's theorem does not apply. His more general criterion \cite[Theorem~6.1]{EfimovLimits} does not apply either: for every uncountable regular cardinal $\kappa$, the relevant functor is not a homological epimorphism, even onto its image (Theorem~\ref{thm:chr-calkin}). Our main result is a different condition under which K-theory commutes with the limit of a tower, and this condition does hold for the chromatic and telescopic towers. It is motivated by the Mittag--Leffler condition for abelian groups: a tower with surjective transition maps has vanishing $\varprojlim^1$, and the categorical analogue of a surjection that we use is a Karoubi localization.

\begin{maintheorem}[Localization towers]
\label{thm:main-localization}
\leavevmode
\begin{enumerate}[label=\textup{(\roman*)},leftmargin=*]
\item Let $(\mathcal A_n)_{n\geq0}$ be a tower of small idempotent-complete stable categories whose transition functors are Karoubi localizations. Then the canonical map
\[
 K\!\left(\varprojlim_n\mathcal A_n\right)
 \longrightarrow\varprojlim_nK(\mathcal A_n)
\]
is an equivalence.
\item Let $(\mathcal C_n)_{n\geq0}$ be a tower of compactly generated presentable stable categories whose transition functors are finite localizations. Then there is a canonical equivalence
\[
 \limdual_n\mathcal C_n
 \simeq\Ind\!\left(\varprojlim_n\mathcal C_n^\omega\right).
\]
In particular, the dualizable limit is compactly generated, and
\[
 \Kcont\!\left(\limdual_n\mathcal C_n\right)
 \simeq K\!\left(\varprojlim_n\mathcal C_n^\omega\right).
\]
\end{enumerate}
\end{maintheorem}

The chromatic and telescopic towers satisfy the hypotheses of part~(ii), and on compact objects their transition functors are Karoubi localizations (Proposition~\ref{prop:chr-relative-finite}). Combining parts~(ii) and~(i) gives the following.

\begin{maintheorem}[Chromatic and telescopic towers]
\label{thm:main-continuity}
The canonical maps
\begin{equation}\label{eq:chromatic-continuity}
 \begin{aligned}
 \Kcont\!\left(\limdual_n L_n\Sp\right)
 &\longrightarrow\varprojlim_nK(L_n\Sph),\\
 \Kcont\!\left(\limdual_n L_n^f\Sp\right)
 &\longrightarrow\varprojlim_nK(L_n^f\Sph)
 \end{aligned}
\end{equation}
are equivalences of spectra.
\end{maintheorem}

We briefly describe the proof of Theorem~\ref{thm:main-localization}. For part~(i), let $\mathcal A=\varprojlim_n\mathcal A_n$ and let $\mathcal K_n$ be the kernel of the projection $p_n\colon\mathcal A\to\mathcal A_n$. We can show that each $p_n$ is a Karoubi localization. It then remains to show that $\varprojlim_nK(\mathcal K_n)$ vanishes. This spectrum is the fiber of $1-s$ on $\prod_nK(\mathcal K_n)$, where $s$ is the shift. An object of $\mathcal K_j$ vanishes in $\mathcal A_n$ for $n\leq j$, so for objects $b_j\in\mathcal K_j$ the infinite sum $\bigoplus_{j\geq n}b_j$ exists in $\mathcal K_n$. On K-theory, these tail sums induce the inverse $1+s+s^2+\cdots$ of $1-s$ on $\prod_nK(\mathcal K_n)$. For part~(ii), the key step is to show that every compact morphism in the dualizable limit factors through an object of $\varprojlim_n\mathcal C_n^\omega$ (Proposition~\ref{prop:loc-factorization}). We construct such factorizations stage by stage and assemble them by a coherent lifting argument.

\subsection{Categorical approaches to Waldhausen's conjecture}
The localizations $L_n$ and $L_n^f$ induce strongly continuous functors
\[
 F_L\colon\Spp\longrightarrow\limdual_nL_n\Sp,
 \qquad F_f\colon\Spp\longrightarrow\limdual_nL_n^f\Sp.
\]
By Theorem~\ref{thm:main-continuity}, the maps $\Kcont(F_L)$ and $\Kcont(F_f)$ are the natural maps from $K(\Sph)$ to $\varprojlim_nK(L_n^\lambda\Sph)$, which are the nonconnective versions of the maps in Conjecture~\ref{conj:waldhausen}. It is therefore natural to ask whether Waldhausen's conjecture, or the splitting of Blumberg--Mandell--Yuan, can be realized at the level of categories.

\begin{question}[Categorical splitting]\label{q:categorical-splitting}
Let $\lambda\in\{L,f\}$.
\begin{enumerate}[label=\textup{(\arabic*)},leftmargin=*]
\item Is $F_\lambda$ fully faithful?
\item Suppose that $F_\lambda$ is fully faithful, and let $\mathcal Q_\lambda$ be the quotient of $\limdual_nL_n^\lambda\Sp$ by the image of $F_\lambda$. Does $\Kcont(\mathcal Q_\lambda)$ vanish? If not, is the boundary map $\partial_\lambda\colon\Kcont(\mathcal Q_\lambda)\to\Sigma K(\Sph)$ of the localization sequence nullhomotopic?
\item Does $F_\lambda$ admit a retraction in $\Catdual$, that is, a strongly continuous functor $r$ with $r\circ F_\lambda\simeq\id$?
\end{enumerate}
\end{question}

If $F_\lambda$ is fully faithful, the localization sequence in continuous K-theory gives a cofiber sequence
\begin{equation}\label{eq:defect-sequence}
 K(\Sph)\longrightarrow\varprojlim_nK(L_n^\lambda\Sph)\longrightarrow
 \Kcont(\mathcal Q_\lambda)
\end{equation}
with boundary map $\partial_\lambda\colon\Kcont(\mathcal Q_\lambda)\to\Sigma K(\Sph)$. If $\Kcont(\mathcal Q_\lambda)=0$, then the first map is an equivalence, which is the nonconnective form of Conjecture~\ref{conj:waldhausen} for the corresponding tower. If $\partial_\lambda\simeq0$, then the first map admits a retraction in spectra, which is a nonconnective analogue of the splitting of Blumberg--Mandell--Yuan. A positive answer to~(3) would give such a splitting directly, since $\Kcont$ is functorial on $\Catdual$.

\begin{maintheorem}[Categorical obstructions]
\label{thm:main-defect}
Let $\lambda\in\{L,f\}$.
\begin{enumerate}[label=\textup{(\roman*)},leftmargin=*]
\item The functor $F_\lambda$ is fully faithful if and only if the natural map $\Sph\to\varprojlim_nL_n^\lambda\Sph$ is an equivalence. In particular, $F_L$ is fully faithful by the Hopkins--Ravenel chromatic convergence theorem.
\item For every strongly continuous functor $r\colon\limdual_nL_n^\lambda\Sp\to\Spp$, the composite $r\circ F_\lambda$ is zero. In particular, neither $F_L$ nor $F_f$ admits a retraction in $\Catdual$.
\item There is no strongly continuous endofunctor $T$ of $\mathcal Q_L$ with $\id\oplus T\simeq T$.
\end{enumerate}
\end{maintheorem}

Theorem~\ref{thm:main-defect} answers Question~\ref{q:categorical-splitting}\textup{(1)} positively for $F_L$. For $F_f$, it reduces~(1) to the telescopic analogue of chromatic convergence, $\Sph\simeq\varprojlim_nL_n^f\Sph$, which remains open. Part~(ii) answers~(3) negatively in a strong form: every strongly continuous functor back to $\Spp$ vanishes on the image of $F_\lambda$. Part~(iii) shows that the vanishing of $\Kcont(\mathcal Q_L)$, if true, cannot be proved by an Eilenberg swindle. It does not show that $\Kcont(\mathcal Q_L)$ is nonzero.

\subsection{K-theory of an arithmetic tower}
A geometric picture explains why the chromatic and telescopic towers behave so differently from the adic tower $(\mathcal D(\Z/p^m))_m$. The adic tower consists of infinitesimal thickenings of the single point $\operatorname{Spec}\F_p$, so moving up the tower changes only the infinitesimal neighborhood of that point. In the chromatic and telescopic towers, by contrast, moving up the tower adds a new height: the transition functor $L_{n+1}^\lambda\Sp\to L_n^\lambda\Sp$ kills the monochromatic layer of height $n+1$.

Explicit computations in the chromatic and telescopic towers are difficult, so we study an arithmetic tower with an analogous geometric picture. Enumerate the primes as $p_1<p_2<\cdots$ and set
\[
 R_n=\Z[1/q\mid q\text{ is prime and }q\notin\{p_1,\ldots,p_n\}],
 \qquad R_0=\Q.
\]
The map $R_{n+1}\to R_n$ inverts $p_{n+1}$, so the transition functor $\mathcal D(R_{n+1})\to\mathcal D(R_n)$ is a finite localization. Geometrically, $\operatorname{Spec}R_n$ consists of the generic point and the closed points $(p_1),\ldots,(p_n)$ of $\operatorname{Spec}\Z$, so moving up the tower adds one closed point at a time, just as the chromatic and telescopic towers add one height at a time. Unlike in the chromatic case, the K-theory of this tower can be computed explicitly.

\begin{maintheorem}[The arithmetic tower]
\label{thm:main-arithmetic}
\leavevmode
\begin{enumerate}[label=\textup{(\roman*)},leftmargin=*]
\item The tower $(\mathcal D(R_n))_{n\geq0}$ is not strongly Mittag--Leffler.
\item For every uncountable regular cardinal $\kappa$, the functor
\[
 \varprojlim_n\mathcal D(R_n)^{\kappa}\longrightarrow
 \varprojlim_n\Calkc_{\kappa}(\mathcal D(R_n))
\]
is not a homological epimorphism, even onto its image.
\item The dualizable limit is compactly generated:
\[
 \limdual_n\mathcal D(R_n)\simeq\Ind\!\left(\varprojlim_n\Perf(R_n)\right).
\]
\item K-theory commutes with the dualizable limit:
\[
 \Kcont\!\left(\limdual_n\mathcal D(R_n)\right)\simeq
 K\!\left(\varprojlim_n\Perf(R_n)\right)\simeq\varprojlim_nK(R_n).
\]
\end{enumerate}
\end{maintheorem}

Thus the arithmetic tower fails Efimov's strongly Mittag--Leffler condition, and it also fails the hypothesis of his more general criterion for all $\kappa \geq \omega_1$. Nevertheless, K-theory commutes with its limit. This example motivates Theorem~\ref{thm:main-localization}.

The arithmetic analogue of Conjecture~\ref{conj:waldhausen} asks whether the natural map $K(\Z)\to\varprojlim_nK(R_n)$ is an equivalence. Explicit computation answers this question as well.

\begin{maintheorem}[Arithmetic splitting]
\label{thm:main-arithmetic-splitting}
\leavevmode
\begin{enumerate}[label=\textup{(\roman*)},leftmargin=*]
\item There is a noncanonical equivalence of spectra
\begin{equation}\label{eq:arithmetic-splitting}
 \varprojlim_nK(R_n)\simeq K(\Z)\oplus
 \cofib\!\left(\bigoplus_qK(\F_q)\longrightarrow\prod_qK(\F_q)\right)
\end{equation}
under which the natural map from $K(\Z)$ is the inclusion of the first summand. The second summand is nonzero.
\item The functor $F_{\mathrm{ar}}\colon\mathcal D(\Z)\to\limdual_n\mathcal D(R_n)$ is not fully faithful and admits no retraction in $\Catdual$.
\end{enumerate}
\end{maintheorem}

By Theorem~\ref{thm:main-arithmetic-splitting}, the map from $K(\Z)$ splits but is not an equivalence, even though $F_{\mathrm{ar}}$ is not fully faithful and admits no retraction in $\Catdual$. In particular, a splitting in K-theory need not come from a categorical one. For the chromatic and telescopic towers, this suggests approaching the splitting question by means other than full faithfulness or categorical retractions of $F_\lambda$. By analogy with \eqref{eq:arithmetic-splitting}, the cofiber of $K(\Sph)\to\varprojlim_nK(L_n^\lambda\Sph)$ might be the quotient of the product of the K-theories of the monochromatic layers by their sum. We expect the chromatic towers to behave like the arithmetic model, and we conjecture the following.

\begin{conjecture}[Nonconnective splitting]\label{conj:splitting}
Each of the maps
\[
 K(\Sph)\longrightarrow\varprojlim_nK(L_n\Sph),
 \qquad K(\Sph)\longrightarrow\varprojlim_nK(L_n^f\Sph)
\]
admits a retraction in spectra and has nonzero cofiber.
\end{conjecture}

\subsection{Organization}
Section~\ref{sec:preliminaries} recalls background on dualizable categories and continuous K-theory, including Clausen's description of dualizable limits and Efimov's strongly Mittag--Leffler condition. Section~\ref{sec:chromatic} compares the limits of the chromatic and telescopic towers in $\PrL$ and in $\Catdual$. In particular, it shows that neither tower is strongly Mittag--Leffler. Section~\ref{sec:arithmetic} studies the arithmetic tower and proves Theorems~\ref{thm:main-arithmetic} and~\ref{thm:main-arithmetic-splitting}. The proof of Theorem~\ref{thm:main-arithmetic}\textup{(ii)} is given in Appendix~\ref{app:calkin-comparison}. Section~\ref{sec:localization} proves Theorem~\ref{thm:main-localization} and deduces Theorem~\ref{thm:main-continuity}. Section~\ref{sec:waldhausen} returns to Waldhausen's conjecture: it studies the functors $F_\lambda$ and the chromatic quotient $\mathcal Q_L$, and proves Theorem~\ref{thm:main-defect}.

\subsection{Conventions}
We work with $\infty$-categories throughout and call them simply categories. We fix a prime $p$ and write $\Spp$ for the category of $p$-local spectra and $\Sph$ for the $p$-local sphere. We write $L_n$ for the chromatic localization and $L_n^f$ for the telescopic localization, and $L_n\Sp$ and $L_n^f\Sp$ for the categories of $L_n$-local and $L_n^f$-local spectra. For $\lambda\in\{L,f\}$, $L_n^\lambda$ denotes $L_n$ if $\lambda=L$ and $L_n^f$ if $\lambda=f$. For a category $\mathcal C$, $\mathcal C^\omega$ denotes its full subcategory of compact objects. Limits of small stable categories are taken in $\Catex$ and limits of presentable categories in $\PrL$, while $\limdual$ denotes the limit in the category $\Catdual$ of dualizable categories and strongly continuous functors; see Section~\ref{sec:preliminaries} for these notions. Finally, we write $K$ for nonconnective algebraic K-theory, $K^{\mathrm{cn}}$ for its connective cover, and $\Kcont$ for Efimov's continuous K-theory of dualizable categories. For a ring spectrum $R$, we write $K(R)=K(\Perf(R))$.

\subsection*{Acknowledgements}
I am deeply grateful to my advisor, Andrew Blumberg, for introducing me to this problem and for his guidance, encouragement, and support throughout this project. I thank Alexander Efimov for suggesting the arithmetic tower, which led to the criterion of Theorem~\ref{thm:main-localization}, and Ishan Levy for helpful discussions about limits of chromatic towers.

\subsection*{AI disclosure}
The author used GPT-6 Astra and GPT-6.3 Astra to check the mathematical arguments. GPT-6 Astra fixed a gap in the proof of Theorem~\ref{thm:chr-not-dualizable} with Lemma~\ref{lem:chr-trace}. GPT-6.3 Astra simplified the proof of Theorem~\ref{thm:ar-calkin} for the arithmetic tower and generalized it to the chromatic and telescopic towers (Theorem~\ref{thm:chr-calkin} and Appendix~\ref{app:calkin-comparison}). The author also used Claude Opus~5.5 to search the literature, revise the exposition, and manage the bibliography. The author checked all proofs and citations and takes full responsibility for the paper.

\section{Dualizable categories and Efimov K-theory}\label{sec:preliminaries}
Throughout this paper we work with dualizable categories and Efimov's continuous K-theory. In this section we recall the parts of the theory that we need, following Efimov \cite{EfimovLarge,EfimovLimits} and the lecture notes of Krause, Nikolaus, and P\"utzst\"uck \cite{KNP}.

\subsection{Small stable categories and algebraic K-theory}
\label{subsec:localizations}
Algebraic K-theory of small stable categories is characterized by a universal property due to Blumberg, Gepner, and Tabuada \cite{BGT}: it is the universal localizing invariant (Theorem~\ref{thm:bgt}). In this subsection we recall the notions needed to state this characterization.

\begin{definition}\label{def:small-stable}
\leavevmode
\begin{enumerate}[label=\textup{(\roman*)},leftmargin=*]
\item $\Catex$ denotes the category of small stable categories and exact functors.
\item $\Catperf\subset\Catex$ denotes the full subcategory of idempotent-complete small stable categories. The inclusion has a left adjoint $\mathcal A\mapsto\mathcal A^\idem$, the \emph{idempotent completion}.
\item An exact functor $f\colon \mathcal A\to\mathcal B$ is a \emph{Morita equivalence} if $f^\idem\colon \mathcal A^\idem\to\mathcal B^\idem$ is an equivalence.
\item The \emph{kernel} of an exact functor $q\colon \mathcal B\to\mathcal C$ is the full stable subcategory $\ker q\subset\mathcal B$ of objects $b$ with $q(b)\simeq0$.
\end{enumerate}
\end{definition}

\begin{definition}\label{def:verdier-quotient}
Let $\mathcal A\subset\mathcal B$ be a full stable subcategory of a small stable category. The \emph{Verdier quotient} $\mathcal B/\mathcal A$ is the localization of $\mathcal B$ at the morphisms whose cofiber lies in $\mathcal A$.
\end{definition}

The Verdier quotient is again stable and $\mathcal B\to\mathcal B/\mathcal A$ is the universal exact functor annihilating $\mathcal A$ \cite[\S5]{BGT}. It need not be idempotent complete, even when $\mathcal B$ is; this is the source of the difference between the two notions in the next definition.

\begin{definition}[{\cite[\S\S A.1 and~A.3]{HermKII}}]
\label{def:localizations}
Let $\mathcal A\xrightarrow{i}\mathcal B\xrightarrow{q}\mathcal C$ be exact functors in $\Catex$ with $i$ fully faithful and $q\circ i\simeq0$.
\begin{enumerate}[label=\textup{(\roman*)},leftmargin=*]
\item The sequence is a \emph{Verdier sequence} in $\Catex$ if the induced functor $\mathcal B/\mathcal A\to\mathcal C$ is an equivalence. An exact functor $q\colon \mathcal B\to\mathcal C$ is a \emph{Verdier localization} if $\ker q\to\mathcal B\to\mathcal C$ is a Verdier sequence, that is, if $\mathcal B/\ker q\simeq\mathcal C$.
\item The sequence is a \emph{short exact sequence} (or \emph{Karoubi sequence}) in $\Catperf$ if its terms are idempotent complete and the induced functor $(\mathcal B/\mathcal A)^\idem\to\mathcal C$ is an equivalence. An exact functor $q\colon \mathcal B\to\mathcal C$ in $\Catperf$ is a \emph{Karoubi localization} if $\ker q\to\mathcal B\to\mathcal C$ is a short exact sequence, that is, if $(\mathcal B/\ker q)^\idem\simeq\mathcal C$.
\end{enumerate}
\end{definition}

A Karoubi localization need not be essentially surjective: an object of the target is only a retract of an object in the image. This is precisely the difference between Verdier and Karoubi localizations. The following lemma of Thomason shows that the failure is measured by $K_0$. The class of $a'\oplus\Sigma a'$ vanishes, so the obstruction can always be removed by replacing $a'$ with $a'\oplus\Sigma a'$. We use this repeatedly to lift objects along the transition functors of towers in Sections~\ref{sec:chromatic} and~\ref{sec:localization}.

\begin{lemma}[Thomason {\cite[Theorem~2.1]{ThomasonClassification}}]\label{lem:thomason}
Let $q\colon \mathcal A\to\mathcal A'$ be a Karoubi localization. An object $a'\in\mathcal A'$ lies in the essential image of $q$ if and only if its class $[a']\in K_0(\mathcal A')$ lies in the image of $K_0(\mathcal A)\to K_0(\mathcal A')$. In particular, $a'\oplus\Sigma a'$ lies in the essential image of $q$ for every $a'\in\mathcal A'$.
\end{lemma}

\begin{definition}[{\cite[Definition~8.1]{BGT}}]
\label{def:localizing-invariant}
Let $\mathcal E$ be a presentable stable category. A \emph{localizing invariant} with values in $\mathcal E$ is a functor $E\colon \Catex\to\mathcal E$ that inverts Morita equivalences, preserves filtered colimits, and sends every sequence that becomes short exact after idempotent completion to a fiber sequence in $\mathcal E$. We write $\Fun_{\mathrm{loc}}(\Catex,\mathcal E)$ for the category of localizing invariants.
\end{definition}

Equivalently, a localizing invariant is a filtered-colimit-preserving functor on $\Catperf$ that sends short exact sequences to fiber sequences. Let $K\colon \Catperf\to\Sp$ be nonconnective algebraic K-theory. It is a localizing invariant. In particular, a Karoubi localization $q\colon \mathcal A\to\mathcal A'$ gives a fiber sequence
\begin{equation}\label{eq:localization-sequence}
 K(\ker q)\longrightarrow K(\mathcal A)\longrightarrow K(\mathcal A').
\end{equation}
Moreover, algebraic K-theory is characterized by the following universal property.

\begin{theorem}[Blumberg--Gepner--Tabuada
{\cite[Theorems~1.1 and~1.3]{BGT}}]\label{thm:bgt}
There exist a presentable stable category $\mathrm{Mot}_{\mathrm{loc}}$ and a localizing invariant $\mathcal U_{\mathrm{loc}}\colon \Catex\to\mathrm{Mot}_{\mathrm{loc}}$ with the following properties.
\begin{enumerate}[label=\textup{(\roman*)},leftmargin=*]
\item The invariant $\mathcal U_{\mathrm{loc}}$ is universal: for every presentable stable category $\mathcal E$, precomposition with $\mathcal U_{\mathrm{loc}}$ induces an equivalence
\[
 \Fun^{L}(\mathrm{Mot}_{\mathrm{loc}},\mathcal E)
 \xrightarrow{\ \sim\ }\Fun_{\mathrm{loc}}(\Catex,\mathcal E),
\]
where the left side denotes colimit-preserving functors.
\item Nonconnective algebraic K-theory is corepresented by the unit: for every $\mathcal A\in\Catperf$, there is a natural equivalence of spectra
\[
 K(\mathcal A)\simeq\Hom_{\mathrm{Mot}_{\mathrm{loc}}}
 \bigl(\mathcal U_{\mathrm{loc}}(\Sp^\omega),
 \mathcal U_{\mathrm{loc}}(\mathcal A)\bigr).
\]
\end{enumerate}
\end{theorem}

Algebraic K-theory commutes with filtered colimits. However, it does not commute with limits in general. There are two important exceptions: infinite products and pullbacks along Karoubi localizations.

\begin{theorem}[Kasprowski--Winges {\cite[Theorem~1.3]{KasprowskiWinges}}]\label{thm:k-products} For every family $\{\mathcal A_i\}_{i\in I}$ in $\Catperf$, the natural map
\[
 K\Bigl(\prod_{i\in I}\mathcal A_i\Bigr)\longrightarrow
 \prod_{i\in I}K(\mathcal A_i)
\]
is an equivalence.
\end{theorem}

\begin{proof}
See also \cite[Theorem~9.28]{EfimovLarge}.
\end{proof}

\begin{proposition}\label{prop:k-pullbacks}
Consider a pullback square in $\Catperf$
\[
 \begin{tikzcd}
 \mathcal P\arrow[r]\arrow[d,"q'"'] & \mathcal B\arrow[d,"q"]\\
 \mathcal A\arrow[r,"f"] & \mathcal C
 \end{tikzcd}
\]
in which $q$ is a Karoubi localization. Then $K$ takes it to a cartesian square of spectra.
\end{proposition}

\begin{proof}
The functor $q'$ is again a Karoubi localization since Karoubi localizations are closed under pullbacks \cite[Corollary~A.3.11]{HermKII}. Moreover, $\ker q'\xrightarrow{\sim}\ker q$. Applying \eqref{eq:localization-sequence} gives a map of fiber sequences
\[
 \begin{tikzcd}
 K(\ker q')\arrow[r]\arrow[d,"\simeq"'] & K(\mathcal P)\arrow[r,"K(q')"]
 \arrow[d] & K(\mathcal A)\arrow[d,"K(f)"]\\
 K(\ker q)\arrow[r] & K(\mathcal B)\arrow[r,"K(q)"] & K(\mathcal C).
 \end{tikzcd}
\]
The left vertical map is an equivalence, so the right square is cartesian.
\end{proof}

\begin{example}[Zariski descent]\label{ex:zariski-descent}
Let $X$ be a quasi-compact quasi-separated scheme covered by quasi-compact open subschemes $U$ and $V$. Restriction gives a pullback square
\[
 \begin{tikzcd}
 \Perf(X)\arrow[r]\arrow[d] & \Perf(V)\arrow[d]\\
 \Perf(U)\arrow[r] & \Perf(U\cap V)
 \end{tikzcd}
\]
in which $\Perf(V)\to\Perf(U\cap V)$ is a Karoubi localization whose kernel consists of the perfect complexes on $V$ supported on $X\setminus U$ \cite{ThomasonTrobaugh}. By Proposition~\ref{prop:k-pullbacks}, $K(X)\simeq K(U)\times_{K(U\cap V)}K(V)$.
\end{example}

\subsection{Compactly generated categories and localizations}
\label{subsec:compactly-generated}
Algebraic K-theory can also be defined for large categories. A compactly generated category $\mathcal C$ is determined by its small subcategory $\mathcal C^\omega$ of compact objects (Theorem~\ref{thm:ind}), and its K-theory is defined to be $K(\mathcal C^\omega)$. In this subsection we recall the relevant notions for large categories and compare localizations in the small and large settings.

\begin{definition}\label{def:large-categories}
Let $\kappa$ be a regular cardinal.
\begin{enumerate}[label=\textup{(\roman*)},leftmargin=*]
\item $\PrL$ denotes the category of presentable stable categories and colimit-preserving functors. Every morphism $F$ in $\PrL$ admits a right adjoint $F^R$ by the adjoint functor theorem.
\item Let $\mathcal C\in\PrL$. An object $x\in\mathcal C$ is \emph{$\kappa$-compact} if for every $\kappa$-filtered diagram $(y_i)_{i\in I}$ in $\mathcal C$, the natural map
\[
 \varinjlim_{i\in I}\Hom_{\mathcal C}(x,y_i)\longrightarrow
 \Hom_{\mathcal C}\Bigl(x,\varinjlim_{i\in I}y_i\Bigr)
\]
is an equivalence. We write $\mathcal C^\kappa\subset\mathcal C$ for the full subcategory of $\kappa$-compact objects. We say that $x$ is \emph{compact} if it is $\omega$-compact.
\item Let $\mathcal A$ be a small category. The \emph{$\kappa$-Ind-completion} $\Ind_\kappa(\mathcal A)$ of $\mathcal A$ is the category obtained from $\mathcal A$ by freely adjoining $\kappa$-filtered colimits \cite[\S5.3.5]{LurieHTT}. We write $\Ind(\mathcal A)=\Ind_\omega(\mathcal A)$ and call it the \emph{Ind-completion} of $\mathcal A$.
\item Let $\mathcal C\in\PrL$. Since $\mathcal C^\kappa$ is essentially small and $\mathcal C$ admits $\kappa$-filtered colimits, the inclusion $\mathcal C^\kappa\subset\mathcal C$ extends uniquely to a functor
\[
 \Ind_\kappa(\mathcal C^\kappa)\longrightarrow\mathcal C
\]
preserving $\kappa$-filtered colimits. We say that $\mathcal C$ is \emph{$\kappa$-compactly generated} if this functor is an equivalence. We say that $\mathcal C$ is \emph{compactly generated} if it is $\omega$-compactly generated.
\item $\Catcg\subset\PrL$ denotes the subcategory of compactly generated categories and functors preserving compact objects.
\end{enumerate}
\end{definition}

\begin{remark}\label{rem:compact-preserving}
A morphism $F$ in $\PrL$ between compactly generated categories preserves compact objects if and only if $F^R$ preserves colimits. In the literature, a morphism in $\PrL$ whose right adjoint preserves colimits is called \emph{strongly continuous} \cite{EfimovLarge}; see Definition~\ref{def:strongly-continuous}.
\end{remark}

The following theorem says that $\Catperf$ is equivalent to $\Catcg$ via the Ind-completion functor with inverse given by taking compact objects. In particular, the K-theory of a compactly generated category $\mathcal C$ is the K-theory of the small category $\mathcal C^\omega$.

\begin{theorem}[{\cite[\S\S5.3.5 and~5.5.7]{LurieHTT}}]\label{thm:ind}
\leavevmode
\begin{enumerate}[label=\textup{(\roman*)},leftmargin=*]
\item For $\mathcal A\in\Catex$, the category $\Ind(\mathcal A)$ is compactly generated and $\Ind(\mathcal A)^\omega\simeq\mathcal A^\idem$.
\item Every exact functor $f\colon \mathcal A\to\mathcal B$ extends uniquely to a colimit-preserving functor $\Ind(f)$ from $\Ind(\mathcal A)$ to $\Ind(\mathcal B)$, and $\Ind(f)$ preserves compact objects.
\item The functor $\Ind$ restricts to an equivalence
\[
 \Ind\colon \Catperf\xrightarrow{\ \sim\ }\Catcg,
\]
with inverse $\mathcal C\mapsto\mathcal C^\omega$.
\end{enumerate}
\end{theorem}

We now introduce localizations of large categories and compare them with the localizations of Definition~\ref{def:localizations}.

\begin{definition}\label{def:large-localizations}
\leavevmode
\begin{enumerate}[label=\textup{(\roman*)},leftmargin=*]
\item A morphism $F\colon \mathcal C\to\mathcal D$ in $\PrL$ is a \emph{localization} if its right adjoint $F^R$ is fully faithful.
\item A localization $F\colon \mathcal C\to\mathcal D$ between compactly generated categories is \emph{finite} if $\ker F$ is generated under colimits by $\ker F\cap\mathcal C^\omega$ \cite{MillerFinite}.
\item A morphism $q\colon \mathcal A\to\mathcal B$ in $\Catperf$ is a \emph{homological epimorphism} if $\Ind(q)$ is a localization \cite[Definition~2.9]{EfimovLarge}.
\end{enumerate}
\end{definition}

The small and large notions are compared as follows. Part~(i) is the Neeman--Thomason localization theorem \cite[Theorem~2.1]{NeemanConnection}, and part~(ii) can be found in \cite[Proposition~5.13]{BGT} and \cite[Theorem~A.3.12]{HermKII}.

\begin{proposition}\label{prop:neeman-thomason}
\leavevmode
\begin{enumerate}[label=\textup{(\roman*)},leftmargin=*]
\item Let $\mathcal C$ be a compactly generated presentable stable category and let $\mathcal N\subset\mathcal C^\omega$ be a full stable subcategory. Then $\mathcal C/\Ind(\mathcal N)$ is compactly generated, the quotient functor preserves compact objects, and it induces an equivalence
\[
 (\mathcal C^\omega/\mathcal N)^\idem\xrightarrow{\ \sim\ }
 \bigl(\mathcal C/\Ind(\mathcal N)\bigr)^\omega.
\]
\item An exact functor $q\colon \mathcal A\to\mathcal A'$ in $\Catperf$ is a Karoubi localization if and only if $\Ind(q)$ is a finite localization with kernel $\Ind(\ker q)$.
\item Every Karoubi localization is a homological epimorphism.
\end{enumerate}
\end{proposition}

\begin{example}\label{ex:smashing-not-finite}
The converse of Proposition~\ref{prop:neeman-thomason}\textup{(iii)} fails. By the smash product theorem \cite[\S7.5]{RavenelNilpotence}, $L_n$ is a localization between compactly generated categories which preserves compact objects, with kernel
\[
 \ker(L_n)=\{X\in\Spp\mid E_n\otimes X=0\}.
\]
Hence the induced functor $q\colon \Spp^\omega\to\Perf(L_n\Sph)$ is a homological epimorphism with $\Ind(q)\simeq L_n$. Its kernel $\ker q=\ker(L_n)^\omega$ consists of the finite spectra of type greater than $n$, so $\Ind(\ker(L_n)^\omega)=\ker(L_n^f)$ by definition \cite{MillerFinite}. By Proposition~\ref{prop:neeman-thomason}\textup{(ii)}, $q$ is a Karoubi localization if and only if $\ker(L_n)$ is compactly generated, that is, if and only if $L_n^f\simeq L_n$. The disproof of the telescope conjecture \cite{BHLS} shows that this fails for every $n\geq2$.
\end{example}

\subsection{Dualizable categories and compact morphisms}
\label{subsec:dualizable}
The category $\PrL$ carries the Lurie tensor product, with unit $\Sp$. A presentable stable category is \emph{dualizable} if it is a dualizable object of this symmetric monoidal category. Throughout this subsection, let $\mathcal C$ be a presentable stable category.

\begin{example}\label{ex:dualizable}
\leavevmode
\begin{enumerate}[label=\textup{(\roman*)},leftmargin=*]
\item Every compactly generated category $\Ind(\mathcal A)$ is dualizable, with dual $\Ind(\mathcal A^{\mathrm{op}})$ \cite[Lemma~2.9.5]{KNP}.
\item Let $X$ be a locally compact Hausdorff space. Then $\Shv(X;\Sp)$ is dualizable \cite[Example~3.27]{EfimovLarge}; see Example~\ref{ex:sheaves-compact-morphisms} below. It is compactly generated if and only if $X$ is locally profinite \cite[Corollary~11.18]{EfimovLarge}. For instance, $\Shv(\mathbb R;\Sp)$ has no nonzero compact objects.
\end{enumerate}
\end{example}

Thus a dualizable category may have too few compact objects to be generated by them. Instead, it has enough compact morphisms: it is generated under colimits by colimits of sequences with compact transition maps (Theorem~\ref{thm:dualizable}).

\begin{definition}[{\cite[Definition~3.37]{EfimovLarge}, \cite[Definition~2.2.11]{KNP}}]\label{def:compact-morphism}
\leavevmode
\begin{enumerate}[label=\textup{(\roman*)},leftmargin=*]
\item A morphism $f\colon x\to y$ in $\mathcal C$ is \emph{compact} if for every filtered diagram $(z_i)_{i\in I}$ in $\mathcal C$ and every morphism $g\colon y\to\colim_iz_i$, the composite $g\circ f$ factors through $z_i$ for some $i\in I$.
\item An object $x\in\mathcal C$ is \emph{compactly exhaustible} if $x\simeq\colim_{i\in\mathbb N}x_i$ for a sequence whose transition maps $f_i\colon x_i\to x_{i+1}$ are compact.
\end{enumerate}
\end{definition}

\begin{example}\label{ex:sheaves-compact-morphisms}
Let $X$ be a locally compact Hausdorff space. For an open subset $U\subset X$, let $\mathbb S[U]\in\Shv(X;\Sp)$ be the sheaf corepresenting evaluation at $U$, so that $\Hom(\mathbb S[U],\mathcal F)\simeq\mathcal F(U)$. These sheaves generate $\Shv(X;\Sp)$ under colimits. Although $\Shv(X;\Sp)$ has few compact objects (Example~\ref{ex:dualizable}), it has many compact morphisms.
\begin{enumerate}[label=\textup{(\roman*)},leftmargin=*]
\item If $U\subset K\subset V$ with $U,V$ open and $K$ compact, then $\mathbb S[U]\to\mathbb S[V]$ is a compact morphism. Indeed, the restriction $\mathcal F(V)\to\mathcal F(U)$ factors through $\Gamma(K;\mathcal F)$, and $\Gamma(K;-)$ commutes with filtered colimits.
\item Every point $x$ of an open subset $V$ has an open neighborhood of the form $U_\infty=\bigcup_nU_n\subset V$ with $U_n\subset K_n\subset U_{n+1}$ for compact $K_n$. Then $\mathbb S[U_\infty]\simeq\colim_n\mathbb S[U_n]$ is compactly exhaustible by (i). Such open subsets are closed under finite unions, so $\mathbb S[V]$ is a filtered colimit of compactly exhaustible objects.
\end{enumerate}
Hence $\Shv(X;\Sp)$ is generated under colimits by compactly exhaustible objects, and it is dualizable by Theorem~\ref{thm:dualizable} below. See the proof of \cite[Proposition~2.2.20]{KNP} for details.
\end{example}

\begin{lemma}[{\cite[Lemmas~2.2.2 and~2.2.10]{KNP}}]\label{prop:compact-morphism-basic}
\leavevmode
\begin{enumerate}[label=\textup{(\roman*)},leftmargin=*]
\item An object $x\in\mathcal C$ is compact if and only if $\id_x$ is a compact morphism.
\item Compact morphisms form a two-sided ideal: if $f$ is compact, then so is $h\circ f\circ k$ for all composable morphisms $h$ and $k$.
\end{enumerate}
\end{lemma}

\begin{theorem}[Lurie, Clausen--Scholze]\label{thm:dualizable}
The following are equivalent.
\begin{enumerate}[label=\textup{(\roman*)},leftmargin=*]
\item $\mathcal C$ is dualizable.
\item $\mathcal C$ is a retract in $\PrL$ of a compactly generated category.
\item $\mathcal C$ is generated under colimits by compactly exhaustible objects.
\item The colimit functor $\colim\colon \Ind(\mathcal C)\to\mathcal C$ admits a left adjoint $\yhat\colon \mathcal C\to\Ind(\mathcal C)$.
\item $\mathcal C$ is $\omega_1$-compactly generated and the colimit functor $\colim\colon \Ind(\mathcal C^{\omega_1})\to\mathcal C$ admits a left adjoint $\yhat\colon \mathcal C\to\Ind(\mathcal C^{\omega_1})$.
\item Filtered colimits in $\mathcal C$ distribute over products (Grothendieck's axiom (AB6)): for every family of filtered diagrams $(x_{k,i})_{i\in I_k}$ in $\mathcal C$, indexed by a set $K$, the natural map
\[
 \colim_{(i_k)\in\prod_kI_k}\ \prod_{k\in K}x_{k,i_k}
 \longrightarrow
 \prod_{k\in K}\ \colim_{i\in I_k}x_{k,i}
\]
is an equivalence.
\end{enumerate}
\end{theorem}

\begin{proof}
See \cite[Theorems~2.2.15 and~2.9.2]{KNP} and \cite[Propositions~3.3 and~3.51]{EfimovLarge}.
\end{proof}

\begin{example}\label{ex:ker-Ln}
The inclusion $\ker(L_n)\subset\Spp$ has a colimit-preserving right adjoint $X\mapsto\fib(X\to L_nX)$, so $\ker(L_n)$ is dualizable. It is not compactly generated for $n\geq2$ by Example~\ref{ex:smashing-not-finite}.
\end{example}

\begin{definition}\label{def:strongly-continuous}
A morphism $F\colon \mathcal C\to\mathcal D$ in $\PrL$ is \emph{strongly continuous} if its right adjoint $F^R$ preserves colimits. We denote by $\Catdual\subset\PrL$ the subcategory whose objects are the dualizable categories and whose morphisms are the strongly continuous functors.
\end{definition}

A morphism in $\PrL$ with compactly generated source is strongly continuous if and only if it preserves compact objects. Therefore, $\Ind\colon \Catperf\to\Catdual$ is fully faithful, with essential image the compactly generated categories.

\begin{proposition}[Efimov {\cite[\S3]{EfimovLarge}}]\label{prop:compact-morphisms}
Let $\mathcal C$ be a dualizable category.
\begin{enumerate}[label=\textup{(\roman*)},leftmargin=*]
\item A morphism $f\colon a\to b$ is compact if and only if the induced map $\yon(a)\to\yon(b)$ of representable ind-objects factors through the canonical map $\yhat(b)\to\yon(b)$. Here $\yon\colon \mathcal C\to\Ind(\mathcal C)$ is the Yoneda embedding.
\item Every compact morphism is a composite of two compact morphisms.
\item An object $x\in\mathcal C$ is $\omega_1$-compact if and only if $x\simeq\colim_{n\in\mathbb N}x_n$ for a sequence whose transition maps $f_n\colon x_n\to x_{n+1}$ are compact. The objects $x_n$ can be chosen to be $\omega_1$-compact.
\item A morphism $F\colon \mathcal C\to\mathcal D$ in $\PrL$ between dualizable categories is strongly continuous if and only if it preserves $\omega_1$-compact objects and compact morphisms between them. In particular, strongly continuous functors preserve compact objects and all compact morphisms.
\end{enumerate}
\end{proposition}

\begin{lemma}\label{lem:compact-morphism-cg}
A morphism in a compactly generated category is compact if and only if it factors through a compact object.
\end{lemma}

\begin{proof}
A morphism which factors through a compact object is compact by the ideal property. Conversely, let $f\colon x\to y$ be compact and write $y$ as a filtered colimit of compact objects $y_i$. Applying the definition to the identity of $y\simeq\colim_iy_i$ shows that $f$ factors through some $y_i$.
\end{proof}

The following criterion will be used in Section~\ref{sec:localization} to prove that the dualizable limit is compactly generated.

\begin{proposition}\label{prop:cg-criterion}
A dualizable category $\mathcal C$ is compactly generated if and only if every compact morphism between $\omega_1$-compact objects of $\mathcal C$ factors through a compact object.
\end{proposition}

\begin{proof}
One direction is Lemma~\ref{lem:compact-morphism-cg}. For the other direction, suppose that every compact morphism between $\omega_1$-compact objects factors through a compact object, and let $x\in\mathcal C^{\omega_1}$. Proposition~\ref{prop:compact-morphisms}\textup{(iii)} lets us write $x\simeq\colim_nx_n$ with $x_n\in\mathcal C^{\omega_1}$ and compact transition maps $f_n\colon x_n\to x_{n+1}$. Choose factorizations $x_n\to c_n\to x_{n+1}$ of $f_n$ with $c_n$ compact. The sequence
\[
 x_1\longrightarrow c_1\longrightarrow x_2\longrightarrow c_2
 \longrightarrow\cdots
\]
contains $(x_n)$ and $(c_n)$ as cofinal subsequences, so $x\simeq\colim_nc_n$. Thus every $\omega_1$-compact object lies in the localizing subcategory generated by $\mathcal C^\omega$, and hence $\mathcal C$ is compactly generated.
\end{proof}

\subsection{Calkin categories and continuous K-theory}
\label{subsec:continuous-k-theory}
Efimov extended algebraic K-theory from compactly generated categories to dualizable categories \cite{EfimovLarge}. The starting point is that every dualizable category $\mathcal C$ sits in a short exact sequence (Definition~\ref{def:ses-dual})
\[
 0\longrightarrow\mathcal C\xrightarrow{\ \yhat\ }\Ind(\mathcal C^\kappa)
 \longrightarrow\Ind(\mathcal C^\kappa)/\yhat(\mathcal C)
 \longrightarrow0
\]
for every uncountable regular cardinal $\kappa$; here $\Ind(\mathcal C^\kappa)$ and the quotient are compactly generated. The category $\mathcal C^\kappa$ admits countable coproducts, so $K(\mathcal C^\kappa)=0$ by the Eilenberg swindle. Hence any localizing invariant extending $K$ must take the value
\[
 \Kcont(\mathcal C)\simeq
 \Omega K\Bigl(\bigl(\Ind(\mathcal C^\kappa)/\yhat(\mathcal C)\bigr)^\omega\Bigr)
\]
on $\mathcal C$, and Efimov showed that this formula defines such an invariant.

\begin{definition}\label{def:ses-dual}
A sequence $\mathcal C\xrightarrow{\ F\ }\mathcal D\xrightarrow{\ G\ }\mathcal E$ in $\Catdual$ is a \emph{short exact sequence} if $F$ is fully faithful, $G\circ F\simeq0$, and $G$ induces an equivalence $\mathcal D/F(\mathcal C)\simeq\mathcal E$.
\end{definition}

\begin{proposition}[Efimov {\cite[Propositions~3.8 and~3.10]{EfimovLarge}}]\label{prop:quotients}
Let $\mathcal D$ be a dualizable category.
\begin{enumerate}[label=\textup{(\roman*)},leftmargin=*]
\item Every fully faithful strongly continuous functor $F\colon \mathcal C\to\mathcal D$ in $\PrL$ gives a short exact sequence $\mathcal C\to\mathcal D\to\mathcal D/\mathcal C$ in $\Catdual$.
\item Let $\mathcal A\subset\mathcal D^\omega$ be a full stable subcategory. Then $\Ind(\mathcal A)\to\mathcal D$ is fully faithful and strongly continuous, and the quotient functor induces an equivalence
\[
 (\mathcal D^\omega/\mathcal A)^\idem\xrightarrow{\ \sim\ }
 \bigl(\mathcal D/\Ind(\mathcal A)\bigr)^\omega.
\]
Moreover, for every compact object $x$ of $\mathcal D/\Ind(\mathcal A)$, the object $x\oplus\Sigma x$ lifts to a compact object of $\mathcal D$.
\end{enumerate}
\end{proposition}

Fix an uncountable regular cardinal $\kappa$ and a dualizable category $\mathcal C$. The functor $\yhat\colon \mathcal C\to\Ind(\mathcal C^\kappa)$ is fully faithful and strongly continuous.

\begin{definition}[{\cite[Definition~3.58]{EfimovLarge}}]
\label{def:calkin}
The \emph{continuous $\kappa$-Calkin category} of $\mathcal C$ is
\[
 \Calkc_\kappa(\mathcal C)=
 \bigl(\Ind(\mathcal C^\kappa)/\yhat(\mathcal C)\bigr)^\omega .
\]
\end{definition}

By Proposition~\ref{prop:quotients} and \cite[Definition~3.58]{EfimovLarge}, there is a short exact sequence in $\Catdual$
\begin{equation}\label{eq:calkin-sequence}
 \mathcal C\xrightarrow{\ \yhat\ }\Ind(\mathcal C^\kappa)
 \longrightarrow\Ind\bigl(\Calkc_\kappa(\mathcal C)\bigr),
\end{equation}
which is functorial in $\mathcal C\in\Catdual$. If $\mathcal C=\Ind(\mathcal A)$ is compactly generated, then $\Calkc_\kappa(\mathcal C)\simeq(\Ind(\mathcal A)^\kappa/\mathcal A)^\idem$ \cite[Proposition~3.59]{EfimovLarge}. As explained above, this leads to the following definition.
\begin{definition}[{\cite[Definition~9.5]{EfimovLarge}}]
\label{def:continuous-k-theory}
The \emph{continuous K-theory} of a dualizable category $\mathcal C$ is
\[
 \Kcont(\mathcal C)=\Omega K\bigl(\Calkc_{\kappa}(\mathcal C)\bigr).
\]
\end{definition}

\begin{theorem}[Efimov {\cite[Propositions~9.6--9.8, Theorems~9.10
and~9.28]{EfimovLarge}}]\label{thm:continuous-k-theory}
\leavevmode
\begin{enumerate}[label=\textup{(\roman*)},leftmargin=*]
\item The diagram
\[
 \begin{tikzcd}
  \Catperf\ar[r,"\Ind"]\ar[dr,"K"'] & \Catdual\ar[d,"\Kcont"]\\
  & \Sp
 \end{tikzcd}
\]
commutes, that is, $\Kcont(\Ind(\mathcal A))\simeq K(\mathcal A)$ naturally in $\mathcal A\in\Catperf$.
\item The functor $\Kcont$ sends short exact sequences in $\Catdual$ to fiber sequences.
\item The functor $\Kcont$ commutes with filtered colimits and with arbitrary products in $\Catdual$.
\item The functor $\Kcont$ is the unique localizing invariant $\Catdual\to\Sp$ which commutes with filtered colimits and makes the diagram in \textup{(i)} commute.
\end{enumerate}
\end{theorem}

\subsection{Limits of dualizable categories}\label{subsec:limits}
The category $\Catdual$ has all small limits and colimits. Colimits are easy to describe: the inclusion $\Catdual\to\PrL$ preserves colimits \cite[Proposition~3.63]{EfimovLarge}. Limits are more subtle since this inclusion does not preserve them. We use the following notation throughout this paper.
\begin{itemize}
\item $\varprojlim_i\mathcal C_i$ denotes the limit in $\PrL$ of a diagram $i\mapsto\mathcal C_i$ in $\PrL$; it is computed on the underlying large categories \cite[Proposition~5.5.3.13]{LurieHTT}.
\item $\varprojlim_i\mathcal A_i$ denotes the limit in $\Catperf$ of a diagram $i\mapsto\mathcal A_i$ in $\Catperf$; it is computed on the underlying categories.
\item $\limdual_i\mathcal C_i$ denotes the limit in $\Catdual$ of a diagram $i\mapsto\mathcal C_i$ in $\Catdual$; the projections $\limdual_i\mathcal C_i\to\mathcal C_i$ induce a comparison functor in $\PrL$
\begin{equation}\label{eq:limit-comparison}
 \limdual_i\mathcal C_i\longrightarrow\varprojlim_i\mathcal C_i.
\end{equation}
\end{itemize}

\begin{example}\label{ex:limit-failures}
The functor \eqref{eq:limit-comparison} can fail to be an equivalence in three different ways.
\begin{enumerate}[label=\textup{(\roman*)},leftmargin=*]
\item \emph{The limit in $\PrL$ need not be dualizable.} Let $k$ be a field and let $G\colon \mathcal D(k[x,y])\to\mathcal D(k[x^{\pm1}])$ be the base change along the ring map $x\mapsto x$, $y\mapsto0$. Then $G$ is strongly continuous, but its kernel in $\PrL$
\[
 \ker(G)=\bigl\{M\in\mathcal D(k[x,y])\bigm|M[x^{-1}]/y=0\bigr\}
\]
is not dualizable \cite[Example~7.11]{EfimovLarge}.
\item \emph{The limit in $\PrL$ can be dualizable while the projections are not strongly continuous.} The kernel of $\mathcal D(\Z_p)\to\mathcal D(\F_p)$ is $\mathcal D(\Q_p)$, which is compactly generated. However, the inclusion $\mathcal D(\Q_p)\to\mathcal D(\Z_p)$ does not preserve the compact object $\Q_p$, so it is not strongly continuous. In fact, $\kerdual\bigl(\mathcal D(\Z_p)\to\mathcal D(\F_p)\bigr)=0$ \cite[Example~3.84]{EfimovLarge}.
\item \emph{Even if the limit in $\PrL$ is dualizable and the projections are strongly continuous, it can differ from the dualizable limit.} The limit $\varprojlim_m\mathcal D(\Z/p^m)$ in $\PrL$ is the category $\mathcal D(\Z)^\wedge_p$ of derived $p$-complete objects of $\mathcal D(\Z)$, which is compactly generated, and its projections to $\mathcal D(\Z/p^m)$ are strongly continuous. The dualizable limit $\limdual_m\mathcal D(\Z/p^m)$ is instead Efimov's category $\Nuc(\Z_p)$ of nuclear modules \cite{EfimovLimits}.
\end{enumerate}
\end{example}

Nevertheless, the dualizable limit can be described directly in the following important cases. We begin with kernels.

\begin{theorem}[Efimov {\cite[Lemma~3.82 and Proposition~3.83]{EfimovLarge}}]
\label{thm:dualizable-kernel}
Let $F\colon \mathcal C\to\mathcal D$ be a strongly continuous functor between dualizable categories and let $\kerdual(F)$ denote its fiber in $\Catdual$.
\begin{enumerate}[label=\textup{(\roman*)},leftmargin=*]
\item The category $\kerdual(F)$ is the largest full dualizable subcategory of $\ker(F)$ whose inclusion into $\mathcal C$ is strongly continuous.
\item Explicitly, $\kerdual(F)$ is the localizing subcategory of $\mathcal C$ generated by the objects $\colim_{a\in\Q}x_a$, where $a\mapsto x_a$ is a functor $(\Q,\leq)\to\ker(F)$ such that $x_a\to x_b$ is a compact morphism in $\mathcal C$ for all $a<b$.
\end{enumerate}
\end{theorem}

\begin{remark}\label{rem:dualizable-kernel}
If $F$ is a localization, then $\kerdual(F)=\ker(F)$: the inclusion $\ker(F)\subset\mathcal C$ has the colimit-preserving right adjoint $x\mapsto\fib(x\to F^RF(x))$, and $\ker(F)$ is dualizable by Proposition~\ref{prop:quotients}. In general $\kerdual(F)$ can be much smaller than $\ker(F)$; see Example~\ref{ex:limit-failures}\textup{(ii)}.
\end{remark}

Next we consider products. We write $\prod_i^{\mathrm{dual}}$ for products in $\Catdual$.

\begin{theorem}[Efimov {\cite[Proposition~3.103]{EfimovLarge}}]
\label{thm:dualizable-products}
Let $(\mathcal C_i)_{i\in I}$ be a family of dualizable categories and let $\kappa$ be an uncountable regular cardinal.
\begin{enumerate}[label=\textup{(\roman*)},leftmargin=*]
\item There is a short exact sequence in $\Catdual$
\[
 \prod_i\nolimits^{\mathrm{dual}}\mathcal C_i\longrightarrow
 \Ind\Bigl(\prod_i\mathcal C_i^\kappa\Bigr)\longrightarrow
 \Ind\Bigl(\prod_i\Calkc_\kappa(\mathcal C_i)\Bigr).
\]
\item If $\mathcal C_i=\Ind(\mathcal A_i)$ with $\mathcal A_i\in\Catperf$ for all $i$, then
\[
 \prod_i\nolimits^{\mathrm{dual}}\Ind(\mathcal A_i)\simeq
 \Ind\Bigl(\prod_i\mathcal A_i\Bigr).
\]
In other words, $\Ind\colon \Catperf\to\Catdual$ preserves products.
\end{enumerate}
\end{theorem}

Finally we consider pullbacks along localizations. The following is the dualizable version of Proposition~\ref{prop:k-pullbacks}.

\begin{theorem}[Efimov {\cite[Propositions~3.86 and~9.11]{EfimovLarge}}]
\label{thm:dualizable-pullbacks}
Consider a pullback square in $\PrL$
\[
 \begin{tikzcd}
 \mathcal P\arrow[r]\arrow[d,"q'"'] & \mathcal B\arrow[d,"q"]\\
 \mathcal A\arrow[r,"f"] & \mathcal C
 \end{tikzcd}
\]
in which $f$ and $q$ are morphisms in $\Catdual$ and $q$ is a localization.
\begin{enumerate}[label=\textup{(\roman*)},leftmargin=*]
\item The square is also a pullback square in $\Catdual$, that is, $\mathcal A\times^{\mathrm{dual}}_{\mathcal C}\mathcal B\simeq \mathcal A\times_{\mathcal C}\mathcal B$. Moreover, $q'$ is again a localization.
\item The functor $\Kcont$ takes this square to a cartesian square of spectra.
\end{enumerate}
\end{theorem}

In general, the dualizable limit is described as follows.

\begin{theorem}[Efimov {\cite[Theorem~3.91]{EfimovLarge}}]
\label{thm:dualizable-limits}
Let $i\mapsto\mathcal C_i$ be a diagram in $\Catdual$. Its limit in $\Catdual$ exists, and for every uncountable regular cardinal $\kappa$, there is an equivalence
\[
 \limdual_i\mathcal C_i\simeq
 \kerdual\Bigl(\Ind\bigl(\varprojlim_i\mathcal C_i^\kappa\bigr)
 \longrightarrow
 \Ind\bigl(\varprojlim_i\Calkc_\kappa(\mathcal C_i)\bigr)\Bigr),
\]
where the limits on the right-hand side are taken in $\Catperf$.
\end{theorem}

The compact objects of a dualizable limit are nevertheless computed termwise.

\begin{proposition}\label{prop:compact-objects-of-limits}
\leavevmode
\begin{enumerate}[label=\textup{(\roman*)},leftmargin=*]
\item The functor $\Ind\colon \Catperf\to\Catdual$ is left adjoint to $(-)^\omega\colon \Catdual\to\Catperf$.
\item For every diagram $i\mapsto\mathcal C_i$ in $\Catdual$, there is a canonical equivalence
\[
 \bigl(\limdual_i\mathcal C_i\bigr)^\omega\simeq
 \varprojlim_i\mathcal C_i^\omega,
\]
where the limit on the right-hand side is taken in $\Catperf$.
\item The induced functor
\begin{equation}\label{eq:ind-of-compact-limit}
 \Ind\bigl(\varprojlim_i\mathcal C_i^\omega\bigr)\longrightarrow
 \limdual_i\mathcal C_i
\end{equation}
is fully faithful and strongly continuous. It is an equivalence if and only if $\limdual_i\mathcal C_i$ is compactly generated.
\end{enumerate}
\end{proposition}

\begin{proof}
For \textup{(i)}, let $\mathcal A\in\Catperf$ and $\mathcal D\in\Catdual$. A strongly continuous functor $\Ind(\mathcal A)\to\mathcal D$ preserves compact objects, so it restricts to an exact functor $\mathcal A\to\mathcal D^\omega$. Conversely, an exact functor $\mathcal A\to\mathcal D^\omega$ extends uniquely to a colimit-preserving functor $\Ind(\mathcal A)\to\mathcal D$, which preserves compact objects and is therefore strongly continuous. Part~\textup{(ii)} follows from \textup{(i)} since the right adjoint $(-)^\omega\colon \Catdual\to\Catperf$ preserves limits. For \textup{(iii)}, see \cite[Theorem~3.91]{EfimovLarge}.
\end{proof}

Theorem~\ref{thm:dualizable-limits} realizes the dualizable limit inside $\Ind(\varprojlim_i\mathcal C_i^\kappa)$. Clausen's description \cite[\S2.7]{KNP} instead realizes it inside $\Ind(\varprojlim_i\mathcal C_i)$, which makes the comparison functor \eqref{eq:limit-comparison} explicit. We use it for the chromatic and telescopic towers in Section~\ref{sec:chromatic}.

Let $(\mathcal C_i)_{i\in I}$ be a diagram in $\Catdual$ with limit $\mathcal C=\varprojlim_i\mathcal C_i$ in $\PrL$ and projections $p_i\colon \mathcal C\to\mathcal C_i$.
\begin{definition}[{\cite[\S2.7]{KNP}}]\label{def:compactly-assembled-core}
\leavevmode
\begin{enumerate}[label=\textup{(\roman*)},leftmargin=*]
\item A morphism $f$ of $\mathcal C$ is \emph{pointwise compact} if $p_i(f)$ is a compact morphism of $\mathcal C_i$ for every $i$.
\item Let $\mathcal C^{\mathrm{ca}}\subset\Ind(\mathcal C)$ be the full subcategory generated under colimits by the formal colimits $\text{``}\colim\text{''}_{\alpha\in\Q}X_\alpha$, where $X\colon (\Q,\leq)\to\mathcal C$ is a functor such that $X_\alpha\to X_\beta$ is pointwise compact for all $\alpha<\beta$.
\item The colimit functor $\Ind(\mathcal C)\to\mathcal C$ restricts to a colimit-preserving functor
\[
 \varepsilon\colon \mathcal C^{\mathrm{ca}}\longrightarrow\mathcal C.
\]
\end{enumerate}
\end{definition}

\begin{theorem}[Clausen]
\label{thm:clausen-limits}
In the situation of Definition~\ref{def:compactly-assembled-core}, the following hold.
\begin{enumerate}[label=\textup{(\roman*)},leftmargin=*]
\item The category $\mathcal C^{\mathrm{ca}}$ is dualizable and $\varepsilon$ sends compact morphisms in $\mathcal C^{\mathrm{ca}}$ to pointwise compact morphisms in $\mathcal C=\varprojlim_i\mathcal C_i$.
\item The category $\mathcal C^{\mathrm{ca}}$ satisfies the following universal property. For every dualizable category $\mathcal D$ and every colimit-preserving functor $F\colon \mathcal D\to\mathcal C$ sending compact morphisms to pointwise compact morphisms, there is an essentially unique strongly continuous functor $\widetilde F$ making the following diagram commute.
\[
 \begin{tikzcd}
  & \mathcal C^{\mathrm{ca}}\arrow[d,"\varepsilon"]\\
  \mathcal D\arrow[ur,dashed,"\widetilde F"]\arrow[r,"F"'] & \mathcal C
 \end{tikzcd}
\]
\item The category $\mathcal C^{\mathrm{ca}}$ is exhibited as the limit $\limdual_i\mathcal C_i$ by the functors $p_i\circ\varepsilon$. Moreover, $\varepsilon$ is the comparison functor \eqref{eq:limit-comparison}.
\end{enumerate}
\end{theorem}

\begin{proof}
See \cite[Theorem~2.7.5, Proposition~2.7.10, and Corollary~2.7.11]{KNP}.
\end{proof}

\begin{remark}\label{rem:clausen-why}
The category $\mathcal C^{\mathrm{ca}}$ is the \emph{compactly assembled core} $(\mathcal C,S)^{\mathrm{ca}}$ of \cite[\S2.7]{KNP}, where $S$ is the class of pointwise compact morphisms. In \cite{KNP} it is defined by the universal property \textup{(ii)} and one shows that it admits the explicit description of Definition~\ref{def:compactly-assembled-core} \cite[Theorem~2.7.5]{KNP}. Part~\textup{(iii)} then follows from \textup{(ii)}: for a dualizable category $\mathcal D$, a strongly continuous functor $\mathcal D\to\limdual_i\mathcal C_i$ is a compatible family of strongly continuous functors $\mathcal D\to\mathcal C_i$, that is, a colimit-preserving functor $\mathcal D\to\varprojlim_i\mathcal C_i$ sending compact morphisms to pointwise compact morphisms \cite[Proposition~2.7.10]{KNP}. By \textup{(ii)}, these are the same as strongly continuous functors $\mathcal D\to\mathcal C^{\mathrm{ca}}$.
\end{remark}

\begin{remark}\label{rem:clausen-efimov}
The description of $\limdual_i\mathcal C_i\simeq\mathcal C^{\mathrm{ca}}$ in Definition~\ref{def:compactly-assembled-core} has the same form as that of dualizable kernels in Theorem~\ref{thm:dualizable-kernel}\textup{(ii)}: both are generated under colimits by colimits of $\Q$-indexed diagrams whose transition maps are pointwise compact.
\end{remark}

\begin{example}\label{ex:clausen-nuclear}
The comparison functor $\varepsilon$ need be neither fully faithful nor conservative. Consider the tower $(\mathcal D(\Z/p^m))_{m\geq1}$ of Example~\ref{ex:limit-failures}\textup{(iii)}, whose limit in $\PrL$ is $\mathcal D(\Z)^\wedge_p$. A morphism $X\to Y$ in $\mathcal D(\Z)^\wedge_p$ is pointwise compact if and only if every $X\otimes^{\mathbf L}\Z/p^m\to Y\otimes^{\mathbf L}\Z/p^m$ is compact in $\mathcal D(\Z/p^m)$. In particular, $\id_{\Z_p}$ is pointwise compact, so $\yon(\Z_p)$, the formal colimit $\text{``}\colim\text{''}_{\alpha\in\Q}\Z_p$ with identity transition maps, lies in $\Nuc(\Z_p):=\limdual_m\mathcal D(\Z/p^m)\simeq\mathcal C^{\mathrm{ca}}$. Since $\mathcal C^{\mathrm{ca}}$ is closed under colimits in $\Ind(\mathcal D(\Z)^\wedge_p)$, it also contains the nonzero object
\[
 \mathbb{Q}_{p} = \colim\bigl(\yon(\Z_p)\xrightarrow{p}\yon(\Z_p)\xrightarrow{p}\cdots\bigr).
\]
However, $\varepsilon$ sends it to the derived $p$-completion of $\Q_p$, which is zero. In fact, $\varepsilon\colon \Nuc(\Z_p)\to\mathcal D(\Z)^\wedge_p$ is a localization and it kills $\mathbb Q_p$ \cite[Example~2.7.17]{KNP}. The object $F_\lambda(H\F_p)$ plays the same role in the chromatic and telescopic towers: it is nonzero, but $\varepsilon_\lambda$ sends it to zero (Proposition~\ref{prop:chr-F-dual}\textup{(iii)}).
\end{example}

\subsection{Efimov's criteria and the strongly Mittag--Leffler condition}\label{subsec:mittag-leffler}
Let $(\mathcal C_n)_{n\geq0}$ be an inverse sequence in $\Catdual$ with transition functors $F_{mn}\colon \mathcal C_m\to\mathcal C_n$ for $m\geq n$. The projections induce a canonical map
\begin{equation}\label{eq:continuity-map}
 \Kcont\!\left(\limdual_n\mathcal C_n\right)\longrightarrow
 \varprojlim_n\Kcont(\mathcal C_n).
\end{equation}
Efimov gave sufficient conditions for \eqref{eq:continuity-map} to be an equivalence \cite{EfimovLimits} and we recall them in this subsection. For an uncountable regular cardinal $\kappa$, let
\begin{equation}\label{eq:calkin-comparison-general}
 q_\kappa\colon \varprojlim_n\mathcal C_n^\kappa\longrightarrow
 \varprojlim_n\Calkc_\kappa(\mathcal C_n)
\end{equation}
be the functor in $\Catperf$ appearing in Theorem~\ref{thm:dualizable-limits}, so that $\limdual_n\mathcal C_n\simeq\kerdual(\Ind(q_\kappa))$.

\begin{lemma}\label{lem:calkin-ses}
Suppose that $q_\kappa$ is a homological epimorphism. Then there is a short exact sequence in $\Catdual$
\[
 \limdual_n\mathcal C_n\longrightarrow
 \Ind\bigl(\varprojlim_n\mathcal C_n^\kappa\bigr)\longrightarrow
 \Ind\bigl(\varprojlim_n\Calkc_\kappa(\mathcal C_n)\bigr),
\]
and consequently $\Kcont(\limdual_n\mathcal C_n)\simeq \Omega K\bigl(\varprojlim_n\Calkc_\kappa(\mathcal C_n)\bigr)$.
\end{lemma}

\begin{proof}
The functor $\Ind(q_\kappa)$ is a strongly continuous localization, so its dualizable kernel is its kernel by Remark~\ref{rem:dualizable-kernel}. The category $\varprojlim_n\mathcal C_n^\kappa$ admits countable coproducts, hence its K-theory vanishes, and the second assertion follows from Theorem~\ref{thm:continuous-k-theory}.
\end{proof}

For a tower of compactly generated categories, it suffices to show that $q_\kappa$ is a homological epimorphism.

\begin{theorem}[Efimov {\cite[Theorem~6.1]{EfimovLimits}}]
\label{thm:efimov-criterion}
Let $(\mathcal C_n)_{n\geq0}$ be an inverse sequence of compactly generated categories in $\Catdual$. Suppose that the functor $q_\kappa$ of \eqref{eq:calkin-comparison-general} is a homological epimorphism for some uncountable regular cardinal $\kappa$. Then there is a canonical fiber sequence
\[
 \Kcont\!\left(\limdual_n\mathcal C_n\right)\longrightarrow
 \prod_{n\geq0}K(\mathcal C_n^\omega)
 \xrightarrow{\ \id-F\ }\prod_{n\geq0}K(\mathcal C_n^\omega),
\]
where $F$ is induced by the transition functors $\mathcal C_{n+1}^\omega\to\mathcal C_n^\omega$. Equivalently, \eqref{eq:continuity-map} is an equivalence:
\[
 \Kcont\!\left(\limdual_n\mathcal C_n\right)\xrightarrow{\ \sim\ }
 \varprojlim_nK(\mathcal C_n^\omega).
\]
\end{theorem}

In practice, it is difficult to verify directly that $q_\kappa$ is a homological epimorphism. Efimov found a sufficient condition for this, the strongly Mittag--Leffler condition, which is often easier to check.

\begin{definition}[{\cite[Definition~5.1]{EfimovLimits}}]
\label{def:sml}
The inverse sequence $(\mathcal C_n)_{n\geq0}$ is \emph{strongly Mittag--Leffler} if the following conditions hold.
\begin{enumerate}[label=\textup{(\roman*)},leftmargin=*]
\item For every $n\geq0$, the inverse system $(F_{mn}F_{mn}^R)_{m\geq n}$ is essentially constant in the category of colimit-preserving endofunctors of $\mathcal C_n$.
\item For all $n,k\geq0$, the functor
\[
 \Phi_{nk}=\varprojlim_{m\geq n,k}F_{mk}F_{mn}^R\colon \mathcal C_n\longrightarrow\mathcal C_k
\]
is strongly continuous and admits a left adjoint.
\end{enumerate}
\end{definition}

\begin{theorem}[Efimov {\cite[\S\S5--6]{EfimovLimits}}]
\label{thm:sml}
Let $(\mathcal C_n)_{n\geq0}$ be a strongly Mittag--Leffler inverse sequence in $\Catdual$ and let $\kappa$ be an uncountable regular cardinal.
\begin{enumerate}[label=\textup{(\roman*)},leftmargin=*]
\item The functor $q_\kappa$ is a homological epimorphism.
\item The limit $\varprojlim_n\mathcal C_n$ in $\PrL$ is dualizable.
\item Each projection $\varprojlim_n\mathcal C_n\to\mathcal C_k$ is strongly continuous and admits a left adjoint, and an object of $\varprojlim_n\mathcal C_n$ is $\kappa$-compact if and only if all of its components are.
\item The projections in \textup{(iii)} induce a fully faithful strongly continuous functor $\varprojlim_n\mathcal C_n\to\limdual_n\mathcal C_n$ which is left adjoint to the comparison functor \eqref{eq:limit-comparison}.
\item The canonical map
\[
 \Kcont\!\left(\limdual_n\mathcal C_n\right)\longrightarrow
 \varprojlim_n\Kcont(\mathcal C_n)
\]
is an equivalence.
\end{enumerate}
\end{theorem}

\begin{proof}
See \cite[Theorem~5.4, Proposition~5.5, Remark~5.15, and Corollary~6.2]{EfimovLimits}.
\end{proof}

\begin{example}\label{ex:nuclear-sml}
Let $R$ be a commutative ring, let $a_1,\ldots,a_m\in R$, and let $R_n$ be the Koszul complex of $(a_1^n,\ldots,a_m^n)$, regarded as a differential graded $R$-algebra. Then $(\mathcal D(R_n))_{n\geq1}$ is strongly Mittag--Leffler over $R$ \cite[Proposition~5.23]{EfimovLimits}. For $R=\Z$ and $a_1=p$, this is the tower $(\mathcal D(\Z/p^n))_{n\geq1}$, and the $\Z$-linear version of Theorem~\ref{thm:sml} gives the equivalence \eqref{eq:adic-realization} of the Introduction \cite[Corollary~6.3]{EfimovLimits}.
\end{example}

The towers studied in this paper have localizations as transition functors, and for such towers the strongly Mittag--Leffler condition takes a simple form. We use it in Sections~\ref{sec:chromatic} and~\ref{sec:arithmetic} to show that the chromatic, telescopic, and arithmetic towers fail this condition.

\begin{lemma}\label{lem:sml-localizations}
Let $(\mathcal C_n)_{n\geq0}$ be an inverse sequence in $\Catdual$ whose transition functors are localizations. Then condition \textup{(i)} of Definition~\ref{def:sml} holds, and
\[
 \Phi_{nk}\simeq F_{nk}\quad\text{for }n\geq k,
 \qquad
 \Phi_{nk}\simeq F_{kn}^R\quad\text{for }n\leq k.
\]
Consequently, $(\mathcal C_n)_{n\geq0}$ is strongly Mittag--Leffler if and only if, for every $n\geq0$, the functor $F_{n+1,n}$ admits a left adjoint and its right adjoint $F_{n+1,n}^R$ is strongly continuous.
\end{lemma}

\begin{proof}
Since each $F_{m'm}$ is a localization, the counit $F_{m'm}F_{m'm}^R\to\id$ is an equivalence. In particular, $F_{mn}F_{mn}^R\simeq\id_{\mathcal C_n}$ for all $m\geq n$, so condition \textup{(i)} holds. Similarly, we have
\[
 F_{m'k}F_{m'n}^R\simeq F_{mk}\bigl(F_{m'm}F_{m'm}^R\bigr)F_{mn}^R\simeq F_{mk}F_{mn}^R,
\]
for $m'\geq m\geq n,k$, so the inverse system defining $\Phi_{nk}$ is constant. Taking $m=\max(n,k)$ gives
\[
 \Phi_{nk}\simeq
 \begin{cases}
  F_{nk} & \text{for } n\geq k,\\
  F_{kn}^R & \text{for } n\leq k.
 \end{cases}
\]
For $n\geq k$, the functor $F_{nk}$ is strongly continuous, so condition \textup{(ii)} asks that it admit a left adjoint. For $n\leq k$, the functor $F_{kn}^R$ has the left adjoint $F_{kn}$, so condition \textup{(ii)} asks that it be strongly continuous. Both properties are stable under composition, so it suffices to check them for adjacent indices.
\end{proof}

\begin{corollary}\label{cor:sml-modules}
Let $\cdots\to A_2\to A_1\to A_0$ be a sequence of $\mathbb E_\infty$-rings such that each base change functor $\Mod_{A_{n+1}}\to\Mod_{A_n}$ is a localization, that is, the multiplication $A_n\otimes_{A_{n+1}}A_n\to A_n$ is an equivalence. Then the tower $(\Mod_{A_n})_{n\geq0}$ is strongly Mittag--Leffler if and only if $A_n$ is a perfect $A_{n+1}$-module for every $n\geq0$.
\end{corollary}

\begin{proof}
Fix $n$, write $A=A_{n+1}$ and $B=A_n$, and let $F=-\otimes_AB\colon \Mod_A\to\Mod_B$, whose right adjoint $F^R$ is restriction of scalars. By Lemma~\ref{lem:sml-localizations}, it suffices to show that $F^R$ is strongly continuous and that $F$ admits a left adjoint, if and only if $B$ is perfect over $A$.

The category $\Mod_B$ is compactly generated by $B$, so $F^R$ is strongly continuous if and only if $F^R(B)=B$ is compact in $\Mod_A$. If $B$ is perfect with dual $B^\vee$, then $F(M)\simeq\Hom_A(B^\vee,M)$ as $A$-modules. Restriction of scalars creates limits, so $F$ preserves limits and hence admits a left adjoint. Conversely, if $F$ admits a left adjoint $L$, put $P=L(B)$. Then
\[
 \Hom_A(P,M)\simeq\Hom_B(B,F(M))\simeq M\otimes_AB
\]
naturally in $M$. The object $P$ is compact, because $F$ preserves filtered colimits and $B$ is compact in $\Mod_B$. Evaluating at $M=A$ gives $B\simeq\Hom_A(P,A)=P^\vee$ as $A$-modules, so $B$ is perfect.
\end{proof}

\section{Limits of chromatic and telescopic towers}\label{sec:chromatic}

In this section we study the limits of the chromatic and telescopic towers. We work in $\Spp$ and use the following notation for both towers:
\[
 L_n^\lambda=\begin{cases}L_n&\text{if }\lambda=L,\\
 L_n^f&\text{if }\lambda=f,\end{cases}
\]
and $L_n^\lambda\Sp$ for the category of $L_n^\lambda$-local $p$-local spectra. Statements involving $L_n^\lambda$ hold for both towers.

The chromatic convergence theorem recovers a finite $p$-local spectrum $X$ from its chromatic localizations, $X\simeq\varprojlim_nL_nX$. At the level of categories, however, the situation is more complicated. We will see that the natural functor
\[
 \Spp^\omega\longrightarrow\varprojlim_n\Perf(L_n\Sph)
\]
is fully faithful by chromatic convergence but not essentially surjective (Section~\ref{subsec:chr-perfect}). For the telescopic tower, full faithfulness is equivalent to telescopic chromatic convergence $\Sph\simeq\varprojlim_nL_n^f\Sph$, which remains open.

For the large categories $L_n^\lambda\Sp$, there are two natural limits: the limit $\varprojlim_nL_n^\lambda\Sp$ in $\PrL$ and the dualizable limit $\limdual_nL_n^\lambda\Sp$ in $\Catdual$ (Section~\ref{subsec:limits}). The limit in $\PrL$ does not behave well with respect to K-theory. The induced functor $\Spp\to\varprojlim_nL_n^\lambda\Sp$ does not preserve compact objects; in fact, $\varprojlim_nL_n^\lambda\Sp$ has no nonzero compact objects and is not dualizable (Sections~\ref{subsec:chr-ordinary} and~\ref{subsec:chr-not-dualizable}), so its continuous K-theory is not even defined.

The dualizable limit behaves much better. By Proposition~\ref{prop:compact-objects-of-limits}\textup{(ii)}, its compact objects are
\[
 \Bigl(\limdual_nL_n^\lambda\Sp\Bigr)^\omega\simeq\varprojlim_n\Perf(L_n^\lambda\Sph),
\]
and by construction the localizations $L_n^\lambda$ induce a strongly continuous functor
\[
 F_\lambda\colon \Spp\longrightarrow\limdual_nL_n^\lambda\Sp.
\]
Its restriction $F_\lambda^\omega$ to compact objects is the functor $\Spp^\omega\to\varprojlim_n\Perf(L_n^\lambda\Sph)$ above, so $F_L^\omega$ is fully faithful. We will see that not only $F_L^\omega$ but also $F_L$ itself is fully faithful (Section~\ref{subsec:chr-dualizable}).

\subsection{The chromatic and telescopic towers}\label{subsec:chr-towers}
Both localizations are smashing: $L_n$ by the smash product theorem of Hopkins and Ravenel \cite[\S7.5]{RavenelNilpotence}, \cite[Lecture~31]{LurieChromatic}, and $L_n^f$ because it is the finite localization away from a finite spectrum of type $n+1$ \cite{MillerFinite}, \cite[Lecture~28]{LurieChromatic}. Therefore, $L_n^\lambda\Sp$ is a module category:
\[
 L_n^\lambda\Sp\simeq\Mod_{L_n^\lambda\Sph},\qquad (L_n^\lambda\Sp)^\omega=\Perf(L_n^\lambda\Sph).
\]
In particular, $L_n^\lambda\Sp$ is compactly generated by $L_n^\lambda\Sph$.

Every $L_n^\lambda$-local spectrum is $L_{n+1}^\lambda$-local, so these categories form a tower
\[
 \cdots\longrightarrow L_{n+1}^\lambda\Sp\xrightarrow{\ L_n^\lambda\ }L_n^\lambda\Sp
 \longrightarrow\cdots\longrightarrow L_0^\lambda\Sp=\Sp_{\Q}.
\]
Each transition functor $L_n^\lambda\colon L_{n+1}^\lambda\Sp\to L_n^\lambda\Sp$ is extension of scalars along $L_{n+1}^\lambda\Sph\to L_n^\lambda\Sph$. Its right adjoint is the inclusion, which preserves colimits, so the transition functors are strongly continuous localizations and the tower lies in $\Catdual$. The localizations $L_n^\lambda\colon \Spp\to L_n^\lambda\Sp$ are strongly continuous for the same reason, and they are compatible with the transition functors.

We fix a finite $p$-local spectrum $F(m)$ of type $m$ for each $m\geq0$ \cite{HopkinsSmith}. A finite $p$-local spectrum $X$ satisfies $L_n^\lambda X=0$ if and only if $X$ has type greater than $n$.

\begin{proposition}\label{prop:chr-relative-finite}
For every $n\geq0$, the transition functor $L_n^\lambda\colon L_{n+1}^\lambda\Sp\to L_n^\lambda\Sp$ is a finite localization whose kernel is generated by the compact object $L_{n+1}^\lambda F(n+1)$. In particular, $\Perf(L_{n+1}^\lambda\Sph)\to\Perf(L_n^\lambda\Sph)$ is a Karoubi localization.
\end{proposition}

\begin{proof}
For $\lambda=L$, the kernel of $L_n\colon L_{n+1}\Sp\to L_n\Sp$ consists of the $L_{n+1}$-local spectra $X$ with $L_nX=0$, that is, the monochromatic category of height $n+1$, and it is generated under colimits by the compact object $L_{n+1}F(n+1)$. For $\lambda=f$, it follows from the fact that $L_n^f$ is the finite localization away from $F(n+1)$, since $L_{n+1}^f$ is smashing.
\end{proof}

\begin{remark}\label{rem:chr-relative}
The finiteness in Proposition~\ref{prop:chr-relative-finite} is relative to $L_{n+1}\Sp$: the localization $L_n\colon \Spp\to L_n\Sp$ is not finite for $n\geq2$ (Example~\ref{ex:smashing-not-finite}).
\end{remark}

We shall use the following detection property of perfect modules.
\begin{lemma}\label{lem:chr-detection}
Let $i\geq0$.
\begin{enumerate}[label=\textup{(\roman*)},leftmargin=*]
\item The spectrum $K(i)$ is $L_i^\lambda$-local and $L_k^\lambda K(i)=0$ for $k<i$.
\item Every nonzero $P\in\Perf(L_i^\lambda\Sph)$ satisfies $K(i)\otimes P\neq0$ and hence $\Map(P,K(i))\neq0$.
\end{enumerate}
\end{lemma}

\begin{proof}
(i) The spectrum $K(i)$ is $K(i)$-local, hence $L_i$-local, hence $L_i^f$-local. For $k<i$, the spectrum $K(i)\otimes F(k+1)$ lies in $\ker L_k^f$ and is a nonzero sum of suspensions of $K(i)$. The kernel is closed under retracts and suspensions, so $L_k^fK(i)=0$, and hence $L_kK(i)=0$.

(ii) For $\lambda=L$, this is \cite[Proposition~6.8]{HoveyStrickland}. For $\lambda=f$, Lemma~\ref{lem:thomason} gives a finite $p$-local spectrum $A$ with $P\oplus\Sigma P\simeq L_i^fA$. Then $L_i^fA\neq0$ shows that $A$ has type at most $i$, hence $K(i)\otimes A\neq0$. By (i),
\[
 K(i)\otimes(P\oplus\Sigma P)\simeq K(i)\otimes L_i^fA
 \simeq K(i)\otimes A\neq0.
\]
Hence $K(i)\otimes P\neq0$. Finally, let $D_iP$ be the dual of $P$ in $L_i^\lambda\Sp$. It is again nonzero and compact, and duality gives $\Map(P,K(i))\simeq D_iP\otimes K(i)\neq0$.
\end{proof}

\subsection{Finite spectra in the limit}
\label{subsec:chr-perfect}
The chromatic convergence theorem of Hopkins and Ravenel states that the natural map
\[
 X\longrightarrow\varprojlim_nL_nX
\]
is an equivalence for every finite $p$-local spectrum $X$ \cite[Theorem~7.5.7]{RavenelNilpotence}, \cite[Lecture~32]{LurieChromatic}; Barthel extended it to connective $p$-local spectra $X$ such that $BP_*X$ has finite projective dimension over $BP_*$ \cite[Theorem~3.8]{BarthelCompletion}. The class of spectra for which this map is an equivalence is thick, so the finite case reduces to $X=\Sph$. For the telescopic tower, the equivalence $X\simeq\varprojlim_nL_nX$ factors through $\varprojlim_nL_n^fX$, so every finite spectrum $X$ is a retract of $\varprojlim_nL_n^fX$. To our knowledge, it is not known whether $\Sph\to\varprojlim_nL_n^f\Sph$ is an equivalence.

The localizations $L_n^\lambda$ define an exact functor
\begin{equation}\label{eq:chr-finite-functor}
 F_\lambda^\omega\colon \Spp^\omega\longrightarrow\varprojlim_n\Perf(L_n^\lambda\Sph),
\end{equation}
given by $F_\lambda^\omega(X)=(L_n^\lambda X)_{n\geq0}$. For finite spectra $X$ and $Y$, we have
\begin{equation}\label{eq:chr-maps-finite}
 \begin{aligned}
 \Map\bigl(F_\lambda^\omega X,F_\lambda^\omega Y\bigr)
 &\simeq\varprojlim_n\Map_{L_n^\lambda\Sp}\bigl(L_n^\lambda X,L_n^\lambda Y\bigr)\\
 &\simeq\varprojlim_n\Map\bigl(X,L_n^\lambda Y\bigr)
 \simeq\Map\bigl(X,\varprojlim_nL_n^\lambda Y\bigr).
 \end{aligned}
\end{equation}
The spectrum $Y$ is a natural retract of $\varprojlim_nL_n^\lambda Y$, so the map $\Map(X,Y)\to\Map(F_\lambda^\omega X,F_\lambda^\omega Y)$ induced by $F_\lambda^\omega$ admits a retraction, natural in $X$ and $Y$.

The following facts are folklore among experts. As we could not locate a reference in the literature, we include a proof for the reader's convenience.

\begin{proposition}\label{prop:chr-finite}
\leavevmode
\begin{enumerate}[label=\textup{(\roman*)},leftmargin=*]
\item For finite $p$-local spectra $X$ and $Y$, the map $\Map(X,Y)\to\Map(F_\lambda^\omega X,F_\lambda^\omega Y)$ induced by $F_\lambda^\omega$ admits a retraction, natural in $X$ and $Y$.
\item The functor $F_L^\omega$ is fully faithful. The functor $F_f^\omega$ is fully faithful if and only if $\Sph\to\varprojlim_nL_n^f\Sph$ is an equivalence.
\item The functor $F_\lambda^\omega$ is not essentially surjective.
\end{enumerate}
\end{proposition}

\begin{proof}
Parts (i) and (ii) follow from \eqref{eq:chr-maps-finite} and the discussion above.

For (iii), fix $\lambda\in\{L,f\}$. For every $k\geq0$, choose a finite $p$-local spectrum $T_k$ of type $k$ and set
\[
 Z_n^\lambda=\bigoplus_{k=0}^nL_n^\lambda T_k \in\Perf(L_n^\lambda\Sph).
\]
Each summand is compact because $L_n^\lambda$ preserves compact objects. For $n\geq1$, the identities $L_{n-1}^\lambda L_n^\lambda\simeq L_{n-1}^\lambda$ and $L_{n-1}^\lambda T_n\simeq0$ give compatible equivalences
\[
 L_{n-1}^\lambda Z_n^\lambda \simeq\bigoplus_{k=0}^{n-1}L_{n-1}^\lambda T_k =Z_{n-1}^\lambda.
\]
Thus $Z^\lambda=(Z_n^\lambda)_n$ is an object of $\varprojlim_n\Perf(L_n^\lambda\Sph)$.

We show that $Z^\lambda$ is not in the essential image of $F_\lambda^\omega$. For a spectrum $X$, write
\[
 d_n(X)=\dim_{K(n)_*}K(n)_*X,
\]
where dimension means graded rank over the graded field $K(n)_*$. For every finite $p$-local spectrum $Y$, there is an integer $N_Y$ such that $d_n(Y)\leq N_Y$ for all $n$. Indeed, $Y$ is a retract of a finite $p$-local CW spectrum. Attaching a cell changes the rank of Morava K-homology by at most one, by the long exact sequence associated to the cell attachment. The number of cells therefore gives a bound independent of $n$, and the same bound holds for the retract $Y$.

Both localizations $L_n^\lambda$ preserve $K(n)$-homology, because $L_n^\lambda$ is smashing and $K(n)$ is $L_n^\lambda$-local. We have $K(n)_*T_k\neq0$ whenever $k\leq n$, because $T_k$ has type $k$. Hence
\[
 d_n(Z_n^\lambda)=\sum_{k=0}^n d_n(T_k)\geq n+1.
\]
If $Z^\lambda\simeq F_\lambda^\omega Y$ for a finite $p$-local spectrum $Y$, then $L_n^\lambda Y\simeq Z_n^\lambda$ for every $n$, and therefore
\[
 N_Y\geq d_n(Y)=d_n(L_n^\lambda Y) = d_n(Z_n^\lambda)\geq n+1
\]
for all $n$, a contradiction.
\end{proof}

\subsection{The limit of chromatic and telescopic towers in $\PrL$}\label{subsec:chr-ordinary}
In this subsection we show that the limit $\varprojlim_nL_n^\lambda\Sp$ in $\PrL$ has no nonzero compact objects (Theorem~\ref{thm:chr-no-compacts}). This limit is computed in the category of large categories \cite[Proposition~5.5.3.13]{LurieHTT}. We write $p_i\colon \varprojlim_nL_n^\lambda\Sp\to L_i^\lambda\Sp$ for the projections.

\begin{lemma}\label{lem:chr-ordinary-structure}
\leavevmode
\begin{enumerate}[label=\textup{(\roman*)},leftmargin=*]
\item An object of $\varprojlim_nL_n^\lambda\Sp$ is a sequence $(X_n)_{n\geq0}$ with $X_n\in L_n^\lambda\Sp$ and coherent equivalences $L_n^\lambda X_{n+1}\simeq X_n$. For objects $X=(X_n)_n$ and $Y=(Y_n)_n$, the mapping spectra are
\[
 \Map(X,Y)\simeq
 \varprojlim_n\Map_{L_n^\lambda\Sp}(X_n,Y_n),
\]
and colimits are computed levelwise.
\item Each projection $p_i$ has a fully faithful, colimit-preserving right adjoint
\[
 r_iY=(L_0^\lambda Y,\ldots,L_{i-1}^\lambda Y,Y,Y,\ldots).
\]
In particular, $p_ir_i\simeq\id$, and $p_i$ is a strongly continuous localization that preserves $\kappa$-compact objects for every regular cardinal $\kappa$.
\item For every uncountable regular cardinal $\kappa$, an object $X\in\varprojlim_nL_n^\lambda\Sp$ is $\kappa$-compact if and only if each $X_n$ is $\kappa$-compact. The ``only if'' direction holds for every regular cardinal $\kappa$.
\item The localizations define a colimit-preserving functor
\[
 F_\lambda^{\mathrm{Pr}}\colon \Spp\to\varprojlim_nL_n^\lambda\Sp,
 \qquad Y\longmapsto(L_n^\lambda Y)_n,
\]
whose right adjoint is $(X_n)_n\mapsto\varprojlim_nX_n$, the limit computed in $\Spp$.
\end{enumerate}
\end{lemma}

\begin{proof}
Part (i) follows from \cite[Proposition~5.5.3.13]{LurieHTT}. For (ii), $r_i$ is well-defined because every $L_i^\lambda$-local spectrum is $L_n^\lambda$-local for $n\geq i$. Let $X\in\varprojlim_nL_n^\lambda\Sp$ and $Y\in L_i^\lambda\Sp$. For $n\geq i$, adjunction gives
\[
 \Map_{L_n^\lambda\Sp}(X_n,Y)
 \simeq\Map_{L_i^\lambda\Sp}(L_i^\lambda X_n,Y)
 \simeq\Map_{L_i^\lambda\Sp}(X_i,Y).
\]
Under these identifications, the transition maps for $n\geq i$ are identities. Restricting the inverse limit in (i) to $n\geq i$ therefore gives $\Map(X,r_iY)\simeq\Map_{L_i^\lambda\Sp}(X_i,Y)$. Thus $p_i \dashv r_i$ and the counit is an equivalence. Each component of $r_i$ preserves colimits: below height $i$ it is a localization, and at or above height $i$ it is the inclusion. Hence $r_i$ preserves colimits, so $p_i$ is strongly continuous.

For (iii), the ``only if'' direction follows from (ii). Conversely, let $X\in\varprojlim_nL_n^\lambda\Sp$ with each $X_n$ $\kappa$-compact, and let $(Y_\alpha)_\alpha$ be a $\kappa$-filtered diagram in $\varprojlim_nL_n^\lambda\Sp$. Then
\[
 \begin{aligned}
 \Map(X,\colim_\alpha Y_\alpha)
 &\simeq\varprojlim_n\colim_\alpha
       \Map_{L_n^\lambda\Sp}(X_n,Y_{\alpha,n})\\
 &\simeq\colim_\alpha\varprojlim_n
       \Map_{L_n^\lambda\Sp}(X_n,Y_{\alpha,n})
 \simeq\colim_\alpha\Map(X,Y_\alpha).
 \end{aligned}
\]
The interchange holds because $\kappa$-filtered colimits commute with countable limits when $\kappa$ is uncountable \cite[Proposition~5.3.3.3]{LurieHTT}; the statement for spectra follows from the corresponding statement for spaces. This step fails for $\kappa = \omega$.

(iv) Colimit preservation follows from (i). For $Y\in\Spp$ and $X\in\varprojlim_nL_n^\lambda\Sp$, localization adjunctions give
\[
 \Map(F_\lambda^{\mathrm{Pr}}Y,X)
 \simeq\varprojlim_n\Map(Y,X_n)
 \simeq\Map(Y,\varprojlim_nX_n),
\]
which identifies the right adjoint.
\end{proof}

\begin{lemma}\label{lem:chr-layer-sum-product}
For each $i\geq0$, let $W_i\in L_i^\lambda\Sp$ and assume $L_{i-1}^\lambda W_i=0$ for $i\geq1$. Put $U_i=r_iW_i$. Then the canonical map
\[
 \bigoplus_{i\geq0}U_i\longrightarrow\prod_{i\geq0}U_i
\]
is an equivalence in $\varprojlim_nL_n^\lambda\Sp$.
\end{lemma}

\begin{proof}
Intuitively, the sum and the product agree because at each height only finitely many $U_i$ are nonzero. The tower $U_i$ is zero below height $i$ and equals $W_i$ at and above height $i$. Thus $X=\bigoplus_iU_i$ has components $X_k=\bigoplus_{i=0}^kW_i$. For any $T\in\varprojlim_nL_n^\lambda\Sp$, the localization adjunctions give
\[
 \begin{aligned}
 \Map(T,X)
 &\simeq\varprojlim_k\bigoplus_{i=0}^k
       \Map_{L_k^\lambda\Sp}(T_k,W_i)\\
 &\simeq\varprojlim_k\bigoplus_{i=0}^k
       \Map_{L_i^\lambda\Sp}(T_i,W_i)
 \simeq\prod_{i\geq0}\Map(T,U_i).
 \end{aligned}
\]
Therefore, $X$ satisfies the universal property of the product.
\end{proof}

\begin{theorem}\label{thm:chr-no-compacts}
The category $\varprojlim_nL_n^\lambda\Sp$ has no nonzero compact objects.
\end{theorem}

\begin{proof}
Let $X\in\varprojlim_nL_n^\lambda\Sp$ be nonzero and compact. Each $X_i$ is compact by Lemma~\ref{lem:chr-ordinary-structure}\textup{(ii)}. Choose $j$ with $X_j\neq0$. Then $X_i\neq0$ for every $i\geq j$, so $\Map(X_i,K(i))\neq0$ by Lemma~\ref{lem:chr-detection}\textup{(ii)}.

For each $i\geq j$, choose an integer $s_i$ and a nonzero homotopy class
\[
 g_i\colon X_i\longrightarrow W_i:=\Sigma^{s_i}K(i).
\]
Set $W_i=0$ for $i<j$ and put $U_i=r_iW_i$. By the adjunction, each $g_i$ corresponds to a nonzero morphism $X\to U_i$. By Lemmas~\ref{lem:chr-detection}\textup{(i)} and~\ref{lem:chr-layer-sum-product}, they assemble to a morphism
\[
 g\colon X\longrightarrow\prod_{i\geq0}U_i
 \simeq\bigoplus_{i\geq0}U_i.
\]
Since $X$ is compact and the coproduct is the filtered colimit of its finite partial sums, $g$ factors through $\bigoplus_{i=0}^NU_i$ for some $N$. Its projection to $U_i$ is therefore zero for $i>N$, contradicting the choice of $g_i$ for $i>\max\{N,j\}$.
\end{proof}

\begin{remark}\label{rem:chr-pointwise-compact}
By Lemma~\ref{lem:chr-ordinary-structure}\textup{(iii)} and Theorem~\ref{thm:chr-no-compacts}, every nonzero object of $\varprojlim_n\Perf(L_n^\lambda\Sph)$ is $\omega_1$-compact but not compact in $\varprojlim_nL_n^\lambda\Sp$.
\end{remark}

\begin{corollary}\label{cor:chr-no-compacts}
\leavevmode
\begin{enumerate}[label=\textup{(\roman*)},leftmargin=*]
\item The projection $p_i\colon \varprojlim_nL_n^\lambda\Sp\to L_i^\lambda\Sp$ has no left adjoint.
\item Let $\mathcal C$ be a compactly generated category. Then every strongly continuous functor $\mathcal C\to\varprojlim_nL_n^\lambda\Sp$ is zero.
\item The functor $F_\lambda^{\mathrm{Pr}}\colon \Spp\to\varprojlim_nL_n^\lambda\Sp$ of Lemma~\ref{lem:chr-ordinary-structure}\textup{(iv)} does not preserve compact objects. In particular, it is not strongly continuous.
\item The functor $F_\lambda^{\mathrm{Pr}}$ sends the nonzero spectrum $H\F_p$ to zero. In particular, it is neither conservative nor faithful.
\end{enumerate}
\end{corollary}

\begin{proof}
(i) Suppose that the left adjoint $a_i$ of $p_i$ exists. Then $a_i$ preserves compact objects, so $a_i(L_i^\lambda\Sph)=0$ by Theorem~\ref{thm:chr-no-compacts}. But the adjunction and $p_ir_i\simeq\id$ give
\[
 0\simeq\Map(a_i(L_i^\lambda\Sph),r_i(L_i^\lambda\Sph))
 \simeq\Map_{L_i^\lambda\Sp}(L_i^\lambda\Sph,L_i^\lambda\Sph)\neq0,
\]
a contradiction.

(ii) A strongly continuous functor preserves compact objects, so it kills every compact generator of its source by Theorem~\ref{thm:chr-no-compacts}. It also preserves colimits, so it is zero.

(iii) The functor $F_\lambda^{\mathrm{Pr}}$ is nonzero, so it is not strongly continuous by~(ii).

(iv) $L_n^fH\F_p=0$ and $L_nH\F_p\simeq L_nL_n^fH\F_p=0$. Thus $F_\lambda^{\mathrm{Pr}}(H\F_p)=0$ for both values of $\lambda$.
\end{proof}

\subsection{Nondualizability of the limit in $\PrL$}\label{subsec:chr-not-dualizable}
In this subsection, we show that $\varprojlim_nL_n^\lambda\Sp$ is not dualizable by studying its compact \emph{morphisms}.

\begin{theorem}\label{thm:chr-not-dualizable}
The category $\varprojlim_nL_n^\lambda\Sp$ is not dualizable.
\end{theorem}

The proof consists of the following three steps:
\begin{enumerate}[label=\textup{(\arabic*)},leftmargin=*]
\item If $\varprojlim_nL_n^\lambda\Sp$ were dualizable, every compact morphism of $\varprojlim_nL_n^\lambda\Sp$ would factor through an object of $\varprojlim_n\Perf(L_n^\lambda\Sph)$ (Lemma~\ref{lem:chr-factorization}).
\item Every compact morphism of $\varprojlim_nL_n^\lambda\Sp$ between objects of $\varprojlim_n\Perf(L_n^\lambda\Sph)$ vanishes rationally (Proposition~\ref{prop:chr-rational}).
\item In a dualizable category, the unit tower would be a sequential colimit along compact morphisms and its rationalization $\mathbb S_\Q$ would vanish.
\end{enumerate}

Recall that compact objects of $L_n^\lambda\Sp$ are dualizable in $L_n^\lambda\Sp$. We write $D_n$ for the duality and $\operatorname{tr}$ for traces of endomorphisms of dualizable objects with values in $\pi_0\operatorname{End}(L_n^\lambda\Sph)=\pi_0L_n^\lambda\Sph$. Rationalization $L_0\colon L_n^\lambda\Sp\to\Sp_\Q$ is symmetric monoidal and $(\pi_0L_n^\lambda\Sph)\otimes\Q\cong\pi_0\mathbb S_\Q=\Q$.

\begin{lemma}\label{lem:chr-moore}
Let $n\geq1$ and let $m$ be a nonzero integer. There is a compact object $V\in L_n^\lambda\Sp$ with $L_{n-1}^\lambda V=0$ and $m\cdot\id_V\neq0$.
\end{lemma}

\begin{proof}
Choose a finite spectrum $M$ of type $n$ such that
\[
 BP_*M\cong BP_*/(p^{a_0},v_1^{a_1},\ldots,v_{n-1}^{a_{n-1}})
\]
with $a_0>v_p(m)$; such a generalized Moore spectrum exists by \cite[Corollary~4.14]{HoveyStrickland}. By Landweber exactness, $E(n)_*M\cong E(n)_*/(p^{a_0},v_1^{a_1},\ldots,v_{n-1}^{a_{n-1}})$, on which $m$ acts nontrivially because $1$ has additive order $p^{a_0}$. Put $V=L_n^\lambda M$. Then $V$ is compact, $L_{n-1}^\lambda V\simeq L_{n-1}^\lambda M=0$ because $M$ has type $n$, and $m$ acts nontrivially on $E(n)_*V\cong E(n)_*M$.
\end{proof}

\begin{lemma}\label{lem:chr-trace}
Let $n\geq1$, let $X,Y\in\Perf(L_n^\lambda\Sph)$, and let $f\colon X\to Y$ satisfy $L_0f\neq0$. Then there are $W\in\Perf(L_n^\lambda\Sph)$ with $L_{n-1}^\lambda W=0$ and a morphism $h\colon Y\to W$ with $h\circ f\neq0$.
\end{lemma}

\begin{proof}
In this proof, we work on $L_n^\lambda\Sph$-modules. Set $X_0=L_0X$, $Y_0=L_0Y$, and $f_0=L_0f$. As perfect rational complexes, $X_0$ and $Y_0$ split as the sums of their finite-dimensional homology groups. There are a degree $j$ and a class $x\in\pi_jX_0$ with $(f_0)_*x\neq0$, because $f_0\neq0$. Choose a linear functional $\ell\colon \pi_jY_0\to\Q$ with $\ell((f_0)_*x)=1$, and let $g_0\colon Y_0\to X_0$ be the map $y\mapsto\ell(y)x$ in degree $j$ and zero in every other degree. Then $g_0f_0$ is $z\mapsto\ell((f_0)_*z)x$ in degree $j$ and zero elsewhere, so its categorical trace is $\operatorname{tr}(g_0f_0)=(-1)^j\ell((f_0)_*x)=(-1)^j$.

Rationalization is symmetric monoidal and $Y$ is dualizable, so $[Y,X]\otimes_{\mathbb Z}\Q\cong[Y_0,X_0]_{\Q}$. Hence $s\,g_0$ lifts to a morphism $g\colon Y\to X$ for some integer $s>0$. Let $a=\operatorname{tr}(gf)\in\pi_0L_n^\lambda\Sph$. Rationalization preserves traces, so $a$ maps to the nonzero integer $b=s(-1)^j$ in $(\pi_0L_n^\lambda\Sph)\otimes\Q\cong\Q$. Thus $a-b\cdot1_{L_n^\lambda\Sph}$ is torsion. Choose $d>0$ that kills it and set $m=db\neq0$, so that
\[
 d\,a=m\cdot1_{L_n^\lambda\Sph}\quad\text{in }\pi_0L_n^\lambda\Sph.
\]

Lemma~\ref{lem:chr-moore} gives a perfect $L_n^\lambda\Sph$-module $V$ with $L_{n-1}^\lambda V=0$ and $m\cdot\id_V\neq0$. Then $a\cdot\id_V\neq0$, because $d\cdot(a\cdot\id_V)=m\cdot\id_V$. It follows that $f\otimes\id_V\neq0$: otherwise $(gf)\otimes\id_V=(g\otimes\id_V)(f\otimes\id_V)$ would be zero, but taking the trace over $X$ gives
\[
 \operatorname{tr}_X\bigl((gf)\otimes\id_V\bigr)
   =\operatorname{tr}(gf)\,\id_V=a\cdot\id_V\neq0.
\]

Finally, put $W=Y\otimes V\otimes D_nV$ and $h=\id_Y\otimes\operatorname{coev}_V\colon Y\to W$. Then $W$ is perfect, and $L_{n-1}^\lambda W=0$ because $L_{n-1}^\lambda$ is smashing and $L_{n-1}^\lambda V=0$. The duality between $V$ and $D_nV$ gives an isomorphism
\[
 [X\otimes V,Y\otimes V]\xrightarrow{\ \cong\ }[X,W],\qquad
 \varphi\longmapsto(\varphi\otimes\id_{D_nV})\circ(\id_X\otimes\operatorname{coev}_V).
\]
It sends $f\otimes\id_V$ to $f\otimes\operatorname{coev}_V=(\id_Y\otimes\operatorname{coev}_V)\circ f=hf$. Since $f\otimes\id_V\neq0$, we conclude that $hf\neq0$.
\end{proof}

\begin{proposition}\label{prop:chr-rational}
Let $b,c\in\varprojlim_n\Perf(L_n^\lambda\Sph)$ and let $f\colon b\to c$ be a compact morphism in $\varprojlim_nL_n^\lambda\Sp$. Then $p_0(f)=0$.
\end{proposition}

\begin{proof}
Suppose that $f_0=p_0(f)\neq0$. For every $n\geq1$, we have $L_0f_n\simeq f_0\neq0$, so Lemma~\ref{lem:chr-trace} provides $W_n\in\Perf(L_n^\lambda\Sph)$ with $L_{n-1}^\lambda W_n=0$ and $h_n\colon c_n\to W_n$ with $h_nf_n\neq0$. Set $W_0=0$ and put $U_n=r_nW_n$. By the adjunction, each $h_n$ corresponds to a morphism $c\to U_n$. By Lemma~\ref{lem:chr-layer-sum-product}, they assemble to a morphism
\[
 h\colon c\longrightarrow\prod_{n\geq0}U_n\simeq\bigoplus_{n\geq0}U_n.
\]
The coproduct is the filtered colimit of its finite partial sums and $f$ is compact, so $hf$ factors through $\bigoplus_{n=0}^NU_n$ for some $N$. Its projection to $U_n$ is therefore zero for $n>N$. By adjunction, this projection corresponds to $h_nf_n\neq0$, a contradiction.
\end{proof}

\begin{lemma}\label{lem:chr-factorization}
If $\varprojlim_nL_n^\lambda\Sp$ is dualizable, then every compact morphism of $\varprojlim_nL_n^\lambda\Sp$ factors through an object of $\varprojlim_n\Perf(L_n^\lambda\Sph)$.
\end{lemma}

\begin{proof}
Let $\varepsilon_\lambda\colon \limdual_nL_n^\lambda\Sp\to\varprojlim_nL_n^\lambda\Sp$ be the comparison functor \eqref{eq:limit-comparison} and put $\pi_n=p_n\varepsilon_\lambda$. Suppose that $\varprojlim_nL_n^\lambda\Sp$ is dualizable. The projections $p_n$ are strongly continuous (Lemma~\ref{lem:chr-ordinary-structure}\textup{(ii)}), so the universal property of $\limdual_nL_n^\lambda\Sp$ gives a strongly continuous functor $s\colon \varprojlim_nL_n^\lambda\Sp\to\limdual_nL_n^\lambda\Sp$ with $\pi_ns\simeq p_n$. Then $p_n\varepsilon_\lambda s\simeq p_n$ for every $n$, so the universal property of the limit in $\PrL$ gives $\varepsilon_\lambda s\simeq\id$.

Let $f$ be a compact morphism of $\varprojlim_nL_n^\lambda\Sp$. The functor $s$ is strongly continuous, so $s(f)$ is compact (Proposition~\ref{prop:compact-morphisms}\textup{(iv)}). By Corollary~\ref{cor:loc-chromatic}, $\limdual_nL_n^\lambda\Sp$ is compactly generated, so $s(f)$ factors through a compact object $b$ (Lemma~\ref{lem:compact-morphism-cg}). Applying $\varepsilon_\lambda$ gives a factorization of $f\simeq\varepsilon_\lambda s(f)$ through $\varepsilon_\lambda(b)$. Finally, $p_n\varepsilon_\lambda(b)=\pi_nb$ is compact for every $n$, because $\pi_n$ is strongly continuous. Hence $\varepsilon_\lambda(b)\in\varprojlim_n\Perf(L_n^\lambda\Sph)$.
\end{proof}

\begin{remark}
The proof of Corollary~\ref{cor:loc-chromatic} does not use nondualizability of $\varprojlim_nL_n^\lambda\Sp$.
\end{remark}

\begin{proof}[Proof of Theorem~\ref{thm:chr-not-dualizable}]
Suppose that $\varprojlim_nL_n^\lambda\Sp$ is dualizable. By Proposition~\ref{prop:compact-morphisms}\textup{(ii)}, every compact morphism $f$ can be written as a composite of three compact morphisms
\[
 X\xrightarrow{u}A\xrightarrow{v}D\xrightarrow{w}Y.
\]
By Lemma~\ref{lem:chr-factorization}, there are objects $b,c\in\varprojlim_n\Perf(L_n^\lambda\Sph)$ such that $u$ factors as $X\to b\to A$ and $w$ factors as $D\to c\to Y$. The resulting middle composite $b\to A\xrightarrow{v}D\to c$ is compact because compact morphisms form an ideal. By Proposition~\ref{prop:chr-rational}, $p_0$ annihilates this composite, so $p_0(f)=0$. Thus $p_0$ annihilates every compact morphism of $\varprojlim_nL_n^\lambda\Sp$.

The unit $\mathbf1=(L_n^\lambda\Sph)_n$ is $\omega_1$-compact by Lemma~\ref{lem:chr-ordinary-structure}\textup{(iii)}. Proposition~\ref{prop:compact-morphisms}\textup{(iii)} therefore writes $\mathbf1\simeq\colim_jX_j$ as a sequential colimit with compact transition morphisms. Applying $p_0$ gives
\[
 \mathbb S_\Q\simeq\colim_jp_0X_j,
\]
with every transition map nullhomotopic. This colimit is zero, which is a contradiction.
\end{proof}

\subsection{The dualizable limit of chromatic and telescopic towers}\label{subsec:chr-dualizable}
We now describe the dualizable limit $\limdual_nL_n^\lambda\Sp$ and compare it with the limit in $\PrL$. Let
\[
 \varepsilon_\lambda\colon \limdual_nL_n^\lambda\Sp\longrightarrow
 \varprojlim_nL_n^\lambda\Sp
\]
be the comparison functor \eqref{eq:limit-comparison} and let $\pi_i=p_i\varepsilon_\lambda\colon \limdual_nL_n^\lambda\Sp\to L_i^\lambda\Sp$ be the projections.

\begin{proposition}\label{prop:chr-dualizable-limit}
\leavevmode
\begin{enumerate}[label=\textup{(\roman*)},leftmargin=*]
\item The category $\limdual_nL_n^\lambda\Sp$ is equivalent to the full subcategory of $\Ind\bigl(\varprojlim_nL_n^\lambda\Sp\bigr)$ generated under colimits by the formal colimits $\text{``}\colim\text{''}_{\alpha\in\Q}X_\alpha$, where $X\colon (\Q,\leq)\to\varprojlim_nL_n^\lambda\Sp$ is a diagram whose transition morphisms $X_\alpha\to X_\beta$, $\alpha<\beta$, are pointwise compact. Under this equivalence, $\varepsilon_\lambda$ corresponds to the restriction of the colimit functor $\Ind\bigl(\varprojlim_nL_n^\lambda\Sp\bigr)\to\varprojlim_nL_n^\lambda\Sp$.
\item There is an equivalence
\[
 \Bigl(\limdual_nL_n^\lambda\Sp\Bigr)^\omega\simeq
 \varprojlim_n\Perf(L_n^\lambda\Sph),
\]
and the canonical functor
\[
 j_\lambda\colon \Ind\Bigl(\varprojlim_n\Perf(L_n^\lambda\Sph)\Bigr)
 \longrightarrow\limdual_nL_n^\lambda\Sp
\]
is fully faithful and strongly continuous.
\end{enumerate}
\end{proposition}

\begin{proof}
Part~(i) follows from Theorem~\ref{thm:clausen-limits}, and part~(ii) follows from Proposition~\ref{prop:compact-objects-of-limits}\textup{(ii)} and~\textup{(iii)}.
\end{proof}

The localizations $L_i^\lambda$ are strongly continuous, so the universal property of the dualizable limit gives a strongly continuous functor $F_\lambda\colon \Spp\to\limdual_nL_n^\lambda\Sp$ with $\pi_iF_\lambda\simeq L_i^\lambda$. Its restriction to compact objects is $F_\lambda^\omega$ and it factors canonically as
\begin{equation}\label{eq:chr-ind-factorization}
 F_\lambda\simeq j_\lambda\circ\Ind(F_\lambda^\omega)\colon \Spp\simeq\Ind(\Spp^\omega)
 \longrightarrow\Ind\Bigl(\varprojlim_n\Perf(L_n^\lambda\Sph)\Bigr)
 \longrightarrow\limdual_nL_n^\lambda\Sp.
\end{equation}
Moreover, $\varepsilon_\lambda F_\lambda\simeq F_\lambda^{\mathrm{Pr}}$ since their composites with every $p_i$ agree with $L_i^\lambda$.

\begin{proposition}\label{prop:chr-F-dual}
\leavevmode
\begin{enumerate}[label=\textup{(\roman*)},leftmargin=*]
\item For a finite $p$-local spectrum $X$ and an arbitrary $Y\in\Spp$, the map $\Map(X,Y)\to\Map(F_\lambda X,F_\lambda Y)$ induced by $F_\lambda$ admits a retraction, natural in $X$ and $Y$. In particular, $F_\lambda$ is conservative.
\item The functor $F_L$ is fully faithful. The functor $F_f$ is fully faithful if and only if $\Sph\to\varprojlim_nL_n^f\Sph$ is an equivalence.
\item The functor $\varepsilon_\lambda$ is neither strongly continuous nor conservative. More precisely, $F_\lambda(H\F_p)\neq0$, while $\varepsilon_\lambda F_\lambda(H\F_p)=0$.
\end{enumerate}
\end{proposition}

\begin{proof}
(i) For finite $X$ and $Y$, Proposition~\ref{prop:chr-dualizable-limit}\textup{(ii)} identifies the map in question with the map induced by $F_\lambda^\omega$, which admits a natural retraction by Proposition~\ref{prop:chr-finite}\textup{(i)}. For arbitrary $Y$, write $Y\simeq\colim_\beta Y_\beta$ as a filtered colimit of finite spectra. Since $X$ and $F_\lambda X$ are compact and $F_\lambda$ preserves colimits, the map in~(i) is the filtered colimit of the split maps
\[
 \Map(X,Y_\beta)\longrightarrow
 \Map(F_\lambda X,F_\lambda Y_\beta).
\]
Their natural retractions pass to this colimit. If $F_\lambda Y=0$, taking $X=\Sph$ gives $Y\simeq\Map(\Sph,Y)=0$. Detection of zero objects implies conservativity, because $F_\lambda$ is exact.

(ii) The functor $j_\lambda$ is fully faithful, and $\Ind$ preserves and reflects full faithfulness. Thus \eqref{eq:chr-ind-factorization} reduces both assertions to Proposition~\ref{prop:chr-finite}\textup{(ii)}.

(iii) If $\varepsilon_\lambda$ were strongly continuous, then so would be $\varepsilon_\lambda F_\lambda\simeq F_\lambda^{\mathrm{Pr}}$, contradicting Corollary~\ref{cor:chr-no-compacts}\textup{(iii)}. Finally, $F_\lambda(H\F_p)\neq0$ by~(i), whereas $\varepsilon_\lambda F_\lambda(H\F_p)\simeq F_\lambda^{\mathrm{Pr}}(H\F_p)=0$ by Corollary~\ref{cor:chr-no-compacts}\textup{(iv)}. Thus $\varepsilon_\lambda$ is not conservative.
\end{proof}

\subsection{Failure of the strongly Mittag--Leffler condition} \label{subsec:chr-sml}
We show that neither the chromatic nor the telescopic tower satisfies the strongly Mittag--Leffler condition of Definition~\ref{def:sml}.

\begin{proposition}\label{prop:chr-not-sml}
For every $n\geq0$, the $L_{n+1}^\lambda\Sph$-module $L_n^\lambda\Sph$ is not perfect. Therefore,
\begin{enumerate}[label=\textup{(\roman*)},leftmargin=*]
\item the transition functor $L_n^\lambda\colon L_{n+1}^\lambda\Sp\to L_n^\lambda\Sp$ admits no left adjoint;
\item the inclusion $L_n^\lambda\Sp\subset L_{n+1}^\lambda\Sp$ is not strongly continuous;
\item neither the chromatic tower $(L_n\Sp)_{n\geq0}$ nor the telescopic tower $(L_n^f\Sp)_{n\geq0}$ is strongly Mittag--Leffler.
\end{enumerate}
\end{proposition}

\begin{proof}
By Lemma~\ref{lem:chr-detection}\textup{(i)}, $K(n+1)\otimes L_n^\lambda\Sph\simeq L_n^\lambda K(n+1)=0$. Since $L_n^\lambda\Sph\neq0$, Lemma~\ref{lem:chr-detection}\textup{(ii)} shows that $L_n^\lambda\Sph$ is not a perfect $L_{n+1}^\lambda\Sph$-module. The ring maps $L_{n+1}^\lambda\Sph\to L_n^\lambda\Sph$ are localizations in the sense of Corollary~\ref{cor:sml-modules}. The proof of that corollary shows that (i) and (ii) are each equivalent to perfectness of $L_n^\lambda\Sph$, and (iii) follows from Lemma~\ref{lem:sml-localizations}.
\end{proof}

Proposition~\ref{prop:chr-not-sml}\textup{(iii)} also follows from Theorem~\ref{thm:chr-not-dualizable}: by Theorem~\ref{thm:sml}\textup{(ii)}, the limit in $\PrL$ of a strongly Mittag--Leffler sequence is dualizable. The proof above is more elementary and it shows that the condition fails at every stage of the tower.

By Proposition~\ref{prop:chr-not-sml}, Theorem~\ref{thm:sml} does not apply to the chromatic and telescopic towers. Theorem~\ref{thm:efimov-criterion} requires only the weaker condition that the functor $q_\kappa$ of \eqref{eq:calkin-comparison-general} be a homological epimorphism, but this condition also fails.

\begin{theorem}\label{thm:chr-calkin}
Let $\lambda\in\{L,f\}$. For every uncountable regular cardinal $\kappa$, the functor
\[
 q_\kappa\colon\varprojlim_n(L_n^\lambda\Sp)^\kappa\longrightarrow\varprojlim_n\Calkc_\kappa(L_n^\lambda\Sp)
\]
of \eqref{eq:calkin-comparison-general} is not a homological epimorphism, even onto its image. In particular, Theorem~\ref{thm:efimov-criterion} does not apply to the chromatic and telescopic towers.
\end{theorem}
\begin{proof}
This is Theorem~\ref{thm:calkin-not-hom-epi}\textup{(2)} and~\textup{(3)}, proved in Appendix~\ref{app:calkin-comparison}.
\end{proof}

\section{Limit of the arithmetic tower}\label{sec:arithmetic}

The adic tower $(\mathcal D(\Z/p^m))_{m\geq1}$ considered by Efimov \cite{EfimovLimits} consists of infinitesimal thickenings of the single point $\operatorname{Spec}\F_p$. The chromatic and telescopic towers behave differently: moving up either tower adds one height at a time. Explicit computations in these towers are notoriously difficult. Instead, in this section we study an arithmetic tower that adds one closed point of $\operatorname{Spec}\Z$ at a time. For this tower, we can ask the analogues of the questions raised for the chromatic and telescopic towers. These can be answered by explicit computation.

\subsection{Definition and basic properties}\label{subsec:ar-tower}
Throughout this section, $q$ denotes a rational prime. Enumerate the rational primes as $p_1<p_2<\cdots$ and for $n\geq0$ let
\[
 R_n=\Z[1/q\mid q\notin\{p_1,\ldots,p_n\}].
\]
Thus $R_0=\Q$, $R_n=R_{n+1}[1/p_{n+1}]$, and $\operatorname{Spec}R_n$ consists of the generic point together with the closed points $(p_1),\ldots,(p_n)$. Base change functors between these derived categories are strongly continuous, because their right adjoints, restriction of scalars, preserve colimits. Each transition functor $\mathcal D(R_{n+1})\to\mathcal D(R_n)$ is moreover a localization in $\Catdual$: restriction of scalars along $R_{n+1}\to R_n$ is fully faithful, with essential image the modules on which $p_{n+1}$ acts invertibly. The base change functors $\mathcal D(\Z)\to\mathcal D(R_n)$ induce a strongly continuous functor
\[
 F_{\mathrm{ar}}\colon\mathcal D(\Z)\longrightarrow\limdual_n\mathcal D(R_n).
\]

\begin{lemma}\label{lem:ar-finite}
For every $n\geq0$, the transition functor $\mathcal D(R_{n+1})\to \mathcal D(R_n)$ is a finite localization whose kernel is generated by $R_{n+1}/p_{n+1}$. Consequently, $\Perf(R_{n+1})\to\Perf(R_n)$ is a Karoubi localization.
\end{lemma}

\begin{proof}
For a commutative ring $R$ and an element $p\in R$, the kernel of $\mathcal D(R)\to\mathcal D(R[1/p])$ is generated by the perfect complex $\cofib(p\colon R\to R)$ \cite[Example~2.9.13]{KNP}.
\end{proof}

\begin{proposition}\label{prop:ar-not-sml}
For every $n\geq0$, the $R_{n+1}$-module $R_n$ is not perfect. In particular, the tower $(\mathcal D(R_n))_{n\geq0}$ is not strongly Mittag--Leffler.
\end{proposition}

\begin{proof}
Write $R=R_{n+1}$ and $p=p_{n+1}$. Then $R[1/p]\simeq\colim_{m\geq0}p^{-m}R$ in $\mathcal D(R)$. Suppose that $R[1/p]$ is perfect. Then it is compact in $\mathcal D(R)$. Hence its identity factors through some stage: there is a map $s\colon R[1/p]\to p^{-m}R$ with $\iota_m\circ s=\mathrm{id}$, where $\iota_m\colon p^{-m}R\hookrightarrow R[1/p]$ is the inclusion. Then $\iota_m$ is surjective. But $p^{-(m+1)}$ is not in $p^{-m}R$, a contradiction.
\end{proof}

\subsection{Arithmetic fracture}\label{subsec:ar-patching}
In this subsection, we study $\mathcal{D}(R_n)$ by arithmetic fracture and show that $\limdual_n\mathcal{D}(R_n)$ is compactly generated. We have the following pullback square of commutative rings:
\begin{equation}\label{eq:ar-fracture}
\begin{tikzcd}
 R_n\arrow[r]\arrow[d] & \Q\arrow[d]\\
 \prod_{i\leq n}\Z_{p_i}\arrow[r] & \prod_{i\leq n}\Q_{p_i}
\end{tikzcd}
\end{equation}

\begin{proposition}\label{prop:ar-finite-patching}
For every $n\geq0$, base change induces an equivalence
\[
 \mathcal D(R_n)\xrightarrow{\ \sim\ }
 \mathcal D(\Q)\times_{\prod_{i\leq n}\mathcal D(\Q_{p_i})}\prod_{i\leq n}\mathcal D(\Z_{p_i}).
\]
The pullback is computed both in $\PrL$ and in $\Catdual$. These equivalences are compatible with the transition functors, which on the right-hand side forget the factors indexed by $p_{n+1}$.
\end{proposition}

\begin{proof}
We use derived Milnor patching \cite[Theorem~26]{TammeExcision}. Let
\[
\begin{tikzcd}
 A\arrow[r]\arrow[d] & A'\arrow[d]\\
 B\arrow[r] & B'
\end{tikzcd}
\]
be a pullback square of $\mathbb E_1$-rings in which the multiplication map $A'\otimes_AA'\to A'$ is an equivalence. Then extension of scalars induces an equivalence of categories of left modules
\[
 \Mod_A\xrightarrow{\ \sim\ }\Mod_{A'}\times_{\Mod_{B'}}\Mod_B .
\]

We apply this to the square \eqref{eq:ar-fracture} and obtain
\[
 \mathcal D(R_n)\xrightarrow{\ \sim\ }
 \mathcal D(\Q)\times_{\mathcal D(\prod_{i\leq n}\Q_{p_i})}
 \mathcal D\Bigl(\prod_{i\leq n}\Z_{p_i}\Bigr).
\]
For finite products, $\mathcal D(\prod_{i\leq n}\Q_{p_i})\simeq\prod_{i\leq n}\mathcal D(\Q_{p_i})$ and $\mathcal D(\prod_{i\leq n}\Z_{p_i})\simeq\prod_{i\leq n}\mathcal D(\Z_{p_i})$. This gives the equivalence of the proposition, where the pullback is formed in $\PrL$. Both functors in the pullback are strongly continuous. Moreover, $\prod_{i\leq n}\mathcal D(\Z_{p_i})\to\prod_{i\leq n}\mathcal D(\Q_{p_i})$ is a localization. Theorem~\ref{thm:dualizable-pullbacks}\textup{(i)} therefore shows that the pullback is also a pullback in $\Catdual$.
\end{proof}

For each prime $q$, localization gives a Verdier sequence
\[
 \Perf_{q\text{-tors}}(\Z_q)\longrightarrow\Perf(\Z_q)\longrightarrow\Perf(\Q_q),
\]
where $\Perf_{q\text{-tors}}(\Z_q)$ denotes the perfect $\Z_q$-complexes with $q$-power torsion homology. Products in $\Catperf$ preserve Verdier sequences \cite[Lemma~5.2]{KasprowskiWinges}, so the sequence
\[
 \prod_q\Perf_{q\text{-tors}}(\Z_q)\longrightarrow\prod_q\Perf(\Z_q)\longrightarrow\prod_q\Perf(\Q_q)
\]
is a Verdier sequence as well. In particular,
\[
 \Ind(\prod_q\Perf(\Z_q))\to\Ind(\prod_q\Perf(\Q_q))
\]
is a finite localization with kernel $\Ind(\prod_q\Perf_{q\text{-tors}}(\Z_q))$, by Proposition~\ref{prop:neeman-thomason}\textup{(ii)}.

The following theorem describes the dualizable limit of the tower $(\mathcal D(R_n))_n$ and shows that it is compactly generated. This theorem is a special case of Theorem~\ref{thm:main-localization}\textup{(ii)}.

\begin{theorem}\label{thm:ar-compact-generation}
There are equivalences
\begin{gather*}
 \limdual_n\mathcal D(R_n)\simeq
 \mathcal D(\Q)\times_{\Ind(\prod_q\Perf(\Q_q))}\Ind\Bigl(\prod_q\Perf(\Z_q)\Bigr)\simeq
 \Ind\bigl(\varprojlim_n\Perf(R_n)\bigr),\\
 \varprojlim_n\Perf(R_n)\simeq
 \Perf(\Q)\times_{\prod_q\Perf(\Q_q)}\prod_q\Perf(\Z_q).
\end{gather*}
In particular, $\limdual_n\mathcal D(R_n)$ is compactly generated. Moreover, the projection $\varprojlim_n\Perf(R_n)\to\Perf(\Q)$ is a Karoubi localization with kernel $\prod_q\Perf_{q\text{-tors}}(\Z_q)$.
\end{theorem}

\begin{proof}
By Theorem~\ref{thm:dualizable-products}\textup{(ii)}, we have
\begin{gather*}
 \limdual_n\prod_{i\leq n}\mathcal D(\Z_{p_i})\simeq\prod_q\nolimits^{\mathrm{dual}}\mathcal D(\Z_q)\simeq\Ind\Bigl(\prod_q\Perf(\Z_q)\Bigr),\\
 \limdual_n\prod_{i\leq n}\mathcal D(\Q_{p_i})\simeq\prod_q\nolimits^{\mathrm{dual}}\mathcal D(\Q_q)\simeq\Ind\Bigl(\prod_q\Perf(\Q_q)\Bigr)
\end{gather*}
Limits commute with pullbacks, so Proposition~\ref{prop:ar-finite-patching} gives
\[
 \limdual_n\mathcal D(R_n)\simeq
 \mathcal D(\Q)\times^{\mathrm{dual}}_{\Ind(\prod_q\Perf(\Q_q))}\Ind\Bigl(\prod_q\Perf(\Z_q)\Bigr).
\]
The functor $\Ind(\prod_q\Perf(\Z_q))\to\Ind(\prod_q\Perf(\Q_q))$ is a localization, so Theorem~\ref{thm:dualizable-pullbacks}\textup{(i)} identifies this with the pullback
\[
 \mathcal P=\mathcal D(\Q)\times_{\Ind(\prod_q\Perf(\Q_q))}\Ind\Bigl(\prod_q\Perf(\Z_q)\Bigr)
\]
in $\PrL$ and we have a localization sequence
\[
 0\longrightarrow\Ind\Bigl(\prod_q\Perf_{q\text{-tors}}(\Z_q)\Bigr)\longrightarrow\mathcal P\xrightarrow{\ G\ }\mathcal D(\Q)\longrightarrow0.
\]

Applying Proposition~\ref{prop:compact-objects-of-limits}\textup{(ii)} gives
\[
 \varprojlim_n\Perf(R_n)\simeq\mathcal P^\omega\simeq\Perf(\Q)\times_{\prod_q\Perf(\Q_q)}\prod_q\Perf(\Z_q).
\]
In particular, $u=(\Q,(\Z_q)_q)$ and $(0,t)$ for $t\in\prod_q\Perf_{q\text{-tors}}(\Z_q)$ are compact in $\mathcal P$. It therefore suffices to show that these objects generate $\mathcal P$.

Let $x\in\mathcal P$ satisfy $\Map(u,x)\simeq0$ and $\Map((0,t),x)\simeq0$ for every $t$. Since the objects $(0,t)$ generate the kernel of $G$, we have $x\simeq G^RG(x)$. Therefore,
\[
 0\simeq\Map(u,x)\simeq\Map_{\mathcal D(\Q)}(G(u),G(x))\simeq\Map_{\mathcal D(\Q)}(\Q,G(x)).
\]
The object $\Q$ generates $\mathcal D(\Q)$. Hence $G(x)=0$ and $x=0$.
\end{proof}

\subsection{K-theory of the arithmetic tower}\label{subsec:ar-continuity}
In this subsection, we show that K-theory commutes with the limit of the arithmetic tower (Theorem~\ref{thm:ar-continuity}).

We first recall the K-theory of $R_n$. Quillen's localization and d\'evissage theorems \cite[\S5]{QuillenHigher} give a fiber sequence
\begin{equation}\label{eq:ar-localization-finite}
 \bigoplus_{i\leq n}K(\F_{p_i})\longrightarrow K(R_n)\longrightarrow
 K(\Q),
\end{equation}
compatible with the transition functors, which on the left forget the summand indexed by $p_{n+1}$.

The following theorem is also a special case of Theorem~\ref{thm:main-localization}\textup{(i)}. Here we prove it by explicit computation.

\begin{theorem}\label{thm:ar-continuity}
The canonical maps
\[
 \Kcont(\limdual_n\mathcal D(R_n))\xleftarrow{\ \sim\ }
 K(\varprojlim_n\Perf(R_n))\xrightarrow{\ \sim\ }\varprojlim_nK(R_n)
\]
are equivalences.
\end{theorem}

\begin{proof}
The first equivalence follows from Theorems~\ref{thm:ar-compact-generation} and~\ref{thm:continuous-k-theory}\textup{(i)}. Applying K-theory to the Karoubi localization of Theorem~\ref{thm:ar-compact-generation} gives a fiber sequence
\begin{equation}\label{eq:ar-localization-limit}
 K\Bigl(\prod_q\Perf_{q\text{-tors}}(\Z_q)\Bigr)\longrightarrow
 K\bigl(\varprojlim_n\Perf(R_n)\bigr)\longrightarrow
 K(\Q).
\end{equation}
D\'evissage and Theorem~\ref{thm:k-products} identify its first term as
\[
 K\Bigl(\prod_q\Perf_{q\text{-tors}}(\Z_q)\Bigr)\simeq
 \prod_qK\bigl(\Perf_{q\text{-tors}}(\Z_q)\bigr)
 \simeq\prod_qK(\F_q).
\]
The projections $\varprojlim_m\Perf(R_m)\to\Perf(R_n)$ induce a map from \eqref{eq:ar-localization-limit} to the inverse limit of \eqref{eq:ar-localization-finite}:
\[
\begin{tikzcd}[column sep=large]
 \prod_qK(\F_q)\arrow[r]\arrow[d,"\simeq"'] &
 K\bigl(\varprojlim_n\Perf(R_n)\bigr)\arrow[r]\arrow[d] & K(\Q)\arrow[d,equal]\\
 \varprojlim_n\bigoplus_{i\leq n}K(\F_{p_i})\arrow[r] & \varprojlim_nK(R_n)\arrow[r] & K(\Q).
\end{tikzcd}
\]
Both rows are fiber sequences and the left vertical map is an equivalence, so the middle vertical map is an equivalence.
\end{proof}

\begin{example}\label{ex:ar-examples}
By Theorem~\ref{thm:ar-compact-generation}, an object of $\varprojlim_n\Perf(R_n)$ is a triple $(V,(M_q)_q,\varphi)$, where $V\in\Perf(\Q)$, $M_q\in\Perf(\Z_q)$ for every prime $q$, and $\varphi=(\varphi_q)_q$ is a family of equivalences
\[
 \varphi_q\colon V\otimes_\Q\Q_q\xrightarrow{\ \sim\ }M_q\otimes_{\Z_q}\Q_q .
\]
In particular, $\varprojlim_n\Perf(R_n)$ contains the following objects:
\begin{align*}
 u&=F_{\mathrm{ar}}(\Z)=\bigl(\Q,\ (\Z_q)_q,\ (\mathrm{id}_{\Q_q})_q\bigr),\\
 t&=\bigl(0,\ (\F_q)_q,\ 0\bigr),\\
 L_a&=\bigl(\Q,\ (q^{a_q}\Z_q)_q,\ (\mathrm{id}_{\Q_q})_q\bigr),
\end{align*}
where $a=(a_q)\in\prod_q\Z$. For each $n$, the image of $t$ under the projection $\mathrm{pr}_n\colon\varprojlim_m\Perf(R_m)\to\Perf(R_n)$ is $t_n=\bigoplus_{i\leq n}R_n/p_i$. It is the arithmetic analogue of the object $Z^\lambda$ of Proposition~\ref{prop:chr-finite}. For every prime $p$, the object $F_{\mathrm{ar}}(\Z/p)$, whose $p$-adic component is $\F_p$ and whose other components vanish, is a direct summand of $t$.
\end{example}

\begin{corollary}\label{cor:ar-k0}
There is an isomorphism
\[
 K_0(\varprojlim_n\Perf(R_n))\cong\Z\oplus
 \Bigl(\prod_q\Z\Big/\bigoplus_q\Z\Bigr),
\]
where the first summand is given by the rank. For a sequence $a\in\prod_q\Z$ with $a_q\geq0$, the class $[u]-[L_a]$ maps to the class of $a$ in the second summand. For arbitrary $a,b\in\prod_q\Z$, one has $L_a\simeq L_b$ if and only if $a-b$ has finite support.
\end{corollary}

\begin{proof}
Taking homotopy groups of \eqref{eq:ar-localization-limit} and using d\'evissage gives an exact sequence
\[
 \Q^\times\xrightarrow{\partial}\prod_q\Z\longrightarrow
 K_0(\varprojlim_n\Perf(R_n))\xrightarrow{\operatorname{rk}}\Z\longrightarrow0,
\]
where the rank map and the boundary map are given by
\[
 \operatorname{rk}\bigl[(V,(M_q)_q,\varphi)\bigr]=\chi(V)=\sum_i(-1)^i\dim_\Q H_i(V),
 \qquad
 \partial(r)=\bigl(v_q(r)\bigr)_q\quad(r\in\Q^\times).
\]
Here we use the facts that $K_1(\Q)=\Q^\times$, $K_0(\F_q)=K_0(\Q)=\Z$, and $K_{-1}(\F_q)=0$. Every rational number has finitely many nonzero valuations; conversely, a finitely supported tuple $(a_q)_q$ is the divisor of $\prod_q q^{a_q}\in\Q^\times$. Therefore, $\operatorname{im}(\partial)=\bigoplus_q\Z$, and
\[
 \ker(\operatorname{rk})\cong\prod_q\Z\Big/\bigoplus_q\Z.
\]
The object $u$ has rank one, so the map $\Z\to K_0(\varprojlim_n\Perf(R_n))$, $m\mapsto m[u]$, is a section of the rank map and gives the desired decomposition.

The local inclusions $q^{a_q}\Z_q\subset\Z_q$ for $a\geq0$ and the identity on the rational component define a morphism $L_a\to u$. Its rational cofiber is zero, so its cofiber sequence is
\[
 L_a\longrightarrow u\longrightarrow(0,(\Z_q/q^{a_q})_q).
\]
Each quotient has length $a_q$ and d\'evissage therefore identifies its class with $a_q\in K_0(\F_q)$. The cofiber relation identifies $[u]-[L_a]$ with the image of $(a_q)_q$ in the kernel of the rank map.

An equivalence $L_a\simeq L_b$ is given on rational components by multiplication by some $r\in\Q^\times$. Compatibility with the specified rationalizations requires $r q^{a_q}\Z_q=q^{b_q}\Z_q$. Such an $r$ exists precisely when $b-a$ has finite support.
\end{proof}

\begin{remark}\label{rem:ar-derived-limit}
Every \emph{finitely generated} rank-one torsion-free $\Z$-module is isomorphic to $\Z$. Likewise, the component of $L_a$ at each finite stage is the principal fractional ideal $(\prod_{i\leq n}p_i^{a_{p_i}})R_n$, hence isomorphic to $R_n$. These stagewise trivializations need not be compatible throughout the tower: a trivialization of $L_a$ must come from one rational scalar realizing all the prescribed valuations. The extra summand in Corollary~\ref{cor:ar-k0} records this distinction at the level of $K_0$.

More precisely, the semilocal PIDs $R_n$ have $K_1(R_n)=R_n^\times$ \cite[Lemma~III.1.4]{WeibelKbook} and $K_0(R_n)=\Z$. A rational number is a unit in $R_n$ exactly when its valuations at $p_1,\ldots,p_n$ vanish, giving a short exact sequence of inverse systems
\[
 0\longrightarrow R_n^\times\longrightarrow\Q^\times
 \xrightarrow{(v_{p_i})_{i\leq n}}\bigoplus_{i\leq n}\Z\longrightarrow0.
\]
The transitions are inclusions on the unit groups, identities on $\Q^\times$, and forgetting maps on the valuation groups. The latter two systems have vanishing $\varprojlim^1$, and the inverse limit of the valuation groups is $\prod_q\Z$. The derived-limit long exact sequence therefore reads
\[
 0\longrightarrow\varprojlim_nR_n^\times\longrightarrow\Q^\times
 \xrightarrow{(v_q)_q}\prod_q\Z\longrightarrow
 \varprojlim\nolimits^1_nR_n^\times\longrightarrow0,
\]
so $\varprojlim^1_nK_1(R_n)\cong\prod_q\Z/\bigoplus_q\Z$. Theorem~\ref{thm:ar-continuity} gives $K(\varprojlim_n\Perf(R_n))\simeq\varprojlim_nK(R_n)$. The Milnor exact sequence therefore takes the form
\[
 0\longrightarrow\varprojlim\nolimits_n^1K_1(R_n)
 \longrightarrow K_0\bigl(\varprojlim_n\Perf(R_n)\bigr)
 \xrightarrow{\operatorname{rk}}\Z\longrightarrow0,
\]
since $\varprojlim_nK_0(R_n)=\Z$. Thus the extra summand consists of classes that vanish in $K_0(R_n)$ at every finite stage.

For example, let $\mathbf 1\in\prod_q\Z$ be the sequence with $\mathbf 1_q=1$ for every prime $q$. The cofiber of the morphism $L_{\mathbf 1}\to u$ constructed in the proof of Corollary~\ref{cor:ar-k0} is
\[
 \bigl(0,(\Z_q/q\Z_q)_q\bigr)=\bigl(0,(\F_q)_q\bigr)=t,
\]
the object of Example~\ref{ex:ar-examples}. Hence
\[
 [t]=[u]-[L_{\mathbf 1}]\longleftrightarrow
 \overline{(1,1,1,\ldots)}\neq0
 \quad\text{in }\prod_q\Z\Big/\bigoplus_q\Z.
\]
Nevertheless, $[t_n]=0$ for every $n$: each summand $R_n/p_i$ has a resolution $R_n\xrightarrow{p_i}R_n$, so its class in $K_0(R_n)$ is zero. This exhibits explicitly the $\varprojlim^1$ contribution that is invisible in the individual groups $K_0(R_n)$.
\end{remark}

Efimov's criterion (Theorem~\ref{thm:efimov-criterion}) does not apply to the arithmetic tower, although K-theory commutes with its limit by Theorem~\ref{thm:ar-continuity}. The tower is not strongly Mittag--Leffler (Proposition~\ref{prop:ar-not-sml}), and even the weaker hypothesis of Theorem~\ref{thm:efimov-criterion} fails for every $\kappa \geq \omega_1$:

\begin{theorem}\label{thm:ar-calkin}
For every uncountable regular cardinal $\kappa$, the functor
\[
 q_\kappa\colon \varprojlim_n\mathcal D(R_n)^{\kappa}\longrightarrow
 \varprojlim_n\Calkc_{\kappa}(\mathcal D(R_n))
\]
of \eqref{eq:calkin-comparison-general} is not a homological epimorphism, even onto its image.
\end{theorem}
\begin{proof}
This is Theorem~\ref{thm:calkin-not-hom-epi}\textup{(1)}, proved in Appendix~\ref{app:calkin-comparison}.
\end{proof}

\subsection{An arithmetic analogue of Waldhausen's conjecture}\label{subsec:ar-splitting}
In this subsection, we study the arithmetic analogue of Waldhausen's chromatic convergence conjecture (Conjecture~\ref{conj:waldhausen}), namely the functor $F_{\mathrm{ar}}\colon\mathcal D(\Z)\to\limdual_n\mathcal D(R_n)$ of Section~\ref{subsec:ar-tower}. Under the equivalence of Theorem~\ref{thm:ar-compact-generation}, it is the $\Ind$-extension of $\Perf(\Z)\to\varprojlim_n\Perf(R_n)$. We study the induced map
\[
 \Kcont(F_{\mathrm{ar}})\colon K(\Z)\longrightarrow\Kcont\bigl(\limdual_n\mathcal D(R_n)\bigr)\simeq\varprojlim_nK(R_n).
\]
We prove that this map is not an equivalence, but that it splits (Theorem~\ref{thm:ar-splitting}). The splitting does not come from the categorical level: $F_{\mathrm{ar}}$ is not fully faithful and admits no retraction in $\Catdual$ (Proposition~\ref{prop:ar-retraction}).

We write $Y/X$ for the cofiber of a map $X\to Y$ of spectra. For instance, $\prod_qK(\F_q)/\bigoplus_qK(\F_q)$ is the cofiber of the canonical map from the sum to the product. Let $f\colon K(\Z)\to\varprojlim_nK(R_n)$ be the natural map that is identified with $\Kcont(F_{\mathrm{ar}})$ by Theorem~\ref{thm:ar-continuity}.

\begin{proposition}\label{prop:ar-pushout}
There is a pushout square of spectra
\[
\begin{tikzcd}
 \bigoplus_qK(\F_q)\arrow[r,"t_*"]\arrow[d]&K(\Z)\arrow[d,"f"]\\
 \prod_qK(\F_q)\arrow[r]&\varprojlim_nK(R_n).
\end{tikzcd}
\]
Here $t_*$ is the sum of the transfers along $\Z\to\F_q$. In particular, there is a cofiber sequence
\begin{equation}\label{eq:ar-cofiber}
 K(\Z)\xrightarrow{\ f\ }\varprojlim_nK(R_n)\longrightarrow
 \prod_qK(\F_q)\Big/\bigoplus_qK(\F_q).
\end{equation}
\end{proposition}

\begin{proof}
Quillen's localization and d\'evissage theorems give a fiber sequence
\[
 \bigoplus_qK(\F_q)\xrightarrow{t_*}K(\Z)\longrightarrow K(\Q).
\]
For each $n$, base change along $\Z\to R_n$ gives a map of fiber sequences
\[
\begin{tikzcd}
 \bigoplus_qK(\F_q)\arrow[r,"t_*"]\arrow[d]&K(\Z)\arrow[r]\arrow[d]&K(\Q)\arrow[d,equal]\\
 \bigoplus_{i\leq n}K(\F_{p_i})\arrow[r]&K(R_n)\arrow[r]&K(\Q),
\end{tikzcd}
\]
whose bottom row is \eqref{eq:ar-localization-finite}. Passing to the limit gives the stated square. The induced map on horizontal cofibers is the identity of $K(\Q)$, so the square is a pushout.
\end{proof}

The map $f$ admits a retraction if and only if the boundary map $\delta$ of the cofiber sequence \eqref{eq:ar-cofiber} is nullhomotopic. We show that $\delta$ is nullhomotopic using phantom maps. We briefly recall the notion of phantom maps and their characterization in terms of Brown--Comenetz duality, following \cite{ChristensenHovey}.

\begin{definition}\label{def:phantom}
A map of spectra $\alpha\colon W\to E$ is \emph{phantom} if $\alpha\circ g\simeq0$ for every finite spectrum $V$ and every map $g\colon V\to W$.
\end{definition}

\begin{definition}\label{def:bc-duality}
For an abelian group $A$, write $A^*=\Hom(A,\Q/\Z)$. Let $I_{\Q/\Z}$ be the spectrum representing the cohomology theory $X\mapsto(\pi_0X)^*$. For a spectrum $E$, define
\[
 IE=F(E,I_{\Q/\Z}),\qquad C(E)=\fib\bigl(e_E\colon E\to I^2E\bigr),
\]
where $e_E$ is the canonical double-duality map. We call $IE$ the \emph{Brown--Comenetz dual} of $E$.
\end{definition}

It follows directly from the definition that $\pi_jIE\cong(\pi_{-j}E)^*$ for every $j$.

\begin{lemma}\label{lem:ar-bc-fiber}
For every spectrum $E$ and every $j\in\Z$, the map $C(E)\to E$ induces zero on $\pi_j$ and there is a natural isomorphism
\begin{equation}\label{eq:ar-bc-fiber}
 \pi_jC(E)\cong(\pi_{j+1}E)^{**}/\pi_{j+1}E.
\end{equation}
\end{lemma}

\begin{proof}
Applying the formula $\pi_jIE\cong(\pi_{-j}E)^*$ twice gives
\[
 \pi_jI^2E\cong(\pi_{-j}IE)^*\cong(\pi_jE)^{**},
\]
and under this identification $\pi_j(e_E)$ is the evaluation map $\mathrm{ev}\colon\pi_jE\to(\pi_jE)^{**}$. The evaluation map $\mathrm{ev}\colon A\to A^{**}$ is injective for every abelian group $A$, because $\Q/\Z$ is an injective cogenerator of abelian groups. The fiber sequence $C(E)\to E\xrightarrow{e_E}I^2E$ gives 
\[
 \pi_{j+1}E\xrightarrow{\ \mathrm{ev}\ }(\pi_{j+1}E)^{**}\longrightarrow\pi_jC(E)\longrightarrow\pi_jE\xrightarrow{\ \mathrm{ev}\ }(\pi_jE)^{**}.
\]
The last map is injective. Hence $\pi_jC(E)$ is the cokernel of the first map, which is \eqref{eq:ar-bc-fiber}.
\end{proof}

\begin{proposition}[{\cite[Proposition~2.1]{ChristensenHovey}}]\label{prop:ar-phantom-criterion}
Let $E$ be a spectrum. A map $\alpha\colon W\to E$ is phantom if and only if $e_E\alpha\simeq0$, or equivalently, if and only if $\alpha$ factors through $C(E)\to E$.
\end{proposition}

\begin{lemma}\label{lem:ar-phantom-rational}
Let $E$ be a spectrum such that $\pi_jE$ is finitely generated for every $j$. Then $C(E)$ is rational.
\end{lemma}

\begin{proof}
This is contained in the proof of \cite[Theorem~2.2]{ChristensenHovey}. By Lemma~\ref{lem:ar-bc-fiber}, it suffices to show that $A^{**}/A$ is a $\Q$-vector space for every finitely generated abelian group $A$. Write $A=\Z^r\oplus T$ with $T$ finite. The evaluation map $T\to T^{**}$ is an isomorphism for finite $T$. We have $\Z^*=\Q/\Z$ and $\Z^{**}=\Hom(\Q/\Z,\Q/\Z)=\widehat\Z$, and evaluation is the inclusion $\Z\subset\widehat\Z$. Therefore,
\[
 A^{**}/A\cong(\widehat\Z/\Z)^r.
\]
The group $\widehat\Z/\Z$ is uniquely divisible, hence a $\Q$-vector space.
\end{proof}

\begin{lemma}\label{lem:ar-phantom}
\leavevmode
\begin{enumerate}[label=\textup{(\roman*)},leftmargin=*]
\item For every family of spectra $(E_i)$, the boundary map $\cofib(\bigoplus_iE_i\to\prod_iE_i)\to\Sigma\bigoplus_iE_i$ is phantom.
\item Let $\alpha\colon W\to U$ be phantom and let $g\colon U\to V$ be a map whose rationalization $g_{\Q}$ is zero. If every $\pi_jV$ is finitely generated, then $g\circ\alpha=0$. No finiteness assumption on $U$ or $W$ is required.
\end{enumerate}
\end{lemma}

\begin{proof}
(i) For a finite spectrum $V$, the map $[V,\bigoplus_iE_i]=\bigoplus_i[V,E_i]\to\prod_i[V,E_i]=[V,\prod_iE_i]$ is injective, and the same holds for every suspension of $V$. The long exact sequence shows that the boundary induces zero on $[V,-]$.

(ii) Factor $\alpha$ through $C(U)\to U$. By naturality, it suffices to show that $C(g)\colon C(U)\to C(V)$ is null. Fix $j$ and let $a=\pi_{j+1}g\colon A\to B$. Its image $T=a(A)$ is torsion because $g_{\Q}=0$, and finite because $B$ is finitely generated. Write $a=i\circ p$ with $p\colon A\to T$ and $i\colon T\hookrightarrow B$. By naturality of the evaluation map, the square
\[
\begin{tikzcd}
 T\arrow[r,"i"]\arrow[d,"\mathrm{ev}_T"',"\cong"]&B\arrow[d,"\mathrm{ev}_B"]\\
 T^{**}\arrow[r,"i^{**}"]&B^{**}
\end{tikzcd}
\]
commutes and $\mathrm{ev}_T$ is an isomorphism because $T$ is finite. Hence
\[
 a^{**}=i^{**}\circ p^{**}=\mathrm{ev}_B\circ i\circ\mathrm{ev}_T^{-1}\circ p^{**},
\]
so the image of $a^{**}$ is contained in $\mathrm{ev}_B(B)$. The map $\pi_jC(g)$ corresponds under \eqref{eq:ar-bc-fiber} to the map
\[
 A^{**}/A\longrightarrow B^{**}/B
\]
induced by $a^{**}$, so it is zero. Hence $\pi_*C(g)=0$. Finally, $C(V)$ is rational, so $C(g)$ factors through the rationalization of $C(U)$. Maps of rational spectra are determined by the maps on their graded homotopy groups. Therefore, $C(g)=0$.
\end{proof}

\begin{theorem}\label{thm:ar-splitting}
The map $f\colon K(\Z)\to\varprojlim_nK(R_n)$ admits a retraction in spectra. Therefore, there is a noncanonical equivalence
\[
 \varprojlim_nK(R_n)\simeq K(\Z)\oplus\Bigl(\prod_qK(\F_q)\Big/\bigoplus_qK(\F_q)\Bigr)
\]
under which $f$ is the inclusion of the first summand.
\end{theorem}

\begin{proof}
The boundary $\beta$ of the sum-to-product map is phantom by Lemma~\ref{lem:ar-phantom}\textup{(i)}. Quillen's finite-generation theorem shows that $K_j(\Z)$ is finitely generated for $j\geq0$ \cite{QuillenFinite}, and the negative K-groups of $\Z$ vanish.

It remains to check that $(t_*)_{\Q}=0$. The positive K-groups of finite fields are finite \cite{QuillenFields}. Hence the rationalized source of $t_*$ is a sum of copies of $H\Q$ in degree zero. Each transfer is zero on $K_0$, since
\[
 0\longrightarrow\Z\xrightarrow{q}\Z\longrightarrow\Z/q\longrightarrow0
\]
gives $[\Z/q]=0$ in $K_0(\Z)$. Thus $(t_*)_{\Q}=0$. Applying Lemma~\ref{lem:ar-phantom}\textup{(ii)} to $\alpha=\beta$ and $g=\Sigma t_*$ gives $\delta=(\Sigma t_*)\beta=0$, which splits \eqref{eq:ar-cofiber}.
\end{proof}

\begin{remark}
Working in $\ell$-local spectra and using Brown--Comenetz duality with values in $\Q_\ell/\Z_\ell$, the same proof gives a retraction of
\[
 K(\Z)_{(\ell)}\longrightarrow\varprojlim_n\bigl(K(R_n)_{(\ell)}\bigr)
\]
for every prime $\ell$. For $\ell=p$, this is the arithmetic analogue of \cite[Theorem~1.10]{BMYK}.
\end{remark}

\begin{corollary}\label{cor:ar-defect}
The spectrum $\prod_qK(\F_q)/\bigoplus_qK(\F_q)$ is connective, and
\[
 \begin{aligned}
 \pi_0\Bigl(\prod_qK(\F_q)\Big/\bigoplus_qK(\F_q)\Bigr)&\cong\prod_q\Z\Big/\bigoplus_q\Z,\\
 \pi_{2a-1}\Bigl(\prod_qK(\F_q)\Big/\bigoplus_qK(\F_q)\Bigr)&\cong
 \prod_q\Z/(q^a-1)\Big/\bigoplus_q\Z/(q^a-1),\\
 \pi_{2a}\Bigl(\prod_qK(\F_q)\Big/\bigoplus_qK(\F_q)\Bigr)&=0
 \end{aligned}
\]
for $a\geq1$. The groups in degrees $0$ and $2a-1$ are nonzero. In particular, the map $K(\Z)\to\Kcont(\limdual_n\mathcal D(R_n))$ is split injective but not an equivalence.
\end{corollary}

\begin{proof}
This follows from Quillen's computation $K_0(\F_q)=\Z$, $K_{2a-1}(\F_q)=\Z/(q^a-1)$, and $K_{2a}(\F_q)=0$ for $a\geq1$ \cite{QuillenFields}.
\end{proof}

Finally, we show that the splitting of Theorem~\ref{thm:ar-splitting} does not come from the categorical level.

\begin{proposition}\label{prop:ar-retraction}
\leavevmode
\begin{enumerate}[label=\textup{(\roman*)},leftmargin=*]
\item The endomorphism spectrum of $u=F_{\mathrm{ar}}(\Z)$ satisfies
\[
 \pi_0\operatorname{End}(u)\cong\Z,\qquad
 \pi_{-1}\operatorname{End}(u)\cong\varprojlim\nolimits^1_nR_n\cong
 \frac{\prod_q\Q_q}{\Q+\prod_q\Z_q}\neq0,
\]
and $\pi_i\operatorname{End}(u)=0$ otherwise. In particular, $F_{\mathrm{ar}}$ is not fully faithful.
\item Let $r\colon\limdual_n\mathcal D(R_n)\to \mathcal D(\Z)$ be a strongly continuous functor. Then $r(F_{\mathrm{ar}}(\Z/q))=0$ for all but finitely many primes $q$. In particular, $F_{\mathrm{ar}}$ admits no retraction in $\Catdual$.
\end{enumerate}
\end{proposition}

\begin{proof}
(i) By Theorem~\ref{thm:ar-compact-generation}, we have
\[
 \operatorname{End}(u)\simeq H\Q\times_{\prod_qH\Q_q}\prod_qH\Z_q
 \simeq
 \fib\Bigl(H\Q\oplus\prod_qH\Z_q
       \xrightarrow{\ \partial\ }\prod_qH\Q_q\Bigr),
\]
where $\partial(a,(b_q))=(a-b_q)_q$. Then $\operatorname{End}(u)$ has homotopy only in degrees $0$ and $-1$, and there is an exact sequence
\[
 0\to\pi_0\operatorname{End}(u)\to\Q\oplus\prod_q\Z_q\xrightarrow{\ \partial\ }\prod_q\Q_q\to\pi_{-1}\operatorname{End}(u)\to0 .
\]
The kernel of $\partial$ consists of the rational numbers lying in every $\Z_q$, that is, of $\Z$. The image of $\partial$ is $\Q+\prod_q\Z_q$, with $\Q$ embedded diagonally. It does not contain $(1/q)_q$: otherwise some $a\in\Q$ would satisfy $a-1/q\in\Z_q$, hence $a\notin\Z_q$, for every prime $q$. Hence $\pi_{-1}\operatorname{End}(u)\cong\prod_q\Q_q/(\Q+\prod_q\Z_q)$ is nonzero.

On the other hand, $u$ lies in $\varprojlim_n\Perf(R_n)$ and its image in $\Perf(R_n)$ is $R_n$. Proposition~\ref{prop:compact-objects-of-limits}\textup{(ii)} gives
\[
 \operatorname{End}(u)\simeq\varprojlim_n\operatorname{End}_{R_n}(R_n)\simeq\varprojlim_nHR_n,
\]
and the Milnor sequence identifies $\pi_{-1}\operatorname{End}(u)$ with $\varprojlim^1_nR_n$.

Finally, $F_{\mathrm{ar}}$ induces a map $H\Z=\operatorname{End}_{\mathcal D(\Z)}(\Z)\to\operatorname{End}(u)$, which is not an equivalence. Hence $F_{\mathrm{ar}}$ is not fully faithful.

(ii) Since $r$ is strongly continuous, it preserves compact objects. The object $t$ of Example~\ref{ex:ar-examples} is compact, so $M=r(t)$ is a perfect complex over $\Z$. Each $N_q=r(F_{\mathrm{ar}}(\Z/q))$ is a direct summand of $M$ (Example~\ref{ex:ar-examples}), and multiplication by $q$ is zero on $N_q$. If $N_q\neq0$, then $H_*(M)$ has nonzero $q$-torsion. This happens for only finitely many $q$, because $H_*(M)$ is finitely generated. If $r$ were a retraction of $F_{\mathrm{ar}}$, then $N_q\simeq\Z/q\neq0$ for each prime $q$, a contradiction.
\end{proof}

\begin{remark}\label{rem:ar-no-retraction-intuition}
This is the intuition behind Proposition~\ref{prop:ar-retraction}\textup{(ii)}. The compact object $t$ in $\limdual_n\mathcal D(R_n)$ packages infinitely many torsion pieces $\F_q$. A strongly continuous functor to $\mathcal D(\Z)$ must send $t$ to a perfect complex over $\Z$, and the homology of a perfect complex has torsion at only finitely many primes. Therefore no strongly continuous functor can undo $F_{\mathrm{ar}}$.
\end{remark}

\begin{remark}\label{rem:ar-lessons}
The arithmetic tower separates several properties that one might expect to go together.
\begin{enumerate}[label=\textup{(\roman*)},leftmargin=*]
\item K-theory commutes with the limit of the tower, although neither the strongly Mittag--Leffler condition nor the homological-epimorphism condition holds.
\item The map $K(\Z)\to\varprojlim_nK(R_n)$ splits in spectra with nonzero cofiber $\prod_qK(\F_q)/\bigoplus_qK(\F_q)$, but the splitting does not arise from a retraction in $\Catdual$.
\item Chromatic convergence implies that $F_L\colon\Spp\to\limdual_nL_n\Sp$ is fully faithful (Proposition~\ref{prop:chr-F-dual}\textup{(ii)}). By contrast, $F_{\mathrm{ar}}$ is not fully faithful; already $\varprojlim_nHR_n\not\simeq H\Z$ by Proposition~\ref{prop:ar-retraction}\textup{(i)}. Nevertheless, $K(\Z)\to\varprojlim_nK(R_n)$ splits by Theorem~\ref{thm:ar-splitting}. Thus a splitting on K-theory can exist even when the functor to the dualizable limit is not fully faithful. Full faithfulness of $F_f$ is equivalent to telescopic chromatic convergence $\Sph\simeq\varprojlim_nL_n^f\Sph$, which remains open. The arithmetic tower suggests that the splitting of Conjecture~\ref{conj:splitting} may hold regardless.
\end{enumerate}
\end{remark}

\section{Limits of localization towers}\label{sec:localization}

In the arithmetic tower, neither of Efimov's sufficient conditions holds, yet the dualizable limit is compactly generated and K-theory commutes with the inverse limit of the tower (Section~\ref{sec:arithmetic}). In this section we present a sufficient condition for K-theory to commute with inverse limits (Theorem~\ref{thm:main-localization}). As an application, we show that K-theory commutes with the inverse limits of the chromatic and telescopic towers (Theorem~\ref{thm:main-continuity}).

\subsection{Towers of Karoubi localizations}\label{subsec:loc-karoubi}
Throughout this subsection, let
\[
 \mathcal A_0\xleftarrow{\ q_0\ }\mathcal A_1\xleftarrow{\ q_1\ }
 \mathcal A_2\longleftarrow\cdots
\]
be a tower in $\Catperf$ in which every $q_n$ is a Karoubi localization (Definition~\ref{def:localizations}). Put $\mathcal A=\varprojlim_n\mathcal A_n$, let $p_n\colon \mathcal A\to\mathcal A_n$ be the projections, and put $\mathcal K_n=\ker(p_n)$. The factorization $p_n=q_np_{n+1}$ gives $\mathcal K_{n+1}\subset\mathcal K_n$.

\begin{theorem}\label{thm:loc-karoubi}
The canonical map $K(\mathcal A)\to\varprojlim_nK(\mathcal A_n)$ is an equivalence.
\end{theorem}

\begin{remark}\label{rem:loc-karoubi-hypothesis}
Heuristically, a Karoubi localization plays the role of a surjection, and Theorem~\ref{thm:loc-karoubi} is a categorical analogue of the vanishing of $\varprojlim^1$ for towers of abelian groups whose transition maps are surjective.
\end{remark}

\begin{corollary}\label{cor:loc-karoubi-chromatic}
For $\lambda\in\{L,f\}$, the canonical map
\[
 K\Bigl(\varprojlim_n\Perf(L_n^\lambda\Sph)\Bigr)\longrightarrow
 \varprojlim_nK(L_n^\lambda\Sph)
\]
is an equivalence.
\end{corollary}

\begin{corollary}\label{cor:loc-arithmetic}
For the rings $R_n$ of Section~\ref{sec:arithmetic}, the canonical map
\[
 K\Bigl(\varprojlim_n\Perf(R_n)\Bigr)\longrightarrow
 \varprojlim_nK(R_n)
\]
is an equivalence.
\end{corollary}

The proof of Theorem~\ref{thm:loc-karoubi} uses the following two propositions, from which the theorem follows by taking the inverse limit of the localization sequences.

\begin{proposition}\label{prop:loc-projection}
For every $n\geq0$, the projection $p_n\colon \mathcal A\to\mathcal A_n$ is a Karoubi localization.
\end{proposition}

\begin{proposition}\label{prop:loc-kernel}
The spectrum $\varprojlim_nK(\mathcal K_n)$ vanishes.
\end{proposition}

\begin{proof}[Proof of Theorem~\ref{thm:loc-karoubi}]
By Proposition~\ref{prop:loc-projection} and the localization property \eqref{eq:localization-sequence}, there are fiber sequences $K(\mathcal K_n)\to K(\mathcal A)\to K(\mathcal A_n)$, compatible with the inclusions $\mathcal K_{n+1}\subset\mathcal K_n$ and the functors $q_n$. Their inverse limit is a fiber sequence
\[
 \varprojlim_nK(\mathcal K_n)\longrightarrow K(\mathcal A)
 \longrightarrow\varprojlim_nK(\mathcal A_n),
\]
whose first term vanishes by Proposition~\ref{prop:loc-kernel}.
\end{proof}

The rest of this subsection proves these propositions, beginning with Proposition~\ref{prop:loc-kernel}. The limit $\varprojlim_nK(\mathcal K_n)$ is the fiber of $1-s$ on $\prod_nK(\mathcal K_n)$, where $s$ is the shift. We define an inverse $1+s+s^2+\cdots$ of $1-s$ using tail sums.

\begin{lemma}\label{lem:loc-tails}
Let $\mathcal P=\prod_{n\geq0}\mathcal K_n$. There are exact functors $S,T\colon \mathcal P\to\mathcal P$ given by
\[
 (Sb)_n=b_{n+1},\qquad (Tb)_n=\bigoplus_{j\geq n}b_j,
\]
where the indicated coproducts exist because they are finite at each height. These functors satisfy natural equivalences $T\simeq\id_{\mathcal P}\oplus ST$ and $TS\simeq ST$.
\end{lemma}

\begin{proof}
The functor $S$ is induced by the inclusions $\mathcal K_{n+1}\subset\mathcal K_n$. If $b_j\in\mathcal K_j$, then $p_kb_j=0$ for $k\leq j$. We define the object $(Tb)_n\in\mathcal A$ by its components
\begin{equation}\label{eq:loc-finite-sums}
 p_k\bigl((Tb)_n\bigr)=\bigoplus_{n\leq j<k}p_kb_j .
\end{equation}
This defines a functor $\mathcal P\to\mathcal A$, exact at every height and killed by $p_n$. Taking these functors for all $n$ defines $T\colon \mathcal P\to\mathcal P$.

The coproduct notation is justified by the natural inclusions of the $b_j$ and the equivalences
\begin{align*}
 \Map_{\mathcal A}\bigl((Tb)_n,y\bigr)
 &\simeq\varprojlim_k\prod_{j\geq n}\Map_{\mathcal A_k}(p_kb_j,p_ky)\\
 &\simeq\prod_{j\geq n}\varprojlim_k\Map_{\mathcal A_k}(p_kb_j,p_ky)\\
 &\simeq\prod_{j\geq n}\Map_{\mathcal A}(b_j,y).
\end{align*}

At each height $k>n$, the finite sum in \eqref{eq:loc-finite-sums} splits as
\[
 p_k\bigl((Tb)_n\bigr)\simeq p_kb_n\oplus\bigoplus_{n+1\leq j<k}p_kb_j,
\]
and for $k\leq n$ both sides vanish. Then $(Tb)_n\simeq b_n\oplus(Tb)_{n+1}$, hence $T\simeq\id\oplus ST$. Since
\[
 (TSb)_n=\bigoplus_{j\geq n}b_{j+1}=\bigoplus_{i\geq n+1}b_i=(STb)_n,
\]
we have $TS\simeq ST$.
\end{proof}

\begin{proof}[Proof of Proposition~\ref{prop:loc-kernel}]
Let $s=K(S)$ and $t=K(T)$ be endomorphisms of $K(\mathcal P)$. Additivity and Lemma~\ref{lem:loc-tails} give $t=1+st$ and $ts=st$. Therefore,
\[
 (1-s)t=1=t(1-s),
\]
so $1-s$ is an equivalence. The natural map $K(\mathcal P)\to\prod_nK(\mathcal K_n)$ is an equivalence by Theorem~\ref{thm:k-products}. It identifies $s$ with the shift induced by the inclusions $\mathcal K_{n+1}\subset\mathcal K_n$. Therefore,
\[
 \varprojlim_nK(\mathcal K_n)\simeq
 \fib\Bigl(\prod_nK(\mathcal K_n)\xrightarrow{\ 1-s\ }
 \prod_nK(\mathcal K_n)\Bigr)\simeq0.\qedhere
\]
\end{proof}

We now turn to Proposition~\ref{prop:loc-projection}. It suffices to prove that $p_0$ is a Karoubi localization, that is, that the induced functor $\mathcal A/\mathcal K_0\to\mathcal A_0$ has dense image and is fully faithful. Each of these properties reduces to lifting a morphism of $\mathcal A_0$ to a morphism of $\mathcal A$. A single Karoubi localization lifts objects only up to an obstruction in $K_0$ (Lemma~\ref{lem:thomason}). We therefore prescribe compatible $K_0$-classes in advance and correct the source inside the kernel at each stage (Lemma~\ref{lem:loc-lift}). The lifting problems then form a tower of spaces whose transition maps are surjective on $\pi_0$, so a lift exists through the whole tower (Lemma~\ref{lem:loc-coherent}).

\begin{lemma}\label{lem:loc-lift}
Let $q\colon \mathcal D\to\mathcal D'$ be a Karoubi localization in $\Catperf$ with kernel $\mathcal N$. Let $v\in\mathcal D$, $w\in\mathcal D'$, let $\alpha\colon w\to q(v)$ be a morphism, and let $c\in K_0(\mathcal D)$ satisfy $q_*(c)=[w]$. Then there exist a morphism $u\colon z\to v$ in $\mathcal D$ with $[z]=c$, an equivalence $e\colon q(z)\simeq w$, and a homotopy $q(u)\simeq\alpha\circ e$.
\end{lemma}

\begin{proof}
By Lemma~\ref{lem:thomason}, choose $z_0\in\mathcal D$ and an equivalence $e_0\colon q(z_0)\simeq w$. Identify $\mathcal D/\mathcal N$ with its fully faithful image in $\mathcal D'$. The homotopy class of $\alpha e_0$ can be represented by
\[
 z_0\xleftarrow{s}z_1\xrightarrow{u_1} v
\]
where $\cofib(s)\in\mathcal N$ (see \cite[Theorem~I.3.3(ii)]{NikolausScholze}). We can choose a homotopy $q(u_1)\simeq\alpha e_1$, where $e_1=e_0\circ q(s)\colon q(z_1)\simeq w$.

The localization sequence \eqref{eq:localization-sequence} gives exactness at the middle term of
\[
 K_0(\mathcal N)\longrightarrow K_0(\mathcal D)
 \xrightarrow{q_*}K_0(\mathcal D').
\]
Since $q_*(c-[z_1])=0$, choose a class in $K_0(\mathcal N)$ mapping to $c-[z_1]$ and represent it by an object $k\in\mathcal N$. Define $z=z_1\oplus k$ and $u=(u_1,0)\colon z\to v$ so that $[z]=c$. The projection $z\to z_1$ induces an equivalence $q(z)\simeq q(z_1)$. Let $e$ be the composite $q(z)\simeq q(z_1)\xrightarrow{e_1}w$. The chosen homotopy $q(u_1)\simeq\alpha e_1$ then gives $q(u)\simeq\alpha e$. Hence $u\colon z\to v$, together with $e$, is the required lift.
\end{proof}

\begin{lemma}\label{lem:loc-coherent}
Let $v\in\mathcal A$ and let $c_n\in K_0(\mathcal A_n)$ be classes with $q_{n*}(c_{n+1})=c_n$. Let $r\geq0$ and let $\alpha_r\colon w_r\to v_r$ be a morphism in $\mathcal A_r$ with $[w_r]=c_r$. Then there is a morphism $u\colon w\to v$ in $\mathcal A$ with $[w_n]=c_n$ for all $n$, whose image under $p_r$ is equivalent to $\alpha_r$.
\end{lemma}

\begin{proof}
Starting with $\alpha_r$, apply Lemma~\ref{lem:loc-lift} recursively to choose morphisms $\alpha_{n+1}\colon w_{n+1}\to v_{n+1}$ with $[w_{n+1}]=c_{n+1}$ and equivalences $q_n(\alpha_{n+1})\simeq\alpha_n$ in $(\mathcal A_n)_{/v_n}$, using $q_{n*}(c_{n+1})=[w_n]$. Slices commute with limits, so
\[
 \varprojlim_{n\geq r}(\mathcal A_n)_{/v_n}\simeq\mathcal A_{/v}.
\]
Thus we obtain $u\colon w\to v$ with $p_r(u)\simeq\alpha_r$ and $[w_n]=c_n$ for $n\geq r$.
\end{proof}

\begin{proof}[Proof of Proposition~\ref{prop:loc-projection}]
Let $F\colon \mathcal A/\mathcal K_0\to\mathcal A_0$ be the induced functor. First, we show that $F$ has dense image. Let $a\in\mathcal A_0$. The object $a\oplus\Sigma a$ has class zero in $K_0(\mathcal A_0)$. Applying Lemma~\ref{lem:loc-coherent} with $v=0$, $c_n=0$, and the morphism $a\oplus\Sigma a\to0$, we obtain an object $z\in\mathcal A$ with $p_0(z)\simeq a\oplus\Sigma a$. Hence $a$ is a retract of $F(z)$.

Second, we show that $F$ is full. Let $x,y\in\mathcal A$ and let $f_0\colon x_0\to y_0$ be a morphism in $\mathcal A_0$. Applying Lemma~\ref{lem:loc-coherent} with $v=x\oplus y$, $c_n=[x_n]$, and the morphism $(\id,f_0)\colon x_0\to x_0\oplus y_0$, we obtain a morphism $(s,t)\colon z\to x\oplus y$ in $\mathcal A$ such that $s_0$ is an equivalence and $t_0\simeq f_0s_0$. Then $\cofib(s)\in\mathcal K_0$, because $s_0$ is an equivalence. Hence the span $x\xleftarrow{s}z\xrightarrow{t}y$ defines a morphism of $\mathcal A/\mathcal K_0$ and its image under $F$ is $t_0s_0^{-1}\simeq f_0$.

Third, we show that $F$ is faithful. Let $t\colon x\to y$ be a morphism of $\mathcal A$ with $t_0\simeq0$. A choice of nullhomotopy gives a morphism $\alpha_0\colon x_0\to\fib(t)_0$ whose composite with $\fib(t)_0\to x_0$ is homotopic to the identity. Applying Lemma~\ref{lem:loc-coherent} with $v=\fib(t)$, $c_n=[x_n]$, and $\alpha_0$, we obtain a morphism $u\colon z\to\fib(t)$ in $\mathcal A$ such that the composite $s\colon z\to\fib(t)\to x$ is an equivalence at stage $0$. Hence $\cofib(s)\in\mathcal K_0$. Moreover, $ts\simeq0$ because $t$ vanishes on $\fib(t)$. Therefore, $t$ is zero in $\mathcal A/\mathcal K_0$. Now represent a morphism $g$ of $\mathcal A/\mathcal K_0$ by $x\xleftarrow{s}z\xrightarrow{t}y$. If its image under $F$ is zero, then $t_0\simeq0$. Then $t$ is zero in $\mathcal A/\mathcal K_0$ and hence so is $g$.

Therefore, $F$ is fully faithful and has dense image. Hence $p_0$ is a Karoubi localization.
\end{proof}

\begin{remark}\label{rem:loc-karoubi}
\leavevmode
\begin{enumerate}[label=\textup{(\roman*)},leftmargin=*]
\item The proof uses only localization, additivity, and preservation of countable products. Theorem~\ref{thm:loc-karoubi} therefore holds for every spectrum-valued localizing invariant which commutes with countable products.
\item The tail-sum functor $T$ is closely related to an infinite sum in the proof of \cite[Proposition~9.29]{EfimovLarge}, which is well defined for the same reason. Efimov also proves that $K_0$ commutes with inverse limits for towers whose transition functors admit fully faithful right adjoints \cite[Corollary~9.30]{EfimovLarge}.
\item For connective K-theory $K^{\mathrm{cn}}=\tau_{\geq0}K$, the theorem gives
\[
 K^{\mathrm{cn}}(\mathcal A)\simeq\tau_{\geq0}\varprojlim_nK^{\mathrm{cn}}(\mathcal A_n),
\]
because the connective cover functor $\tau_{\geq0}\colon \Sp\to\Sp_{\geq0}$ is right adjoint to the inclusion $\Sp_{\geq0}\subset\Sp$ and hence preserves limits. By the Milnor sequence, $\varprojlim_nK^{\mathrm{cn}}(\mathcal A_n)$ has no homotopy below degree $-1$, and
\[
 \pi_{-1}\varprojlim_nK^{\mathrm{cn}}(\mathcal A_n)
 \cong\varprojlim\nolimits_n^1K_0(\mathcal A_n).
\]
Thus $K^{\mathrm{cn}}(\mathcal A)\to\varprojlim_nK^{\mathrm{cn}}(\mathcal A_n)$ is an equivalence of spectra if and only if this $\varprojlim^1$ vanishes. A sufficient condition is that all maps $q_{n*}$ on $K_0$ are surjective; by Lemma~\ref{lem:thomason}, this is equivalent to all $q_n$ being essentially surjective, that is, Verdier localizations.
\end{enumerate}
\end{remark}

\subsection{Towers of finite localizations}\label{subsec:loc-finite}
Throughout this subsection, let
\[
 \mathcal C_0\xleftarrow{\ q_0\ }\mathcal C_1\xleftarrow{\ q_1\ }
 \mathcal C_2\longleftarrow\cdots
\]
be a tower of compactly generated stable categories in which every $q_n$ is a finite localization (Definition~\ref{def:large-localizations}). This is a tower in $\Catdual$, because each $q_n$ is strongly continuous.

\begin{theorem}\label{thm:loc-finite}
The functor $\Ind(\varprojlim_n\mathcal C_n^\omega)\to\limdual_n\mathcal C_n$ of Proposition~\ref{prop:compact-objects-of-limits} is an equivalence. In particular, $\limdual_n\mathcal C_n$ is compactly generated, and
\[
 \Kcont\bigl(\limdual_n\mathcal C_n\bigr)\simeq K(\varprojlim_n\mathcal C_n^\omega)\simeq
 \varprojlim_nK(\mathcal C_n^\omega).
\]
\end{theorem}

By Propositions~\ref{prop:cg-criterion} and~\ref{prop:compact-objects-of-limits}, Theorem~\ref{thm:loc-finite} is equivalent to the following proposition.

\begin{proposition}\label{prop:loc-factorization}
Every compact morphism of $\limdual_n\mathcal C_n$ factors through an object of $\varprojlim_n\mathcal C_n^\omega=(\limdual_n\mathcal C_n)^\omega$.
\end{proposition}

We use Efimov's description of $\limdual_n\mathcal C_n$ (Theorem~\ref{thm:dualizable-limits}). There are fully faithful strongly continuous functors
\[
 \Ind(\varprojlim_n\mathcal C_n^\omega)\longrightarrow\limdual_n\mathcal C_n\longrightarrow\Ind(\varprojlim_n\mathcal C_n^{\omega_1}),
\]
whose composite is induced by $\varprojlim_n\mathcal C_n^\omega\subset\varprojlim_n\mathcal C_n^{\omega_1}$. Let $y\colon \varprojlim_n\mathcal C_n^{\omega_1}\to\Ind(\varprojlim_n\mathcal C_n^{\omega_1})$ be the Yoneda embedding and let $e_n\colon \Ind(\varprojlim_n\mathcal C_n^{\omega_1})\to\mathcal C_n$ be the colimit-preserving functor with $e_n(y(b))\simeq b_n$. Its restriction to $\limdual_n\mathcal C_n$ is the projection $\pi_n\colon \limdual_n\mathcal C_n\to\mathcal C_n$.

Let $p_n\colon \varprojlim_m\mathcal C_m\to\mathcal C_n$ denote the projections from the limit in $\PrL$. Let
\[
 \varepsilon\colon \Ind(\varprojlim_n\mathcal C_n^{\omega_1})\longrightarrow\varprojlim_n\mathcal C_n
\]
be the colimit-preserving functor extending the inclusion $\varprojlim_n\mathcal C_n^{\omega_1}\subset\varprojlim_n\mathcal C_n$, so that $\varepsilon(y(b))\simeq b$. Then $p_n\varepsilon$ is colimit-preserving and sends $y(b)$ to $b_n$, hence $p_n\varepsilon\simeq e_n$.

\begin{lemma}\label{lem:loc-representable}
For $z\in\Ind(\varprojlim_n\mathcal C_n^{\omega_1})$ and $b\in\varprojlim_n\mathcal C_n^{\omega_1}$, the functors $e_n$ induce a natural equivalence
\[
 \Map_{\Ind(\varprojlim_n\mathcal C_n^{\omega_1})}(z,y(b))\simeq
 \varprojlim_n\Map_{\mathcal C_n}(e_nz,b_n).
\]
\end{lemma}

\begin{proof}
Write $z\simeq\colim_\beta y(t_\beta)$ as a filtered colimit with $t_\beta\in\varprojlim_n\mathcal C_n^{\omega_1}$. Then $e_nz\simeq\colim_\beta t_{\beta,n}$. The left-hand side is
\[
 \varprojlim_\beta\Map_{\varprojlim_n\mathcal C_n^{\omega_1}}(t_\beta,b)
 \simeq\varprojlim_\beta\varprojlim_n\Map_{\mathcal C_n}(t_{\beta,n},b_n),
\]
and the right-hand side is $\varprojlim_n\varprojlim_\beta\Map_{\mathcal C_n}(t_{\beta,n},b_n)$. The two limits commute.
\end{proof}

Let $q\colon\mathcal C'\to\mathcal C$ be a finite localization of compactly generated categories, with right adjoint $r$, and let $\mathcal N=(\mathcal C')^\omega\cap\ker(q)$, so that $\ker(q)=\Ind(\mathcal N)$ and $\mathcal C^\omega\simeq((\mathcal C')^\omega/\mathcal N)^\idem$.

\begin{lemma}\label{lem:loc-approx}
Let $x\in\mathcal C'$ be such that $q(x)\simeq c$ for some $c\in\mathcal C^\omega$ with $[c]=0$ in $K_0(\mathcal C^\omega)$. There is a filtered diagram $(w_\alpha\to x)$ in $\mathcal C'_{/x}$ such that each $w_\alpha$ is compact, each $q(w_\alpha\to x)$ is an equivalence, and $\colim_\alpha w_\alpha\to x$ is an equivalence.
\end{lemma}

\begin{proof}
By Lemma~\ref{lem:thomason}, choose $\widetilde c\in(\mathcal C')^\omega$ and an equivalence $e\colon q(\widetilde c)\simeq c$. We first construct a compact object $w_0$ and a morphism $f_0\colon w_0\to x$ which becomes an equivalence under $q$.

Let $i\colon\Ind(\mathcal N)\to\mathcal C'$ be the inclusion and let $i^R$ be its right adjoint. Recall that $r$ is the right adjoint of $q$. The unit $\eta\colon x\to rq(x)\simeq rc$ gives a fiber sequence
\[
 i\,i^Rx\longrightarrow x\xrightarrow{\ \eta\ }rc
\]
with boundary map $\partial\colon rc\to\Sigma i\,i^Rx$.
Let $\ell\colon \widetilde c\to rc$ correspond to $e$ under the adjunction. Write $i\,i^Rx\simeq\colim_\beta n_\beta$ with $n_\beta\in\mathcal N$. The object $\widetilde c$ is compact, so there are $m\in\mathcal N$ and morphisms
\[
 \widetilde c\xrightarrow{a}\Sigma m
 \xrightarrow{b}\Sigma i\,i^Rx,
\]
such that $ba\simeq\partial\ell$. Define $w_0=\fib(a)$. This gives a morphism $f_0\colon w_0 \to x$ and a commutative diagram whose rows are fiber sequences
\[
 \begin{tikzcd}[column sep=large]
 w_0 \arrow[r,"j"] \arrow[d,"f_0"'] &
 \widetilde c \arrow[r,"a"] \arrow[d,"\ell"] &
 \Sigma m \arrow[d,"b"] \\
 x \arrow[r,"\eta"'] & rc \arrow[r,"\partial"'] & \Sigma i\,i^Rx.
 \end{tikzcd}
\]
Both $\widetilde c$ and $m$ are compact, so $w_0$ is compact. Applying $q$ to the diagram shows that $q(f_0)$ is an equivalence since $q(\ell)$ is an equivalence and $q(b)=0$.

Define $z := \cofib(f_0)$. Then $z$ lies in $\Ind(\mathcal N)$. Write $z\simeq\colim_\alpha m_\alpha$ with $m_\alpha\in\mathcal N$ and put $w_\alpha=x\times_zm_\alpha$. The fiber sequence $w_0\to w_\alpha\to m_\alpha$ makes $w_\alpha$ compact and $q(w_\alpha)\to q(x)$ an equivalence. Then we have
\[
 \colim_\alpha w_\alpha\simeq
 x\times_z\colim_\alpha m_\alpha\simeq x.
\]
\end{proof}

To lift and assemble factorizations, we use spaces of factorizations.

\begin{definition}\label{def:loc-factorization-space}
Let $\mathcal Y$ be a full subcategory of an $\infty$-category $\mathcal X$, and let $f\colon x\to z$ be a morphism of $\mathcal X$.
\begin{enumerate}[label=\textup{(\roman*)},leftmargin=*]
\item A \emph{specified factorization} of $f$ through $\mathcal Y$ is a tuple $(c,u,v,H)$ consisting of an object $c\in\mathcal Y$, morphisms $u\colon x\to c$ and $v\colon c\to z$, and a homotopy $H\colon vu\simeq f$.
\item The \emph{space of factorizations} $\Fact_{\mathcal Y}(f)$ is the space of specified factorizations of $f$ through $\mathcal Y$.
\item The \emph{middle-object map} $\mu\colon \Fact_{\mathcal Y}(f)\to\mathcal Y^\simeq$ is given by $(c,u,v,H)\mapsto c$.
\end{enumerate}
When the ambient category needs to be indicated, we write $\Fact^{\mathcal X}_{\mathcal Y}(f)$.
\end{definition}

Unwinding the definition, a path from $(c,u,v,H)$ to $(c',u',v',H')$ in $\Fact_{\mathcal Y}(f)$ consists of an equivalence $\phi\colon c\simeq c'$, homotopies $\phi u\simeq u'$ and $v'\phi\simeq v$, and a homotopy between the two resulting homotopies $v'u'\simeq f$: the homotopy $H'$, and the composite of $v'u'\simeq v'\phi u\simeq vu$ with $H$.

Factorization spaces are functorial in two ways. Consider a functor $G\colon \mathcal X\to\mathcal X'$ with $G(\mathcal Y)\subset\mathcal Y'$. It induces
\[
 G_*\colon\Fact_{\mathcal Y}(f)\to\Fact_{\mathcal Y'}(Gf),\qquad
 (c,u,v,H)\mapsto(Gc,Gu,Gv,GH).
\]
Let $h\colon x_0\to x$ be a morphism in $\mathcal{X}$. It induces
\[
 h^*\colon\Fact_{\mathcal Y}(f)\to\Fact_{\mathcal Y}(fh),\qquad
 (c,u,v,H)\mapsto(c,uh,v,Hh).
\]

\begin{lemma}\label{lem:loc-factorization-lift}
Let $y_0\xrightarrow{h}y\xrightarrow{g}y'$ be morphisms in $\mathcal C'$ with $h$ compact. Fix a factorization $\xi=(c,u,v,H)$ of $q(g)$ through $c\in\mathcal C^\omega$ with $[c]=0$. There is a specified factorization $\widetilde\xi$ of $g\circ h$ through $w\in(\mathcal C')^\omega$ with $[w]=0$, and a path
\[
 q_*(\widetilde\xi)\simeq q(h)^*\xi
 \quad\text{in }\Fact_{\mathcal C^\omega}(q(g\circ h)).
\]
In particular, writing $\widetilde\xi=(w,u',v',H')$, this gives an equivalence $q(w)\simeq c$ under which $q(u')$ and $q(v')$ correspond to $u\circ q(h)$ and $v$.
\end{lemma}

\begin{proof}
Consider the pullback $x:= y'\times_{q(y')}rc$ in $\mathcal C'$:
\[
 \begin{tikzcd}
 x \arrow[r] \arrow[d] & rc \arrow[d,"r(v)"] \\
 y' \arrow[r,"\eta_{y'}"'] & rq(y').
 \end{tikzcd}
\]
Then $q(x) \simeq q(y')\times_{q(y')}c\simeq c$. Moreover, there is a natural equivalence
\begin{equation}\label{eq:loc-factorization-pullback}
 \Map_{\mathcal C'}(t,x)\simeq\Map_{\mathcal C'}(t,y')\times_{\Map_{\mathcal C}(q(t),q(y'))}\Map_{\mathcal C}(q(t),c)
\end{equation}
for every $t\in\mathcal C'$.
In particular, the prescribed triple $(g,u,H)$ determines a map $\alpha\colon y\to x$.

Since $q(x)\simeq c$ is compact and $[c]=0$, Lemma~\ref{lem:loc-approx} gives a filtered diagram $b_\beta\colon w_\beta\to x$ with $w_\beta$ compact, $q(b_\beta)$ an equivalence, and $\colim_\beta w_\beta\simeq x$. Under \eqref{eq:loc-factorization-pullback}, write the data of $b_\beta$ as
\[
 a_\beta\colon w_\beta\to y',\qquad
 \phi_\beta\colon q(w_\beta)\to c,\qquad
 K_\beta\colon v\phi_\beta\simeq q(a_\beta).
\]
The map $\phi_\beta$ is the composite $q(w_\beta)\xrightarrow{q(b_\beta)}q(x)\simeq c$, hence is an equivalence.

The morphism $h$ is compact, so there is a map $\widetilde u\colon y_0\to w_\beta$ and a path $P\colon b_\beta\widetilde u\simeq\alpha h$ in $\Map_{\mathcal C'}(y_0,x)$. Composing $P$ with the map $x\to y'$ gives a path $A\colon a_\beta\widetilde u\simeq gh$. Therefore
\[
 \widetilde\xi_\beta=(w_\beta,\widetilde u,a_\beta,A)
\]
is a specified factorization of $gh$ through a compact object.

Naturality of \eqref{eq:loc-factorization-pullback} identifies $P$ with a path of triples
\[
 \bigl(a_\beta\widetilde u,\ \phi_\beta q(\widetilde u),\ K_\beta q(\widetilde u)\bigr)
 \simeq
 \bigl(gh,\ u q(h),\ Hq(h)\bigr).
\]
Then this path gives a homotopy $B\colon \phi_\beta q(\widetilde u)\simeq u q(h)$ and a homotopy between the following two paths:
\[
 \begin{aligned}
 v\phi_\beta q(\widetilde u)
 &\xrightarrow{K_\beta q(\widetilde u)}q(a_\beta\widetilde u)
 \xrightarrow{q(A)}q(gh),\\
 v\phi_\beta q(\widetilde u)
 &\xrightarrow{vB}vuq(h)
 \xrightarrow{Hq(h)}q(gh).
 \end{aligned}
\]
Together these data give a path
\[
 q_*(\widetilde\xi_\beta)\simeq q(h)^*\xi
 \quad\text{in }\Fact_{\mathcal C^\omega}(q(gh)).
\]

The class $[w_\beta]$ comes from $K_0(\mathcal N)$, because $q(w_\beta)\simeq c$ and $[c]=0$. Choose $m'\in\mathcal N$ such that $[m']=[w_\beta]$ and set $w=w_\beta\oplus\Sigma m'$. Then $w$ is compact and $[w]=[w_\beta]-[m']=0$.
The maps
\[
 y_0\xrightarrow{(\widetilde u,0)}w_\beta\oplus\Sigma m'
 \xrightarrow{(a_\beta,0)}y'
\]
have composite $a_\beta\widetilde u$, so $A$ defines a specified factorization $\widetilde\xi$ of $gh$ through $w$. The projection $w\to w_\beta$ becomes an equivalence after applying $q$, because $q(m')=0$. It identifies $q_*(\widetilde\xi)$ with $q_*(\widetilde\xi_\beta)$.
\end{proof}

We next show that compatible levelwise factorizations assemble into a single factorization in $\Ind(\varprojlim_n\mathcal C_n^{\omega_1})$.

\begin{proposition}\label{prop:loc-factorization-assembly}
Let $s\colon z\to y(a)$ be a morphism of $\Ind(\varprojlim_n\mathcal C_n^{\omega_1})$ with $a\in\varprojlim_n\mathcal C_n^{\omega_1}$. The functors $e_n$ induce an equivalence
\[
 \Fact^{\Ind(\varprojlim_n\mathcal C_n^{\omega_1})}_{y(\varprojlim_n\mathcal C_n^\omega)}(s)\xrightarrow{\ \sim\ }
 \varprojlim_n\Fact_{\mathcal C_n^\omega}(e_ns),
\]
where the transition maps on the right are induced by the $q_n$.
\end{proposition}

\begin{proof}
For $z\in\Ind(\varprojlim_n\mathcal C_n^{\omega_1})$ and $b\in\varprojlim_n\mathcal C_n^{\omega_1}$, the map
\[
 \Map_{\Ind(\varprojlim_n\mathcal C_n^{\omega_1})}(z,y(b))
 \longrightarrow
 \Map_{\varprojlim_n\mathcal C_n}(\varepsilon z,b)
\]
induced by $\varepsilon$ is an equivalence by Lemma~\ref{lem:loc-representable}. The functor $\varepsilon$ induces a map
\[
 \Phi\colon\Fact^{\Ind(\varprojlim_n\mathcal C_n^{\omega_1})}_{y(\varprojlim_n\mathcal C_n^\omega)}(s)
 \longrightarrow
 \Fact^{\varprojlim_n\mathcal C_n}_{\varprojlim_n\mathcal C_n^\omega}(\varepsilon s)
\]
over $(\varprojlim_n\mathcal C_n^\omega)^\simeq$. Let $c\in\varprojlim_n\mathcal C_n^\omega$. By definition of the middle-object map, the fiber of
\[
 \Fact^{\Ind(\varprojlim_n\mathcal C_n^{\omega_1})}_{y(\varprojlim_n\mathcal C_n^\omega)}(s)\longrightarrow(\varprojlim_n\mathcal C_n^\omega)^\simeq
\]
over $c$ is the fiber over $s$ of the composition map
\[
 \Map_{\Ind(\varprojlim_n\mathcal C_n^{\omega_1})}(z,y(c))\times\Map_{\Ind(\varprojlim_n\mathcal C_n^{\omega_1})}(y(c),y(a))\longrightarrow\Map_{\Ind(\varprojlim_n\mathcal C_n^{\omega_1})}(z,y(a)),
\]
and the fiber of
\[
 \Fact^{\varprojlim_n\mathcal C_n}_{\varprojlim_n\mathcal C_n^\omega}(\varepsilon s)\longrightarrow(\varprojlim_n\mathcal C_n^\omega)^\simeq
\]
over $c$ is the fiber over $\varepsilon s$ of the composition map
\[
 \Map_{\varprojlim_n\mathcal C_n}(\varepsilon z,c)\times\Map_{\varprojlim_n\mathcal C_n}(c,a)\longrightarrow\Map_{\varprojlim_n\mathcal C_n}(\varepsilon z,a).
\]
The map $\Phi$ of spaces over $(\varprojlim_n\mathcal C_n^\omega)^\simeq$ is an equivalence on all fibers; therefore $\Phi$ is an equivalence.

Finally, since mapping spaces, $(-)^\simeq$, and fibers commute with limits, we have
\[
 \Fact^{\varprojlim_n\mathcal C_n}_{\varprojlim_n\mathcal C_n^\omega}(\varepsilon s)
 \simeq\varprojlim_n\Fact_{\mathcal C_n^\omega}(p_n\varepsilon s)
 \simeq\varprojlim_n\Fact_{\mathcal C_n^\omega}(e_ns).
\]
\end{proof}

\begin{proof}[Proof of Proposition~\ref{prop:loc-factorization}]
Let $f\colon X\to Y$ be a compact morphism of $\limdual_n\mathcal C_n$. By Proposition~\ref{prop:compact-morphisms}\textup{(ii)}, we can write $f=f'\circ f''$ with two compact morphisms $f'\colon Z_0\to Y$ and $f''\colon X\to Z_0$. The inclusion $\limdual_n\mathcal C_n\to\Ind(\varprojlim_n\mathcal C_n^{\omega_1})$ is strongly continuous, so Lemma~\ref{lem:compact-morphism-cg} gives a factorization $Z_0\to y(a)\to Y$ of $f'$ with $a\in\varprojlim_n\mathcal C_n^{\omega_1}$. Repeatedly subdividing $f''$ gives compact morphisms $s_k\colon X\to Z_k$ and $h_k\colon Z_{k+1}\to Z_k$, with $s_0=f''$ and chosen homotopies $h_ks_{k+1}\simeq s_k$. These form a tower
\[
 \cdots\longrightarrow Z_2\longrightarrow Z_1\longrightarrow Z_0
\]
in $(\limdual_n\mathcal C_n)_{X/}$. Let $\varphi_k\colon Z_k\to y(a)$ be the composite $Z_k\to Z_0\to y(a)$, and let $s=\varphi_0s_0\colon X\to y(a)$, so that $\varphi_ks_k\simeq s$ compatibly. Each $\pi_n(h_k)$ is compact because $\pi_n$ is strongly continuous.

We inductively construct, for each $n$, a specified factorization $\xi_n=(c_n,u_n,v_n,H_n)$ of $e_n(\varphi_{n+1})$ of the form
\[
 \pi_nZ_{n+1}\xrightarrow{u_n}c_n\xrightarrow{v_n}a_n
\]
with $c_n\in\mathcal C_n^\omega$ and $[c_n]=0$.
We require them to be compatible in the sense that there is a path
\begin{equation}\label{eq:loc-factorization-path}
 (q_n)_*\xi_{n+1}\simeq\pi_n(h_{n+1})^*\xi_n
 \quad\text{in }\Fact_{\mathcal C_n^\omega}(e_n\varphi_{n+2}).
\end{equation}
In other words, the diagram
\[
 \begin{tikzcd}[column sep=large]
  \pi_nZ_{n+2}\arrow[r,"q_nu_{n+1}"]\arrow[d,"\pi_n(h_{n+1})"'] & q_nc_{n+1}\arrow[r,"q_nv_{n+1}"]\arrow[d,"\simeq"] & a_n\arrow[d,equal]\\
  \pi_nZ_{n+1}\arrow[r,"u_n"'] & c_n\arrow[r,"v_n"'] & a_n
 \end{tikzcd}
\]
commutes compatibly with the homotopies $q_nH_{n+1}$ and $H_n$.
For $n=0$, the map $e_0(\varphi_1)\simeq e_0(\varphi_0)\circ\pi_0(h_0)$ is compact and it factors as $\pi_0Z_1\xrightarrow{u}d\xrightarrow{v}a_0$ with $d\in\mathcal C_0^\omega$ by Lemma~\ref{lem:compact-morphism-cg}. Put $c_0=d\oplus\Sigma d$, $u_0=(u,0)$, and $v_0=(v,0)$. Then $[c_0]=[d]-[d]=0$.

Given $\xi_n$, apply Lemma~\ref{lem:loc-factorization-lift} with $q=q_n$, $\xi=\xi_n$, and
\[
 y_0\xrightarrow{\ h\ }y\xrightarrow{\ g\ }y'
 \quad=\quad
 \pi_{n+1}Z_{n+2}\xrightarrow{\ \pi_{n+1}(h_{n+1})\ }\pi_{n+1}Z_{n+1}\xrightarrow{\ e_{n+1}(\varphi_{n+1})\ }a_{n+1}.
\]
The resulting factorization $\widetilde\xi$ is the required $\xi_{n+1}$ and the compatibility condition \eqref{eq:loc-factorization-path} is satisfied.

To apply Proposition~\ref{prop:loc-factorization-assembly}, we precompose $\xi_n$ with $\pi_n(s_{n+1})$ to the common source $\pi_nX$: let
\[
 x_n=\pi_n(s_{n+1})^*\xi_n\in\Fact_{\mathcal C_n^\omega}(e_ns).
\]
This is a factorization of $e_ns$ because $\varphi_{n+1}s_{n+1}\simeq s$. Then
\[
 \begin{aligned}
 (q_n)_*x_{n+1}
 &\simeq\pi_n(s_{n+2})^*(q_n)_*\xi_{n+1}
   &&\text{since }q_n\pi_{n+1}\simeq\pi_n,\\
 &\simeq\pi_n(s_{n+2})^*\pi_n(h_{n+1})^*\xi_n
   &&\text{by \eqref{eq:loc-factorization-path}},\\
 &\simeq\pi_n(s_{n+1})^*\xi_n=x_n
   &&\text{since }h_{n+1}s_{n+2}\simeq s_{n+1}.
 \end{aligned}
\]
Therefore $(x_n)$ defines a point of $\varprojlim_n\Fact_{\mathcal C_n^\omega}(e_ns)$.

Now apply Proposition~\ref{prop:loc-factorization-assembly} to $s\colon X\to y(a)$. Then we have a specified factorization of $s$ in $\Ind(\varprojlim_n\mathcal C_n^{\omega_1})$ through $y(c)$ for some $c\in\varprojlim_n\mathcal C_n^\omega$. Composing with $y(a)\to Y$, we obtain a factorization $X\to y(c)\to Y$ of $f$. Since $\limdual_n\mathcal C_n\to\Ind(\varprojlim_n\mathcal C_n^{\omega_1})$ is fully faithful, this is a factorization of $f$ in $\limdual_n\mathcal C_n$ through a compact object.
\end{proof}

\begin{corollary}\label{cor:loc-chromatic}
For $\lambda\in\{L,f\}$, the dualizable limit $\limdual_nL_n^\lambda\Sp$ is compactly generated:
\[
 \limdual_nL_n^\lambda\Sp\simeq
 \Ind\Bigl(\varprojlim_n\Perf(L_n^\lambda\Sph)\Bigr).
\]
Therefore, K-theory commutes with the limit:
\[
 \Kcont\Bigl(\limdual_nL_n^\lambda\Sp\Bigr)\simeq
 K\Bigl(\varprojlim_n\Perf(L_n^\lambda\Sph)\Bigr)\simeq
 \varprojlim_nK(L_n^\lambda\Sph).
\]
\end{corollary}

\begin{corollary}\label{cor:loc-arithmetic-cg}
For the rings $R_n$ of Section~\ref{sec:arithmetic}, the dualizable limit $\limdual_n\mathcal D(R_n)$ is compactly generated:
\[
 \limdual_n\mathcal D(R_n)\simeq
 \Ind\Bigl(\varprojlim_n\Perf(R_n)\Bigr).
\]
Therefore, K-theory commutes with the limit:
\[
 \Kcont\Bigl(\limdual_n\mathcal D(R_n)\Bigr)\simeq
 K\Bigl(\varprojlim_n\Perf(R_n)\Bigr)\simeq
 \varprojlim_nK(R_n).
\]
\end{corollary}

\section{Categorical approaches to Waldhausen's conjecture}\label{sec:waldhausen}

In this section, we study the comparison maps from the K-theory of the sphere spectrum to the inverse limits of the K-theories of its chromatic localizations $L_n\Sph$ and of its telescopic localizations $L_n^f\Sph$. Under the identifications of Theorem~\ref{thm:main-continuity}, these maps are $\Kcont(F_L)$ and $\Kcont(F_f)$ for the strongly continuous functors
\[
 F_L\colon \Spp\longrightarrow\limdual_nL_n\Sp,
 \qquad F_f\colon \Spp\longrightarrow\limdual_nL_n^f\Sp
\]
induced by the localizations $L_n$ and $L_n^f$. This allows us to approach Conjecture~\ref{conj:waldhausen} through the categorical properties of $F_\lambda$, as formulated in Question~\ref{q:categorical-splitting}.

\subsection{No categorical retractions}\label{subsec:wald-retractions}
For the arithmetic tower, the comparison map in K-theory splits (Theorem~\ref{thm:ar-splitting}), but the splitting does not come from the categorical level: $F_{\mathrm{ar}}$ admits no retraction in $\Catdual$ (Proposition~\ref{prop:ar-retraction}). We show that, for the chromatic and telescopic towers, $F_\lambda$ likewise admits no retraction in $\Catdual$.

\begin{theorem}\label{thm:wald-no-retraction}
Let $\lambda\in\{L,f\}$ and let $r\colon \limdual_nL_n^\lambda\Sp\to\Spp$ be a strongly continuous functor. Then $r\circ F_\lambda\simeq0$. In particular, $F_\lambda$ admits no retraction in $\Catdual$.
\end{theorem}

\begin{proof}
For $j\geq1$, choose a finite spectrum $V_j$ of type $j$. The objects $P_n=\bigoplus_{j=1}^nL_n^\lambda V_j$ form an object $P$ of $\varprojlim_n\Perf(L_n^\lambda\Sph)$, because $L_n^\lambda V_j=0$ for $j>n$ (compare Proposition~\ref{prop:chr-finite}). For every $N\geq1$, there is a decomposition
\[
 P\simeq F_\lambda\Bigl(\bigoplus_{j=1}^NV_j\Bigr)\oplus P^{>N},
 \qquad P^{>N}_n=\bigoplus_{N<j\leq n}L_n^\lambda V_j,
\]
so $F_\lambda(\bigoplus_{j\leq N}V_j)$ is a retract of $P$. Both $P$ and $F_\lambda(\Sph)$ are compact by Corollary~\ref{cor:loc-chromatic}.

The functor $rF_\lambda\colon \Spp\to\Spp$ preserves colimits, so it is of the form $X\mapsto rF_\lambda(\Sph)\otimes X$. Both $rF_\lambda(\Sph)$ and $r(P)$ are finite $p$-local spectra, because $r$ preserves compact objects. For a finite $p$-local spectrum $W$, let
\[
 d(W)=\sum_{i\in\mathbb Z}\dim_{\F_p}H_i(W;\F_p).
\]
This sum is finite because $W$ is a finite $p$-local spectrum. Moreover, if $W\not\simeq 0$, then $d(W)>0$. Indeed, since $W$ is bounded below, there is a least integer $k$ such that $\pi_kW\neq 0$. The stable Hurewicz theorem shows that $H_i(W;\mathbb Z_{(p)})=0$ for $i<k$ and $H_k(W;\mathbb Z_{(p)})\cong\pi_kW$, which is nonzero and finitely generated. Therefore, $H_k(W;\F_p)\neq 0$.

Now fix $N\geq 1$. Applying $r$ to the decomposition of $P$ above gives
\[
 r(P)\simeq
 \Bigl(\bigoplus_{j=1}^{N}rF_\lambda(\Sph)\otimes V_j\Bigr)\oplus r(P^{>N}).
\]
Thus the mod-$p$ homology of the first summand is a graded direct summand of $H_*(r(P);\F_p)$. The K\"unneth formula over $\F_p$ then gives
\[
 d(r(P))\geq\sum_{j=1}^{N}d\bigl(rF_\lambda(\Sph)\otimes V_j\bigr)=d\bigl(rF_\lambda(\Sph)\bigr)\sum_{j=1}^{N}d(V_j)\geq N\,d\bigl(rF_\lambda(\Sph)\bigr).
\]
The inequality holds for every $N$, so $d(rF_\lambda(\Sph))=0$. Therefore, $rF_\lambda(\Sph)\simeq 0$ and hence $r\circ F_\lambda\simeq0$.
\end{proof}

\begin{remark}\label{rem:wald-colimit-retraction}
For each $\lambda\in\{L,f\}$, the functor $F_\lambda$ admits a retraction in $\PrL$. The object $F_\lambda(\Sph)$ is compact and its endomorphism ring spectrum is
\[
 \operatorname{End}\bigl(F_\lambda(\Sph)\bigr)
 \simeq\varprojlim_n L_n^\lambda\Sph.
\]
For both values of $\lambda$, the ring $\varprojlim_nL_n^\lambda\Sph$ admits an augmentation $\epsilon_\lambda\colon \varprojlim_nL_n^\lambda\Sph\to\Sph$: for $\lambda=L$, it is the inverse of the chromatic convergence equivalence $\Sph\simeq\varprojlim_nL_n\Sph$, and for $\lambda=f$, it is the composite $\varprojlim_nL_n^f\Sph\to\varprojlim_nL_n\Sph\simeq\Sph$ induced by the maps $L_n^f\Sph\to L_n\Sph$.

For $Y\in\limdual_nL_n^\lambda\Sp$, the spectrum $\Map(F_\lambda(\Sph),Y)$ is a right $\varprojlim_nL_n^\lambda\Sph$-module by precomposition. Define
\[
 R_\lambda(Y)=
 \Map\bigl(F_\lambda(\Sph),Y\bigr)
 \otimes_{\varprojlim_nL_n^\lambda\Sph,\,\epsilon_\lambda}\Sph.
\]
The functor $\Map(F_\lambda(\Sph),-)$ preserves colimits because $F_\lambda(\Sph)$ is compact, and hence so does $R_\lambda$. The colimit-preserving functor $F_\lambda$ out of $\Spp$ is given by $F_\lambda(X)\simeq X\otimes F_\lambda(\Sph)$ for $X\in\Spp$. Then we have a natural map
\[
 X\otimes\varprojlim_nL_n^\lambda\Sph
 \simeq X\otimes\operatorname{End}\bigl(F_\lambda(\Sph)\bigr)
 \longrightarrow\Map\bigl(F_\lambda(\Sph),F_\lambda X\bigr)
\]
of right modules over $\operatorname{End}(F_\lambda(\Sph))\simeq\varprojlim_nL_n^\lambda\Sph$. It is an equivalence for $X=\Sph$, hence for all $X$. Hence for $X\in\Spp$ we have
\[
 R_\lambda F_\lambda(X)
 \simeq\Bigl(X\otimes\varprojlim_nL_n^\lambda\Sph\Bigr)\otimes_{\varprojlim_nL_n^\lambda\Sph,\,\epsilon_\lambda}\Sph
 \simeq X\otimes\Sph\simeq X.
\]
Therefore, $R_\lambda\circ F_\lambda\simeq\id_{\Spp}$.

When $\lambda=L$, the functor $R_L\simeq\Map(F_L(\Sph),-)$ is the right adjoint of $F_L$. Neither retraction is strongly continuous by Theorem~\ref{thm:wald-no-retraction}, so neither induces a retraction on continuous K-theory.
\end{remark}

\subsection{The chromatic quotient}\label{subsec:wald-quotient}
The chromatic tower has a special feature: the functor $F_L$ is fully faithful by chromatic convergence (Proposition~\ref{prop:chr-F-dual}). We may therefore regard $\Spp$ as a full subcategory of the dualizable limit. Consider the quotient in $\Catdual$
\[
 \mathcal Q_L=\Bigl(\limdual_nL_n\Sp\Bigr)\Big/F_L(\Spp).
\]
This quotient measures the failure of the comparison map to be an equivalence. As we show below, a nonconnective version of the chromatic case of Conjecture~\ref{conj:waldhausen} is equivalent to the vanishing of the continuous K-theory of $\mathcal Q_L$, and the existence of a splitting is equivalent to the vanishing of a boundary map. Therefore, $\mathcal Q_L$ is the natural object for studying Waldhausen's chromatic convergence conjecture, although we are not able to determine its K-theory here.

\begin{proposition}\label{prop:wald-quotient}
The category $\mathcal Q_L$ is compactly generated, with
\[
 \mathcal Q_L^\omega\simeq
 \Bigl(\Bigl(\varprojlim_n\Perf(L_n\Sph)\Bigr)\Big/F_L(\Spp^\omega)\Bigr)^\idem .
\]
There is a cofiber sequence of spectra
\begin{equation}\label{eq:wald-defect}
 K(\Sph)\longrightarrow\varprojlim_nK(L_n\Sph)\longrightarrow
 K\bigl(\mathcal Q_L^\omega\bigr)\xrightarrow{\ \partial_L\ }\Sigma K(\Sph),
\end{equation}
in which the first map is the canonical comparison.
\end{proposition}

\begin{proof}
The functor $F_L$ is fully faithful and $\Spp^\omega$ is idempotent complete, so $F_L(\Spp^\omega)$ is a thick subcategory of $\varprojlim_n\Perf(L_n\Sph)$, and $F_L(\Spp)=\Ind(F_L(\Spp^\omega))$ in $\limdual_nL_n\Sp=\Ind(\varprojlim_n\Perf(L_n\Sph))$. Proposition~\ref{prop:neeman-thomason}\textup{(i)} gives the first assertion and a short exact sequence
\[
 F_L(\Spp^\omega)\longrightarrow\varprojlim_n\Perf(L_n\Sph)\longrightarrow\mathcal Q_L^\omega
\]
in $\Catperf$.
Applying K-theory to this sequence and identifying $K(\varprojlim_n\Perf(L_n\Sph))$ with $\varprojlim_nK(L_n\Sph)$ yields the desired sequence \eqref{eq:wald-defect}.
\end{proof}

\begin{corollary}\label{cor:wald-criteria}
\leavevmode
\begin{enumerate}[label=\textup{(\roman*)},leftmargin=*]
\item The comparison $K(\Sph)\to\varprojlim_nK(L_n\Sph)$ is an equivalence if and only if $K(\mathcal Q_L^\omega)$ vanishes.
\item The comparison admits a retraction in spectra if and only if the boundary $\partial_L$ is nullhomotopic. A choice of splitting then gives $\varprojlim_nK(L_n\Sph)\simeq K(\Sph)\oplus K(\mathcal Q_L^\omega)$.
\end{enumerate}
\end{corollary}

\begin{proof}
Part~(i) follows from \eqref{eq:wald-defect}. For~(ii), in any cofiber sequence $A\to B\to C\xrightarrow{\partial}\Sigma A$, applying $[-,A]$ shows that $\id_A$ extends to a retraction $B\to A$ exactly when $\partial$ is nullhomotopic.
\end{proof}

\begin{remark}\label{rem:wald-telescopic-quotient}
For the telescopic tower, recall from Remark~\ref{rem:wald-colimit-retraction} that
\[
 \operatorname{End}\bigl(F_f(\Sph)\bigr)\simeq\varprojlim_n L_n^f\Sph.
\]
The telescopic comparison factors as
\[
 K(\Sph)\xrightarrow{\ \alpha\ } K\Bigl(\varprojlim_n L_n^f\Sph\Bigr)
 \xrightarrow{\ \beta\ } \varprojlim_n K(L_n^f\Sph),
\]
where $\alpha$ is induced by the unit $\eta_f\colon \Sph\to\varprojlim_nL_n^f\Sph$. The augmentation $\epsilon_f$ of Remark~\ref{rem:wald-colimit-retraction} gives a retraction $K(\epsilon_f)$ of $\alpha$. We describe the cofiber of $\beta$.

We have an adjunction
\[
 -\otimes_{\varprojlim_nL_n^f\Sph}F_f(\Sph)\colon \Mod_{\varprojlim_nL_n^f\Sph}\rightleftarrows\limdual_nL_n^f\Sp\colon\Map\bigl(F_f(\Sph),-\bigr).
\]
The adjunction unit
\[
 M\longrightarrow\Map\bigl(F_f(\Sph),M\otimes_{\varprojlim_nL_n^f\Sph}F_f(\Sph)\bigr)
\]
is an equivalence on $M=\varprojlim_nL_n^f\Sph$, hence for every $M$. Thus $-\otimes_{\varprojlim_nL_n^f\Sph}F_f(\Sph)$ is fully faithful and identifies $\Perf(\varprojlim_nL_n^f\Sph)$ with the thick subcategory generated by $F_f(\Sph)$. The argument of Proposition~\ref{prop:wald-quotient} gives a cofiber sequence
\[
 K\Bigl(\varprojlim_nL_n^f\Sph\Bigr)\xrightarrow{\ \beta\ }\varprojlim_n K(L_n^f\Sph)
 \longrightarrow
 K\Bigl(\Bigl(\Bigl(\varprojlim_n\Perf(L_n^f\Sph)\Bigr)\Big/\Perf\Bigl(\varprojlim_nL_n^f\Sph\Bigr)\Bigr)^\idem\Bigr).
\]
Thus $\beta$ admits a retraction precisely when the boundary map of this cofiber sequence is nullhomotopic. If $\beta$ admits a retraction, then it gives a retraction of the composite $\beta\alpha$.
\end{remark}

\subsection{No Eilenberg swindle on the chromatic quotient}\label{subsec:wald-swindle}
By Corollary~\ref{cor:wald-criteria}\textup{(i)}, the nonconnective chromatic version of Conjecture~\ref{conj:waldhausen} reduces to the vanishing of $K(\mathcal Q_L^\omega)\simeq\Kcont(\mathcal Q_L)$. One way to prove that a K-theory spectrum vanishes is an Eilenberg swindle: a strongly continuous endofunctor $T$ of a dualizable category $\mathcal C$ with $\id\oplus T\simeq T$ forces $\id_{K(\mathcal C)}=0$. We show that no strongly continuous endofunctor $T$ of $\mathcal Q_L$ with $\id\oplus T\simeq T$ exists (Theorem~\ref{thm:wald-no-swindle}). Thus the vanishing of $\Kcont(\mathcal Q_L)$, if true, requires a more refined argument.

For $X\in\varprojlim_n\Perf(L_n\Sph)$ and $n\geq1$, let
\[
 d_n(X)=\dim_{K(n)_*}K(n)_*(X_n)
.
\]
Since $X_n$ is a perfect $L_n\Sph$-module and $K(n)_*(L_n\Sph)\cong K(n)_*$, this number is finite. The function $d_n$ has the following properties.
\begin{enumerate}[label=\textup{(\alph*)},leftmargin=*]
\item It is additive on direct sums and invariant under suspension.
\item For every cofiber sequence $X\to Y\to Z$ in $\varprojlim_n\Perf(L_n\Sph)$,
\begin{equation}\label{eq:wald-triangle}
 |d_n(X)-d_n(Y)|\leq d_n(Z).
\end{equation}
This follows from the long exact sequence in $K(n)$-homology.
\item If $V$ is a finite $p$-local spectrum, then $d_n(F_LV)=\dim_{K(n)_*}K(n)_*V$ since $L_n$ is a $K(n)$-equivalence. If $V$ is a retract of a finite cell complex with $c(V)$ cells, induction on cells using \eqref{eq:wald-triangle}, together with \textup{(a)}, gives $d_n(F_LV)\leq c(V)$ for all $n$. In particular, the bound is independent of the height $n$.
\end{enumerate}

\begin{lemma}\label{lem:wald-bounded-change}
Let $q\colon \varprojlim_n\Perf(L_n\Sph)\to\mathcal Q_L^\omega$ be the quotient functor. If $X,Y\in\varprojlim_n\Perf(L_n\Sph)$ satisfy $q(X)\simeq q(Y)$, then $\sup_n|d_n(X)-d_n(Y)|<\infty$.
\end{lemma}

\begin{proof}
By Proposition~\ref{prop:wald-quotient}, $\mathcal Q_L^\omega$ is the idempotent completion of $\bigl(\varprojlim_n\Perf(L_n\Sph)\bigr)/F_L(\Spp^\omega)$. Then an equivalence $\alpha\colon q(X)\xrightarrow{\sim}q(Y)$ already exists in $\bigl(\varprojlim_n\Perf(L_n\Sph)\bigr)/F_L(\Spp^\omega)$ since the inclusion into the idempotent completion is fully faithful. Then we can represent $\alpha$ by a span in $\varprojlim_n\Perf(L_n\Sph)$
\[
 X\xleftarrow{s}Z\xrightarrow{t}Y,
 \qquad \cofib(s)\in F_L(\Spp^\omega).
\]
The quotient $q$ inverts $s$, and $\alpha$ is given by the composite $q(t)\circ q(s)^{-1}$. Hence $q$ also inverts $t$, that is, $\cofib(t)\in F_L(\Spp^\omega)$.

Thus there are finite $p$-local spectra $V$ and $V'$ and cofiber sequences
\[
 Z\xrightarrow{s}X\longrightarrow F_LV,
 \qquad
 Z\xrightarrow{t}Y\longrightarrow F_LV'.
\]
Applying \eqref{eq:wald-triangle} to each sequence and using the bound in \textup{(c)} gives
\[
 \begin{aligned}
 |d_n(X)-d_n(Z)|&\leq d_n(F_LV)\leq c(V),\\
 |d_n(Z)-d_n(Y)|&\leq d_n(F_LV')\leq c(V').
 \end{aligned}
\]
for all $n \geq 1$. The triangle inequality now gives $|d_n(X)-d_n(Y)|\leq c(V)+c(V')$. The spectra $V$ and $V'$ depend only on $\alpha$, so this bound is independent of $n$.
\end{proof}

\begin{theorem}\label{thm:wald-no-swindle}
Let $P\in\varprojlim_n\Perf(L_n\Sph)$ be the object of the proof of Theorem~\ref{thm:wald-no-retraction} and let $\bar P=q(P)$. There is no $Y\in\mathcal Q_L^\omega$ with $Y\oplus\bar P\simeq Y$. In particular, there is no strongly continuous functor $T\colon \mathcal Q_L\to\mathcal Q_L$ with $\id\oplus T\simeq T$, and no exact functor $T\colon \mathcal Q_L^\omega\to\mathcal Q_L^\omega$ with this property.
\end{theorem}

\begin{proof}
For $1\leq j\leq n$, we have $K(n)_*(L_nV_j)\cong K(n)_*V_j\neq0$ since $V_j$ has type $j\leq n$; hence $d_n(P)\geq n$. Lemma~\ref{lem:wald-bounded-change} shows that $\bar P\neq0$.

Suppose that $Y\oplus\bar P\simeq Y$ for some $Y\in\mathcal Q_L^\omega$. By Proposition~\ref{prop:quotients}\textup{(ii)}, the object $Y\oplus\Sigma Y$ lifts to some $W\in\varprojlim_n\Perf(L_n\Sph)$. Then
\[
 (Y\oplus\Sigma Y)\oplus(\bar P\oplus\Sigma\bar P)\simeq Y\oplus\Sigma Y,
\]
and hence $q(W\oplus P\oplus\Sigma P)\simeq q(W)$. However, the difference of $d_n$ is
\[
 d_n(W\oplus P\oplus\Sigma P)-d_n(W)
 =d_n(P)+d_n(\Sigma P)=2d_n(P)\geq2n.
\]
This contradicts the uniform bound of Lemma~\ref{lem:wald-bounded-change}.
\end{proof}

\appendix
\section{Failure of homological epimorphism condition}
\label{app:calkin-comparison}

This appendix contains the proofs of Theorems~\ref{thm:chr-calkin} and~\ref{thm:ar-calkin}. Fix an uncountable regular cardinal $\kappa$. Let $(A_n)_{n\geq 0}$ be a tower of commutative ring spectra with transition maps $A_{n+1}\to A_n$. Since $\Mod_{A_n}$ is compactly generated, its continuous $\kappa$-Calkin category (Definition~\ref{def:calkin}) is
\[
 \Calkc_\kappa(\Mod_{A_n})\simeq\bigl(\Mod_{A_n}^\kappa/\Perf(A_n)\bigr)^\idem,
\]
and we write $q_n\colon\Mod_{A_n}^\kappa\to\Calkc_\kappa(\Mod_{A_n})$ for the quotient functor. The functors $q_n$ are compatible with extension of scalars and induce the functor~\eqref{eq:calkin-comparison-general}
\[
 q_\kappa\colon\varprojlim_n\Mod_{A_n}^\kappa\longrightarrow\varprojlim_n\Calkc_\kappa(\Mod_{A_n}).
\]
For a morphism $F\colon\mathcal B\to\mathcal C$ in $\Catperf$ and $x,y\in\mathcal B$, we define
\[
 \mathcal I_F(x,y)=
 \fib\bigl(\Map_{\mathcal B}(x,y)\longrightarrow
            \Map_{\mathcal C}(Fx,Fy)\bigr).
\]
We write $\mathcal I=\mathcal I_{q_\kappa}$ and $\mathcal I_n=\mathcal I_{q_n}$.

\begin{lemma}\label{lem:calkin-fiber}
For $M,N\in\Mod_{A_n}^\kappa$, there are natural equivalences
\[
 \mathcal I_n(M,N)\simeq\Map_{A_n}(M,A_n)\otimes_{A_n}N
 \simeq\colim_{(P\to N)\in\Perf(A_n)_{/N}}\Map_{A_n}(M,P).
\]
In particular, for $x,y\in\varprojlim_n\Mod_{A_n}^\kappa$, we have
\[
 \mathcal I(x,y)\simeq\varprojlim_n\bigl(\Map_{A_n}(x_n,A_n)\otimes_{A_n}y_n\bigr).
\]
\end{lemma}

\begin{proof}
By \cite[Proposition~3.62]{EfimovLarge}, there is a natural cofiber sequence
\[
 \Map_{A_n}(M,A_n)\otimes_{A_n}N\longrightarrow\Map_{A_n}(M,N)\longrightarrow
 \Map_{\Calkc_\kappa(\Mod_{A_n})}(q_nM,q_nN).
\]
This proves the first equivalence. The module $N$ is the filtered colimit of the perfect $A_n$-modules over it, and $\Map_{A_n}(M,A_n)\otimes_{A_n}P\simeq\Map_{A_n}(M,P)$ for perfect $P$. This gives the second equivalence. Mapping spectra in limits of categories are limits of mapping spectra, and limits preserve fibers, so $\mathcal I(x,y)\simeq\varprojlim_n\mathcal I_n(x_n,y_n)$. The last assertion follows.
\end{proof}

\begin{lemma}\label{lem:hom-epi-necessary}
Suppose that $F\colon\mathcal B\to\mathcal C$ is a homological epimorphism onto its image. Then for every $\alpha\in\pi_k\mathcal I_F(x,y)$ there exist a morphism $f\colon b\to y$ in $\mathcal B$ with $F(f)\simeq 0$ and a class $\beta\in\pi_k\mathcal I_F(x,b)$ such that $\alpha=\mathcal I_F(x,f)_*(\beta)$.
\end{lemma}

\begin{proof}
Replacing $\mathcal C$ by the thick subcategory generated by the image of $F$, we may assume that $F$ is a homological epimorphism. Then $G=\Ind(F)$ is a localization with fully faithful right adjoint $G^R$. Let $i\colon\ker G\hookrightarrow\Ind(\mathcal B)$ be the inclusion and $i^R$ its right adjoint. The counit $\epsilon\colon ii^R\to\id$ gives a fiber sequence
\[
 ii^Ry\xrightarrow{\ \epsilon_y\ }y\longrightarrow G^RGy .
\]
For $b\in\mathcal B$, adjunction gives $\mathcal I_F(x,b)\simeq \Map_{\Ind(\mathcal B)}(x,ii^Rb)$. Since $G$ is strongly continuous, both $G^RG$ and $ii^R$ preserve filtered colimits. The inclusion $i$ is fully faithful, so $i^Ri\simeq\id$ and $ii^R\epsilon_y$ is an equivalence.

Choose a filtered presentation $ii^Ry\simeq\colim_j b_j$ by objects of $\mathcal B$ and set $f_j\colon b_j\to ii^Ry\xrightarrow{\epsilon_y}y$. Each $F(f_j)$ is null, since $f_j$ factors through $ii^Ry\in\ker G$. As $ii^R$ preserves filtered colimits and $ii^R\epsilon_y$ is an equivalence, the maps $ii^Rf_j$ induce an equivalence $\colim_j ii^Rb_j\simeq ii^Ry$. The representable $x$ is compact in $\Ind(\mathcal B)$, so applying $\Map(x,-)$ gives an equivalence
\[
 \colim_j\mathcal I_F(x,b_j)\xrightarrow{\ \sim\ }\mathcal I_F(x,y)
\]
induced by the maps $\mathcal I_F(x,f_j)$. Since homotopy groups commute with filtered colimits, $\alpha$ is the image of some $\beta\in\pi_k\mathcal I_F(x,b_j)$ for some $j$. Taking $f=f_j$ proves the claim.
\end{proof}

Assume from now on that $A_0\simeq H\Q$ and that $A_n\otimes_{\Sph}H\Q\to H\Q$ is an equivalence for every $n$. For $k\geq0$, define
\[
 V_{\leq k}=\bigoplus_{1\leq j\leq k}H\Q e_j,\qquad V=\bigoplus_{j\geq1}H\Q e_j.
\]
We regard $V_{\leq k}$ and $V$ as $A_n$-modules through $A_n\to A_0$. They are $\omega_1$-compact, since $H\Q\simeq A_n\otimes_{\Sph}H\Q$ is a sequential colimit of copies of $A_n$, and they define objects $y^{\leq k}$ and $y$ of $\varprojlim_n\Mod_{A_n}^\kappa$.

\begin{proposition}\label{prop:diagonal-class}
Suppose that for every $j\geq1$ there are maps $d_{j,n}\colon W_{j,n}\to A_n$ of $\omega_1$-compact $A_n$-modules, compatible with extension of scalars in $n$, such that
\begin{enumerate}
\item $W_{j,n}=0$ for $n<j$,
\item $[d_{j,j}]\in\pi_0\Map_{A_j}(W_{j,j},A_j)$ has infinite additive order.
\end{enumerate}
Then $q_\kappa$ is not a homological epimorphism onto its image.
\end{proposition}

\begin{proof}
Suppose that $q_\kappa$ is a homological epimorphism onto its image. For every $x\in\varprojlim_n\Mod_{A_n}^\kappa$, we show that each class in $\pi_0\mathcal I(x,y)$ comes from $\pi_0\mathcal I(x,y^{\leq k})$ for some $k$. By Lemma~\ref{lem:hom-epi-necessary}, it suffices to show that every map $f\colon b\to y$ with $q_\kappa(f)\simeq0$ factors through $y^{\leq k}\to y$ for some $k$.

At stage zero, we have $q_0(f_0)\simeq0$, so $[f_0]$ lifts to $\pi_0\mathcal I_0(b_0,V)$. By Lemma~\ref{lem:calkin-fiber},
\[
 \mathcal I_0(b_0,V)\simeq\colim_{(P\to V)\in\Perf(H\Q)_{/V}}\Map_{H\Q}(b_0,P),
\]
so $f_0$ factors through a perfect $H\Q$-module $P$. Since $P$ is compact and $V\simeq\colim_kV_{\leq k}$, the map $P\to V$ factors through some $V_{\leq k}$, and hence $f_0$ factors as $b_0\to V_{\leq k}\to V$.

It remains to lift this factorization from stage zero to $f$. Since $b_0\simeq H\Q\otimes_{A_n}b_n$ for every $n$, evaluation at stage zero induces equivalences
\[
 \Map_{\varprojlim_n\Mod_{A_n}^\kappa}(b,y^{\leq k})
 \simeq\varprojlim_n\Map_{A_n}(b_n,V_{\leq k})
 \simeq\Map_{H\Q}(b_0,V_{\leq k}),
\]
and similarly with $V$ in place of $V_{\leq k}$. These equivalences are natural in the target, so the factorization of $f_0$ through $V_{\leq k}$ lifts to a factorization of $f$ through $y^{\leq k}\to y$.

We now construct an object $x$ and a class in $\pi_0\mathcal I(x,y)$ for which no such $k$ exists. Let $W_j$ and $A$ be the objects of $\varprojlim_n\Mod_{A_n}^\kappa$ given by the modules $W_{j,n}$ and $A_n$. The maps $d_{j,n}$ define a morphism $d_j\colon W_j\to A$, and rationalization into the $j$th summand of $V$ defines a morphism $u_j\colon A\to y$. Since each $A_n$ is perfect, $q_\kappa(A)=0$, so $[d_j]$ is a class in $\pi_0\mathcal I(W_j,A)$. Let $\delta_j\in\pi_0\mathcal I(W_j,y)$ be its image under $u_j$.

Let $x_n=\bigoplus_{j=1}^n W_{j,n}$. By (1), these modules define an object $x$ of $\varprojlim_n\Mod_{A_n}^\kappa$, and the summand inclusions define morphisms $W_j\to x$. Also by (1), restriction along these inclusions gives an equivalence
\[
 \mathcal I_n(x_n,V)\xrightarrow{\ \sim\ }\prod_{j\geq1}\mathcal I_n(W_{j,n},V)
\]
compatible with base change. Since limits commute with products, Lemma~\ref{lem:calkin-fiber} then gives
\[
 \mathcal I(x,y)\simeq\prod_{j\geq1}\mathcal I(W_j,y).
\]
Let $\xi\in\pi_0\mathcal I(x,y)$ be the class corresponding to $(\delta_j)_{j\geq1}$. Thus the restriction of $\xi$ to $W_j$ is $\delta_j$.

By the first step, $\xi$ comes from $\pi_0\mathcal I(x,y^{\leq k})$ for some $k$. Fix $j>k$. Evaluating $\delta_j$ at stage $j$ and projecting $V$ onto its $j$th summand gives the class of the factorization $W_{j,j}\xrightarrow{d_{j,j}}A_j\to H\Q$ in $\pi_0\mathcal I_j(W_{j,j},H\Q)$. By Lemma~\ref{lem:calkin-fiber}, this class corresponds to $[d_{j,j}]\otimes1$ under the isomorphism
\[
 \pi_0\mathcal I_j(W_{j,j},H\Q)
 \cong\pi_0\Map_{A_j}(W_{j,j},A_j)\otimes_{\Z}\Q ,
\]
so it is nonzero by (2). On the other hand, the projection of $V$ onto its $j$th summand vanishes on $V_{\leq k}$, so this class is zero. This is a contradiction.
\end{proof}

The following lemma is the key input for the chromatic and telescopic towers in Theorem~\ref{thm:calkin-not-hom-epi}. It follows from \cite[Propositions~4.22 and~7.10]{HoveyStrickland}, and we include a direct proof for completeness.

\begin{lemma}\label{lem:finite-acyclization}
For $j\geq1$, let
\[
 C_{j-1}^f\Sph=\fib\bigl(\Sph\longrightarrow L_{j-1}^f\Sph\bigr).
\]
Then $C_{j-1}^f\Sph$ is a sequential colimit of finite $p$-local spectra, and the map $C_{j-1}^f\Sph\to\Sph$ is a $K(j)$-equivalence.
\end{lemma}
\begin{proof}
Choose a finite $p$-local spectrum $F(j)$ of type $j$, and let $DF(j)$ be its dual. By \cite{MillerFinite}, $L_{j-1}^f$ is the finite localization away from $F(j)$. Consider the cofiber sequence
\[
 DF(j)\otimes F(j)\xrightarrow{\ \mathrm{ev}\ }\Sph\xrightarrow{\ \eta\ }Y,
\]
and let $Y^{\otimes\infty}=\colim_{r\geq0}Y^{\otimes r}$, where $Y^{\otimes0}=\Sph$ and the transition maps are $\id\otimes\eta$. We show that $\Sph\to Y^{\otimes\infty}$ is the localization map $\Sph\to L_{j-1}^f\Sph$.

First, $Y^{\otimes\infty}$ is $L_{j-1}^f$-local. By the triangle identities, $\id_{F(j)}\otimes\mathrm{ev}$ admits a section, so $\id_{F(j)}\otimes\eta$ is null. Hence every transition map in the colimit defining $F(j)\otimes Y^{\otimes\infty}$ is null, and so $F(j)\otimes Y^{\otimes\infty}=0$. Since $DF(j)$ is a retract of $DF(j)\otimes F(j)\otimes DF(j)$, it follows that $\Map(F(j),Y^{\otimes\infty})\simeq DF(j)\otimes Y^{\otimes\infty}=0$.

Second, the cofiber of each transition map $Y^{\otimes r}\to Y^{\otimes(r+1)}$ is $\Sigma Y^{\otimes r}\otimes DF(j)\otimes F(j)$, which lies in the localizing tensor ideal generated by $F(j)$. Hence so does the cofiber of $\Sph\to Y^{\otimes\infty}$. This shows that $\Sph\to Y^{\otimes\infty}$ is the localization map. Since filtered colimits are exact,
\[
 C_{j-1}^f\Sph\simeq\colim_{r\geq0}
       \fib\bigl(\Sph\longrightarrow Y^{\otimes r}\bigr),
\]
which is a sequential colimit of finite $p$-local spectra because $Y$ is finite. This proves the first assertion.

Finally, $K(j)\otimes F(j)$ is a nonzero sum of suspensions of $K(j)$, since $F(j)$ has type $j$. Tensoring $F(j)\otimes Y^{\otimes\infty}=0$ with $K(j)$ gives $K(j)\otimes Y^{\otimes\infty}=0$. Therefore, the map $K(j)\otimes C_{j-1}^f\Sph\to K(j)$ is an equivalence.
\end{proof}

\begin{theorem}\label{thm:calkin-not-hom-epi}
For each of the following towers, the functor $q_\kappa$ is not a homological epimorphism onto its image:
\begin{enumerate}
\item the arithmetic tower $(\mathcal D(R_n))_{n\geq0}$ of Section~\ref{sec:arithmetic};
\item the chromatic tower $(L_n\Sp)_{n\geq0}$;
\item the telescopic tower $(L_n^f\Sp)_{n\geq0}$.
\end{enumerate}
In particular, Efimov's criterion \textup{(}Theorem~\ref{thm:efimov-criterion}\textup{)} applies to none of these towers.
\end{theorem}
\begin{proof}
In each case, we construct maps $d_{j,n}\colon W_{j,n}\to A_n$ satisfying the hypotheses of Proposition~\ref{prop:diagonal-class}. For condition (2), we choose an exact functor $\Phi_j$ on spectra such that $\Phi_j(d_{j,j})$ is an equivalence. It then suffices to show that $1\in\pi_0\Phi_j(A_j)$ has infinite additive order.

\smallskip\noindent \emph{The arithmetic tower.} Let $A_n=HR_n$, and define $d_{j,n}$ by the fiber sequence
\[
 W_{j,n}\xrightarrow{d_{j,n}}HR_n
      \longrightarrow H(R_n[1/p_j]).
\]
Since $H(R_n[1/p_j])$ is $\omega_1$-compact, so is $W_{j,n}$. For $n<j$, the prime $p_j$ is invertible in $R_n$, so $W_{j,n}=0$. Let $\Phi_j$ be derived $p_j$-completion. It is exact and kills $H(R_j[1/p_j])$, so $\Phi_j(d_{j,j})$ is an equivalence. Moreover,
\[
 \Phi_j(A_j)\simeq\varprojlim_s H(R_j/p_j^s)\simeq H\Z_{p_j}.
\]
Hence $1\in\pi_0H\Z_{p_j}=\Z_{p_j}$ has infinite additive order.

\smallskip\noindent \emph{The chromatic and telescopic towers.} Fix $\lambda\in\{L,f\}$ and let $A_n=L_n^\lambda\Sph$. We define $d_{j,n}$ by tensoring the fiber sequence of Lemma~\ref{lem:finite-acyclization} with $A_n$:
\[
 W_{j,n}=A_n\otimes C_{j-1}^f\Sph\xrightarrow{d_{j,n}}A_n
       \longrightarrow A_n\otimes L_{j-1}^f\Sph .
\]
By Lemma~\ref{lem:finite-acyclization}, $W_{j,n}$ is a sequential colimit of perfect $A_n$-modules, and hence $\omega_1$-compact. For $n<j$, we have $A_n\otimes L_{j-1}^f\Sph\simeq L_{j-1}^fA_n\simeq A_n$, so $W_{j,n}=0$.

Let $\Phi_j=L_{K(j)}$. By Lemma~\ref{lem:finite-acyclization}, $d_{j,j}$ is a $K(j)$-equivalence, so $\Phi_j(d_{j,j})$ is an equivalence. Moreover, $\Sph\to A_j$ is a $K(j)$-equivalence, so $\Phi_j(A_j)\simeq L_{K(j)}\Sph$. The unit of Morava $E$-theory $E_j$ of height $j$ factors through $L_{K(j)}\Sph$, since $E_j$ is $K(j)$-local. As $\pi_0E_j\cong W(\mathbb F_{p^j})[[u_1,\ldots,u_{j-1}]]$ has characteristic zero, $1\in\pi_0L_{K(j)}\Sph$ has infinite additive order.

Proposition~\ref{prop:diagonal-class} now applies to all three towers, which proves the theorem.
\end{proof}

\bibliographystyle{amsalpha}
\bibliography{references}

\newcommand{\etalchar}[1]{$^{#1}$}
\providecommand{\bysame}{\leavevmode\hbox to3em{\hrulefill}\thinspace}
\providecommand{\MR}{\relax\ifhmode\unskip\space\fi MR }
\providecommand{\MRhref}[2]{%
  \href{http://www.ams.org/mathscinet-getitem?mr=#1}{#2}
}
\providecommand{\href}[2]{#2}
\begin{thebibliography}{BMCSY25}

\bibitem[AR02]{AusoniRognes}
Christian Ausoni and John Rognes, \emph{Algebraic {K}-theory of topological
  {K}-theory}, Acta Mathematica \textbf{188} (2002), no.~1, 1--39.

\bibitem[AR08]{AusoniRognesRedshift}
\bysame, \emph{The chromatic red-shift in algebraic {K}-theory}, L'Enseignement
  Math\'ematique (2) \textbf{54} (2008), 9--11, In \emph{Guido's book of
  conjectures}.

\bibitem[Bar16]{BarthelCompletion}
Tobias Barthel, \emph{Chromatic completion}, Proceedings of the American
  Mathematical Society \textbf{144} (2016), no.~5, 2263--2274.

\bibitem[BGT13]{BGT}
Andrew~J. Blumberg, David Gepner, and Gon{\c{c}}alo Tabuada, \emph{A universal
  characterization of higher algebraic {K}-theory}, Geometry \& Topology
  \textbf{17} (2013), 733--838.

\bibitem[BHLS23]{BHLS}
Robert Burklund, Jeremy Hahn, Ishan Levy, and Tomer~M. Schlank,
  \emph{{K}-theoretic counterexamples to {Ravenel}'s telescope conjecture},
  \href{https://arxiv.org/abs/2310.17459}{arXiv:2310.17459}, 2023.

\bibitem[BHM93]{BHM}
Marcel B\"okstedt, Wu~Chung Hsiang, and Ib~Madsen, \emph{The cyclotomic trace
  and algebraic {K}-theory of spaces}, Inventiones Mathematicae \textbf{111}
  (1993), no.~3, 465--539.

\bibitem[BM08]{BlumbergMandellLocalization}
Andrew~J. Blumberg and Michael~A. Mandell, \emph{The localization sequence for
  the algebraic {K}-theory of topological {K}-theory}, Acta Mathematica
  \textbf{200} (2008), no.~2, 155--179.

\bibitem[BM19]{BlumbergMandellSphere}
\bysame, \emph{The homotopy groups of the algebraic {K}-theory of the sphere
  spectrum}, Geometry \& Topology \textbf{23} (2019), no.~1, 101--134.

\bibitem[BMCSY25]{BCSY}
Shay Ben-Moshe, Shachar Carmeli, Tomer~M. Schlank, and Lior Yanovski,
  \emph{Descent and cyclotomic redshift for chromatically localized algebraic
  {K}-theory}, Journal of the American Mathematical Society \textbf{38} (2025),
  no.~2, 521--583.

\bibitem[BMY23]{BMYTC}
Andrew~J. Blumberg, Michael~A. Mandell, and Allen Yuan, \emph{A version of
  {Waldhausen}'s chromatic convergence for {$TC$}}, Bulletin of the London
  Mathematical Society \textbf{55} (2023), no.~2, 945--960.

\bibitem[BMY26]{BMYK}
\bysame, \emph{Chromatic convergence for the algebraic {K}-theory of the sphere
  spectrum}, Journal of the London Mathematical Society (2) \textbf{113}
  (2026), no.~4, Paper No. e70467.

\bibitem[Bor74]{Borel}
Armand Borel, \emph{Stable real cohomology of arithmetic groups}, Annales
  Scientifiques de l'\'Ecole Normale Sup\'erieure (4) \textbf{7} (1974),
  235--272.

\bibitem[Bor77]{BorelZeta}
\bysame, \emph{Cohomologie de {$SL_n$} et valeurs de fonctions z\^eta aux
  points entiers}, Annali della Scuola Normale Superiore di Pisa. Classe di
  Scienze (4) \textbf{4} (1977), no.~4, 613--636, Errata, ibid. \textbf{7}
  (1980), 373.

\bibitem[BSY22]{BSY}
Robert Burklund, Tomer~M. Schlank, and Allen Yuan, \emph{The chromatic
  {N}ullstellensatz},
  \href{https://arxiv.org/abs/2207.09929}{arXiv:2207.09929}, 2022, To appear in
  Ann. of Math. (2).

\bibitem[CDH{\etalchar{+}}25]{HermKII}
Baptiste Calm{\`e}s, Emanuele Dotto, Yonatan Harpaz, Fabian Hebestreit, Markus
  Land, Kristian Moi, Denis Nardin, Thomas Nikolaus, and Wolfgang Steimle,
  \emph{Hermitian {K}-theory for stable $\infty$-categories {II}: {C}obordism
  categories and additivity}, Acta Mathematica \textbf{235} (2025), no.~2,
  149--400.

\bibitem[CH00]{ChristensenHovey}
J.~Daniel Christensen and Mark Hovey, \emph{Phantom maps and chromatic phantom
  maps}, American Journal of Mathematics \textbf{122} (2000), no.~2, 275--293.

\bibitem[CM21]{ClausenMathew}
Dustin Clausen and Akhil Mathew, \emph{Hyperdescent and \'etale {K}-theory},
  Inventiones Mathematicae \textbf{225} (2021), no.~3, 981--1076.

\bibitem[CMM21]{CMM}
Dustin Clausen, Akhil Mathew, and Matthew Morrow, \emph{{K}-theory and
  topological cyclic homology of henselian pairs}, Journal of the American
  Mathematical Society \textbf{34} (2021), no.~2, 411--473.

\bibitem[CMNN20]{CMNNDescent}
Dustin Clausen, Akhil Mathew, Niko Naumann, and Justin Noel, \emph{Descent in
  algebraic {K}-theory and a conjecture of {Ausoni--Rognes}}, Journal of the
  European Mathematical Society \textbf{22} (2020), no.~4, 1149--1200.

\bibitem[CMNN24]{CMNNVanishing}
\bysame, \emph{Descent and vanishing in chromatic algebraic {K}-theory via
  group actions}, Annales Scientifiques de l'{\'E}cole Normale Sup{\'e}rieure
  (4) \textbf{57} (2024), 1135--1190.

\bibitem[DF85]{DwyerFriedlander}
William~G. Dwyer and Eric~M. Friedlander, \emph{Algebraic and \'etale
  {K}-theory}, Transactions of the American Mathematical Society \textbf{292}
  (1985), no.~1, 247--280.

\bibitem[DGM13]{DGM}
Bj{\o}rn~Ian Dundas, Thomas~G. Goodwillie, and Randy McCarthy, \emph{The local
  structure of algebraic {K}-theory}, Algebra and Applications, vol.~18,
  Springer, London, 2013.

\bibitem[DHS88]{DHS}
Ethan~S. Devinatz, Michael~J. Hopkins, and Jeffrey~H. Smith, \emph{Nilpotence
  and stable homotopy theory {I}}, Annals of Mathematics \textbf{128} (1988),
  no.~2, 207--241.

\bibitem[Dun97]{Dundas}
Bj{\o}rn~Ian Dundas, \emph{Relative {K}-theory and topological cyclic
  homology}, Acta Mathematica \textbf{179} (1997), no.~2, 223--242.

\bibitem[Efi25]{EfimovLimits}
Alexander~I. Efimov, \emph{Localizing invariants of inverse limits},
  \href{https://arxiv.org/abs/2502.04123}{arXiv:2502.04123}, 2025, Version 2.

\bibitem[Efi26]{EfimovLarge}
\bysame, \emph{{K}-theory and localizing invariants of large categories},
  Publications Math\'ematiques de l'IH\'ES (2026), 1--157, Online first.

\bibitem[Goo86]{GoodwillieRelative}
Thomas~G. Goodwillie, \emph{Relative algebraic {K}-theory and cyclic homology},
  Annals of Mathematics (2) \textbf{124} (1986), no.~2, 347--402.

\bibitem[HM03]{HesselholtMadsen}
Lars Hesselholt and Ib~Madsen, \emph{On the {K}-theory of local fields}, Annals
  of Mathematics (2) \textbf{158} (2003), no.~1, 1--113.

\bibitem[HS98]{HopkinsSmith}
Michael~J. Hopkins and Jeffrey~H. Smith, \emph{Nilpotence and stable homotopy
  theory {II}}, Annals of Mathematics \textbf{148} (1998), no.~1, 1--49.

\bibitem[HS99]{HoveyStrickland}
Mark Hovey and Neil~P. Strickland, \emph{Morava {K}-theories and localisation},
  Memoirs of the American Mathematical Society \textbf{139} (1999), no.~666,
  viii+100.

\bibitem[HW22]{HahnWilson}
Jeremy Hahn and Dylan Wilson, \emph{Redshift and multiplication for truncated
  {B}rown--{P}eterson spectra}, Annals of Mathematics (2) \textbf{196} (2022),
  no.~3, 1277--1351.

\bibitem[KNP24]{KNP}
Achim Krause, Thomas Nikolaus, and Phil P{\"u}tzst{\"u}ck, \emph{Sheaves on
  manifolds}, Lecture notes, University of M{\"u}nster, 2024, Version of
  November 7, 2024. Available at
  \url{https://www.uni-muenster.de/IVV5WS/WebHop/user/nikolaus/Papers/sheaves-on-manifolds.pdf}.

\bibitem[KW19]{KasprowskiWinges}
Daniel Kasprowski and Christoph Winges, \emph{Algebraic {K}-theory of stable
  {$\infty$}-categories via binary complexes}, Journal of Topology \textbf{12}
  (2019), no.~2, 442--462.

\bibitem[Lic73]{Lichtenbaum}
Stephen Lichtenbaum, \emph{Values of zeta-functions, \'etale cohomology, and
  algebraic {K}-theory}, Algebraic {K}-theory, {II}, Lecture Notes in
  Mathematics, vol. 342, Springer, Berlin, 1973, pp.~489--501.

\bibitem[LMMT24]{LMMT}
Markus Land, Akhil Mathew, Lennart Meier, and Georg Tamme, \emph{Purity in
  chromatically localized algebraic {K}-theory}, Journal of the American
  Mathematical Society \textbf{37} (2024), no.~4, 1011--1040.

\bibitem[Lur09]{LurieHTT}
Jacob Lurie, \emph{Higher topos theory}, Annals of Mathematics Studies, vol.
  170, Princeton University Press, 2009.

\bibitem[Lur10]{LurieChromatic}
\bysame, \emph{Chromatic homotopy theory}, Lecture notes (252x), Harvard
  University, 2010, Available at
  \url{https://people.math.harvard.edu/~lurie/252x.html}.

\bibitem[McC97]{McCarthyRelative}
Randy McCarthy, \emph{Relative algebraic {K}-theory and topological cyclic
  homology}, Acta Mathematica \textbf{179} (1997), no.~2, 197--222.

\bibitem[Mil92]{MillerFinite}
Haynes Miller, \emph{Finite localizations}, Bolet{\'\i}n de la Sociedad
  Matem{\'a}tica Mexicana (2) \textbf{37} (1992), no.~1--2, 383--389.

\bibitem[Mor85]{Morava}
Jack Morava, \emph{Noetherian localisations of categories of cobordism
  comodules}, Annals of Mathematics (2) \textbf{121} (1985), no.~1, 1--39.

\bibitem[MS93]{McClureStaffeldt}
James~E. McClure and R.~Staffeldt, \emph{The chromatic convergence theorem and
  a tower in algebraic {K}-theory}, Proceedings of the American Mathematical
  Society \textbf{118} (1993), no.~3, 1005--1012.

\bibitem[Nee92]{NeemanConnection}
Amnon Neeman, \emph{The connection between the {K}-theory localization theorem
  of {Thomason}, {Trobaugh} and {Yao} and the smashing subcategories of
  {Bousfield} and {Ravenel}}, Annales scientifiques de l'{\'E}cole Normale
  Sup{\'e}rieure \textbf{25} (1992), no.~5, 547--566.

\bibitem[NS18]{NikolausScholze}
Thomas Nikolaus and Peter Scholze, \emph{On topological cyclic homology}, Acta
  Mathematica \textbf{221} (2018), no.~2, 203--409.

\bibitem[Qui69]{QuillenFGL}
Daniel Quillen, \emph{On the formal group laws of unoriented and complex
  cobordism theory}, Bulletin of the American Mathematical Society \textbf{75}
  (1969), 1293--1298.

\bibitem[Qui72]{QuillenFields}
\bysame, \emph{On the cohomology and {K}-theory of the general linear groups
  over a finite field}, Annals of Mathematics \textbf{96} (1972), 552--586.

\bibitem[Qui73a]{QuillenFinite}
\bysame, \emph{Finite generation of the groups {$K_i$} of rings of algebraic
  integers}, Algebraic {K}-theory, {I}, Lecture Notes in Mathematics, vol. 341,
  Springer, 1973, pp.~179--198.

\bibitem[Qui73b]{QuillenHigher}
\bysame, \emph{Higher algebraic {K}-theory. {I}}, Algebraic {K}-theory, {I},
  Lecture Notes in Mathematics, vol. 341, Springer, 1973, pp.~85--147.

\bibitem[Rav84]{RavenelLocalization}
Douglas~C. Ravenel, \emph{Localization with respect to certain periodic
  homology theories}, American Journal of Mathematics \textbf{106} (1984),
  no.~2, 351--414.

\bibitem[Rav92]{RavenelNilpotence}
\bysame, \emph{Nilpotence and periodicity in stable homotopy theory}, Annals of
  Mathematics Studies, vol. 128, Princeton University Press, 1992.

\bibitem[Rog02]{RognesSphere}
John Rognes, \emph{Two-primary algebraic {K}-theory of pointed spaces},
  Topology \textbf{41} (2002), no.~5, 873--926.

\bibitem[Rog03]{RognesOddRegular}
\bysame, \emph{The smooth {W}hitehead spectrum of a point at odd regular
  primes}, Geometry \& Topology \textbf{7} (2003), 155--184.

\bibitem[Rog08]{RognesGalois}
\bysame, \emph{Galois extensions of structured ring spectra. {S}tably
  dualizable groups}, Memoirs of the American Mathematical Society \textbf{192}
  (2008), no.~898, viii+137.

\bibitem[Rog14a]{RognesICM}
\bysame, \emph{Algebraic {K}-theory of strict ring spectra}, Proceedings of the
  {I}nternational {C}ongress of {M}athematicians ({S}eoul, 2014), {V}ol. {II},
  2014, pp.~1259--1283.

\bibitem[Rog14b]{RognesRedshift}
\bysame, \emph{Chromatic redshift},
  \href{https://arxiv.org/abs/1403.4838}{arXiv:1403.4838}, 2014, Notes for an
  MSRI lecture.

\bibitem[Tam18]{TammeExcision}
Georg Tamme, \emph{Excision in algebraic {K}-theory revisited}, Compositio
  Mathematica \textbf{154} (2018), no.~9, 1801--1814.

\bibitem[Tho85]{ThomasonEtale}
Robert~W. Thomason, \emph{Algebraic {K}-theory and \'etale cohomology}, Annales
  scientifiques de l'{\'E}cole Normale Sup{\'e}rieure \textbf{18} (1985),
  no.~3, 437--552.

\bibitem[Tho97]{ThomasonClassification}
\bysame, \emph{The classification of triangulated subcategories}, Compositio
  Mathematica \textbf{105} (1997), no.~1, 1--27.

\bibitem[TT90]{ThomasonTrobaugh}
Robert~W. Thomason and Thomas Trobaugh, \emph{Higher algebraic {K}-theory of
  schemes and of derived categories}, The Grothendieck Festschrift, Vol. III,
  Progress in Mathematics, vol.~88, Birkh{\"a}user, 1990, pp.~247--435.

\bibitem[Voe03]{VoevodskyZ2}
Vladimir Voevodsky, \emph{Motivic cohomology with {$\mathbb
  Z/2$}-coefficients}, Publications Math\'ematiques de l'IH\'ES \textbf{98}
  (2003), 59--104.

\bibitem[Voe11]{Voevodsky}
\bysame, \emph{On motivic cohomology with {$\mathbb Z/l$}-coefficients}, Annals
  of Mathematics (2) \textbf{174} (2011), no.~1, 401--438.

\bibitem[Wal78]{WaldhausenTopI}
Friedhelm Waldhausen, \emph{Algebraic {K}-theory of topological spaces. {I}},
  Algebraic and geometric topology ({P}roc. {S}ympos. {P}ure {M}ath.,
  {S}tanford {U}niv., {S}tanford, {C}alif., 1976), {P}art 1, Proceedings of
  Symposia in Pure Mathematics, vol. XXXII, American Mathematical Society,
  Providence, RI, 1978, pp.~35--60.

\bibitem[Wal84]{WaldhausenChromatic}
\bysame, \emph{Algebraic {K}-theory of spaces, localization, and the chromatic
  filtration of stable homotopy}, Algebraic Topology Aarhus 1982, Lecture Notes
  in Mathematics, vol. 1051, Springer, 1984, pp.~173--195.

\bibitem[Wal85]{WaldhausenSpaces}
\bysame, \emph{Algebraic {K}-theory of spaces}, Algebraic and geometric
  topology ({N}ew {B}runswick, {N.J.}, 1983), Lecture Notes in Mathematics,
  vol. 1126, Springer, Berlin, 1985, pp.~318--419.

\bibitem[Wei13]{WeibelKbook}
Charles~A. Weibel, \emph{The {$K$}-book: An introduction to algebraic
  {$K$}-theory}, Graduate Studies in Mathematics, vol. 145, American
  Mathematical Society, Providence, RI, 2013.

\bibitem[WJR13]{WaldhausenJahrenRognes}
Friedhelm Waldhausen, Bj{\o}rn Jahren, and John Rognes, \emph{Spaces of {PL}
  manifolds and categories of simple maps}, Annals of Mathematics Studies, vol.
  186, Princeton University Press, 2013.

\bibitem[WW88]{WeissWilliams}
Michael Weiss and Bruce Williams, \emph{Automorphisms of manifolds and
  algebraic {K}-theory. {I}}, K-Theory \textbf{1} (1988), no.~6, 575--626.

\bibitem[Yua26]{YuanRedshift}
Allen Yuan, \emph{Examples of chromatic redshift in algebraic {K}-theory},
  Journal of the European Mathematical Society \textbf{28} (2026), 3453--3473.

\end{thebibliography}
\end{document}